\documentclass[11pt]{article}
\usepackage[colorlinks=true,linkcolor=blue,backref=page,anchorcolor=blue,linktocpage=true,urlcolor=blue,citecolor=blue]{hyperref}
\usepackage[a4paper,hmargin=2.25cm,vmargin=2.4cm]{geometry}
\usepackage{amsmath,amssymb,amsthm,enumitem,microtype}
\usepackage{tikz}
\usetikzlibrary{arrows.meta,decorations.markings}
\usepackage{tikz-cd}
\usetikzlibrary{arrows.meta}
\usepackage[section]{placeins}
\usepackage{caption}
\usepackage{eso-pic}
\definecolor{dfink}{HTML}{253E53}
\definecolor{dfteal}{HTML}{087974}
\definecolor{dfgrey}{HTML}{536779}
\definecolor{dflight}{HTML}{E7F2F2}
\definecolor{dfwarm}{HTML}{AC5021}
\tikzset{
  dfaxis/.style={draw=dfgrey!82,line width=.45pt,-{Stealth[length=1.65mm]}},
  dfmain/.style={draw=dfink,line width=.9pt},
  dfmove/.style={draw=dfteal,line width=1.05pt,-{Stealth[length=1.95mm]}},
  dfsoft/.style={draw=dfgrey!68,line width=.54pt},
  dfmark/.style={draw=dfwarm,line width=1.1pt}
}
\usepackage[colorlinks=true]{hyperref}

\newtheorem{lemma}{Lemma}[section]
\newcommand{\T}{\mathbb T}
\newcommand{\R}{\mathbb R}
\newcommand{\Z}{\mathbb Z}
\newcommand{\id}{\mathrm{id}}

\newtheorem{Claim}[lemma]{Claim}
\newtheorem*{claim}{Claim}
\newtheorem{theorem}{Theorem}

\newtheorem{Definition}[lemma]{Definition}
\newtheorem{Proposition}[lemma]{Proposition}

\newtheorem*{Conjecture}{Conjecture}
\newcommand{\Leb}{\operatorname{Leb}}
\newcommand{\supp}{\operatorname{supp}}

\setlist[enumerate,1]{label=\textup{(\roman*)},leftmargin=*,itemsep=2pt,topsep=4pt}
\begin{document}
	\title{Nonexistence of physical and SRB measures}
\author{Yongluo Cao, Zeya Mi, Yuntao Zang and Rui Zou}

\date{\today}
\maketitle
\AddToShipoutPictureFG*{%
  \AtPageLowerLeft{%
    \raisebox{20mm}{\makebox[\paperwidth]{%
      \begin{minipage}[b]{\textwidth}
      
      \normalfont\fontsize{9}{16}\selectfont
      \footnoterule
      \noindent\textbf{Yongluo Cao}\hspace{2em}Soochow University\hspace{2em}\texttt{ylcao@suda.edu.cn}\par
      \noindent\textbf{Zeya Mi}\hspace{2em}Nanjing University of Information Science and Technology\hspace{2em}\texttt{mizeya@163.com}\par
      \noindent\textbf{Yuntao Zang}\hspace{2em}Soochow University\hspace{2em}\texttt{ytzang@suda.edu.cn}\par
      \noindent\textbf{Rui Zou}\hspace{2em}Nanjing University of Information Science and Technology\hspace{2em}\texttt{zourui@nuist.edu.cn}
      \end{minipage}%
    }}%
  }%
}
\begin{abstract}
	We construct a $C^\infty$ diffeomorphism $f$ on
	$M=\mathbb T^2\times S^2$ admitting a partially hyperbolic
	splitting $TM=E^s\oplus E^{cu}$, where $E^s$ is uniformly
	contracting and $\dim E^{cu}=3$, such that
	$$
	\liminf_{n\to+\infty}\frac{1}{n}
	\log\left\|\left(Df^n_x|_{E^{cu}}\right)^{-1}\right\|^{-1}
	>0
	$$
	for Lebesgue almost every $x\in M$. However, $f$ admits neither a physical measure nor an SRB measure.
	This provides a negative answer to a conjecture of Viana.
	
\end{abstract}

\tableofcontents

\vspace{ 2.4em}

\newpage
\section{Introduction}
\subsection{Main result}
Let $f$ be a smooth diffeomorphism of a compact Riemannian manifold $M$.
An invariant Borel probability measure $\mu$ is called \emph{physical} if its basin
$$
B(\mu)=\left\{x\in M:
\frac{1}{n}\sum_{j=0}^{n-1}\delta_{f^j(x)}
\xrightarrow[n\to\infty]{\mathrm{weak}\, *}\mu\right\}
$$
has positive Lebesgue measure. We call $\mu$ an \emph{SRB measure} if it satisfies Pesin's entropy formula $h_\mu(f)=\chi^+(f,\mu)$, where $\chi^+(f,\mu)$ denotes the $\mu$-integral of the sum of its positive Lyapunov exponents counted with multiplicity~\cite{LY}. A central problem in smooth ergodic theory is to determine when such measures exist. In his celebrated ICM address,
Viana~\cite{Viana98} formulated the following conjecture:

\medskip
\noindent\textbf{Viana's conjecture}~\cite[p.~572]{Viana98}.
\emph{A smooth map with only nonzero Lyapunov exponents at Lebesgue almost every
	point admits a physical measure \footnote{In~\cite{Viana98}, the term ``SRB
		measure'' is used for what we call a physical measure here.}.}

\medskip
We give a \emph{negative} answer to Viana's conjecture even in the setting of partially hyperbolic systems. Our example admits neither a physical measure nor an SRB measure.

\medskip
\begin{theorem}\label{thm:main}
	There exists a $C^\infty$ diffeomorphism $f$ on
	$M=\T^2\times S^2$ admitting a partially hyperbolic
	splitting $TM=E^s\oplus E^{cu}$, where $E^s$ is uniformly
	contracting and $\dim E^{cu}=3$, with the following properties:
	\begin{enumerate}
		\item\label{itm:main-expansion} for Lebesgue almost every $x\in M$,
		\begin{equation}\label{positive exponent formula}
		\liminf_{n\to+\infty}\frac{1}{n}
		\log\left\|\left(Df^n_x|_{E^{cu}}\right)^{-1}\right\|^{-1}>0;
		\end{equation}
		\item\label{itm:main-no-physical} $f$ admits no physical measure;
		\item\label{itm:main-no-srb} $f$ admits no SRB measure.
	\end{enumerate}
\end{theorem}

Alves--Bonatti--Viana~\cite{ABV00} showed that if Lebesgue almost every $x\in M$ satisfies
\begin{equation}\label{abv inequality}
	\liminf_{n\to+\infty}\frac{1}{n}
\sum_{j=0}^{n-1}
\log\left\|\left(Df_{f^j(x)}|_{E^{cu}}\right)^{-1}\right\|^{-1}
>0,
\end{equation}
then $f$ admits a physical SRB measure.
Later, Alves--Dias--Luzzatto--Pinheiro~\cite{ADLP17} improved this result by replacing $\liminf$ with $\limsup$.
Both papers asked whether the same conclusion holds if the above condition (\ref{abv inequality}) is replaced by \eqref{positive exponent formula} (which is a weaker condition).
Our result also gives a negative answer to this question.

However, for $C^r$ surface diffeomorphisms with $r>1$, using Yomdin theory \cite{Yomdin87}, Burguet~\cite{Burguet24} (see also Buzzi--Crovisier--Sarig \cite{BCS}) showed that if Lebesgue almost every $x\in M$ satisfies
$$
\limsup_{n\to+\infty}\frac{1}{n}\log\|Df_x^n\|
>\frac{\lambda^+(f)}{r},
$$
where $\lambda^+(f):=\lim_{n\to+\infty}\frac{1}{n}\max_{x\in M}\log\|Df_x^n\|$,
then $f$ admits a physical SRB measure \footnote{For every finite $r>1$, Burguet announced examples in which
	$\limsup_{n\to+\infty}\frac{1}{n}\log\|Df_x^n\|=\lambda^+(f)/r>0$
	on a set of positive Lebesgue measure contained in the basin of a periodic saddle.}.
Ben Ovadia--Burguet~\cite{BOB} obtained an analogue of this result in arbitrary dimension by introducing a new notion of Lyapunov exponents based on Birkhoff-type averages similar to those in~\eqref{abv inequality} \footnote{For any invariant measure, their positive Lyapunov exponents coincide almost everywhere with the usual positive Lyapunov exponents. However, applying their definition to the example in Theorem~\ref{thm:main} yields negative exponents along $E^{cu}$ at Lebesgue almost every point, highlighting a significant difference between the two definitions.}. Birkhoff-type conditions such as~\eqref{abv inequality} play a central role in many results on the existence of SRB measures. See for instance Climenhaga--Dolgopyat--Pesin~\cite{CDP16} and Burguet--Yang~\cite{BY25}.

A key feature of~\eqref{abv inequality} is that the expansion along the orbit of $x$ carries over to every weak $*$ limit of $\frac{1}{n}\sum_{j=0}^{n-1}\delta_{f^j(x)}$, in the sense that the smallest Lyapunov exponent along $E^{cu}$ has positive integral with respect to each such limit measure. The Lyapunov-type condition~\eqref{positive exponent formula} need not have this property. Indeed, in the example of Theorem~\ref{thm:main}, Lebesgue almost every $x$ satisfies~\eqref{positive exponent formula}, yet every limit measure of its empirical measures has a negative Lyapunov exponent along $E^{cu}$. For partially hyperbolic diffeomorphisms with $TM=E^s\oplus E^c\oplus E^u$ and $\dim E^c=1$, the two types of conditions along $E^c$ are equivalent, and either condition on a set of positive Lebesgue measure implies the existence of a physical SRB measure. See for instance Cowieson--Young~\cite{CY05}, Crovisier--Yang--Zhang~\cite{CYZ20}, Cao--Mi--Yang~\cite{CMY22} and Burguet~\cite{Burguet25}.

Another way to ensure that the expansion along the orbit of $x$ is reflected in every limit of $\frac{1}{n}\sum_{j=0}^{n-1}\delta_{f^j(x)}$ is to require that $x$ visit a Pesin set with positive frequency. Related recurrence conditions were considered by Climenhaga--Luzzatto--Pesin~\cite{CLP22} and Ben Ovadia~\cite{BO21}. Our example shows that, for Lebesgue almost every $x$, condition~\eqref{positive exponent formula} does not guarantee that $x$ visits any Pesin set of unstable index $3=\dim E^{cu}$ with positive frequency. In fact, our initial strategy for proving the existence of SRB measures was precisely to deduce such recurrence from~\eqref{positive exponent formula}.

The mechanism underlying our example seems to require $\dim E^{cu}\ge 3$, as it relies on the two spherical directions taking turns acquiring the expansion of the toral direction. We therefore conjecture that when $\dim E^{cu}=2$, condition~\eqref{positive exponent formula} for Lebesgue almost every $x\in M$ implies the existence of a physical/SRB measure.
\medskip
\begin{Conjecture}
	Let $f$ be a $C^{2}$ diffeomorphism on a three-dimensional compact manifold $M$ admitting a partially hyperbolic
	splitting $TM=E^s\oplus E^{cu}$, where $E^s$ is uniformly
	contracting and $\dim E^{cu}=2$. If for Lebesgue almost every $x\in M$,

		$$\liminf_{n\to+\infty}\frac{1}{n}
		\log\left\|\left(Df^n_x|_{E^{cu}}\right)^{-1}\right\|^{-1}>0,$$
then $f$ admits a physical/SRB measure.
\end{Conjecture}
Note that we formulate the conjecture in the $C^2$ setting, as the existence of physical/SRB measures is in general a very subtle issue in the $C^1$ setting. See, for instance, Bonatti--Minkov--Okunev--Shilin~\cite{BMOS20} and Catsigeras--Cerminara--Enrich~\cite{CCE15}.

\subsection{Main idea}

\begin{figure}[htbp]
	\centering
	\definecolor{scInk}{HTML}{20394D}
	\definecolor{scWarm}{HTML}{BB402B}
	\definecolor{scGrid}{HTML}{7897A7}
	\definecolor{scBlue}{HTML}{2369B2}
	
	\begin{tikzpicture}[
		line cap=round,line join=round,
		every node/.style={text=scInk,inner sep=2pt},
		edge line/.style={draw=black!43,line width=.95pt},
		lip/.style={draw=scGrid!65,line width=.9pt},
		orbit/.style={draw=scWarm!68,line width=.90pt},
		arrow at/.style={
			postaction={decorate},
			decoration={markings,
				mark=at position #1 with {
					\arrow{Stealth[length=2mm,width=1.6mm]}
				}
			}
		},
		perm/.style={draw=scWarm,line width=1pt,
			-{Stealth[length=2.2mm]}}
		]
		
		\coordinate (e0) at (4.5,6.8);
		\coordinate (e1) at (0,0);
		\coordinate (e2) at (9,0);
		
		\draw[edge line,arrow at=.51] (e0)--(e1);
		\draw[edge line,arrow at=.51] (e1)--(e2);
		
		\path (e2)--(e0)
		coordinate[pos=.08] (lo)
		coordinate[pos=.35] (hi);
		
		\draw[edge line] (e2)--(lo);
		\draw[edge line,arrow at=.34] (hi)--(e0);
		
		\draw[lip] (lo) ++(-56.5:.5) ++(168.5:.5)
		arc (168.5:78.5:.5);
		
		\draw[lip] (hi) ++(123.5:.5) ++(-101.5:.5)
		arc (-101.5:-11.5:.5);
		
		\foreach \i in {0,1,2}
		\fill[scInk] (e\i) circle (2.15pt);
		
		\node[above=2pt,font=\large] at (e0) {$e_0$};
		\node[below left,font=\large] at (e1) {$e_1$};
		\node[below right,font=\large] at (e2) {$e_2$};
		
		\node[font=\Large] at (3.3,1.6) {$g$};
		
		\fill[scWarm] (4.5,2.267) circle (2.1pt)
		node[below=3pt,text=scWarm,font=\Large] {$s$};
		
		\fill[scWarm] (5.52,1.67) circle (1.6pt)
		node[left=1pt,text=scWarm,font=\Large] {$x$};
		
		\draw[orbit,arrow at=.56] (5.52,1.67)
		.. controls (5.99,2.24) and (5.02,3.79) .. (4.48,3.79)
		.. controls (4.03,3.79) and (3.50,2.96) .. (3.12,2.42)
		.. controls (2.71,1.84) and (2.26,1.29) .. (2.38,1.08)
		.. controls (2.50,.87) and (3.81,.87) .. (4.50,.87);
		
		\draw[orbit,arrow at=.23,arrow at=.67] (4.50,.87)
		.. controls (5.68,.87) and (6.91,.84) .. (7.00,1.08)
		.. controls (7.09,1.32) and (6.39,2.33) .. (5.88,3.15)
		.. controls (5.24,4.18) and (4.76,5.57) .. (4.50,5.57);
		
		\draw[orbit,arrow at=.43] (4.50,5.57)
		.. controls (4.24,5.57) and (3.60,4.32) .. (2.61,2.91)
		.. controls (1.63,1.51) and (.62,.38) .. (.68,.26)
		.. controls (.74,.14) and (2.70,.16) .. (4.50,.16);
		
		\draw[orbit,-{Stealth[length=2mm]}]
		(4.50,.16)--(8.10,.16);
		
		\begin{scope}[shift={(8.125,1.525)},rotate=-56.5]
			
			\node[text=scWarm] at (90:.94) {$u$};
			\node at (-30:.94) {$\partial_y$};
			\node at (210:.94) {$\partial_z$};
			
			\foreach \a in {90,-30,210}
			\draw[perm,draw=scBlue]
			({\a-16}:.94)
			arc ({\a-16}:{\a-102}:.94);
			
		\end{scope}
		
		\begin{scope}[shift={(11.33,2.965)},rotate=11,scale=.94]
			
			\def\tx#1#2{(1.83+.61*cos(#2))*cos(#1)}
			\def\ty#1#2{.6*(1.83+.61*cos(#2))*sin(#1)
				+.488*sin(#2)}
			
			\def\rim#1{
				plot[domain=0:360,samples=97,smooth cycle]
				({\tx{\x}{atan(4*sin(\x)/3)+#1}},
				{\ty{\x}{atan(4*sin(\x)/3)+#1}})
			}
			
			\path[even odd rule,
			top color=scGrid!4,
			middle color=scGrid!2,
			bottom color=scGrid!12]
			\rim{0} \rim{180};
			
			\foreach \a in {0,15,...,345}{
				\pgfmathsetmacro{\b}{atan(4*sin(\a)/3)}
				\draw[scGrid!32,line width=.32pt]
				plot[domain=0:180,samples=23,smooth]
				({\tx{\a}{\b+\x}},{\ty{\a}{\b+\x}});
			}
			
			\foreach \a/\p/\q in {
				-30/205.66/334.34,
				0/180/360,
				30/154.34/385.66,
				60/0/360,
				90/0/360,
				120/0/360,
				150/-25.66/205.66,
				180/0/180,
				210/25.66/154.34}
			\draw[scGrid!30,line width=.32pt]
			plot[domain=\p:\q,samples=65,smooth]
			({\tx{\x}{\a}},{\ty{\x}{\a}});
			
			\draw[scInk!50,line width=.75pt] \rim{0};
			\draw[scInk!50,line width=.7pt] \rim{180};
			
			\draw[perm,line width=1.4pt,
			preaction={draw=white,line width=3pt}]
			plot[domain=225:290,samples=36,smooth]
			({\tx{\x}{3+.5*(\x-225)}},
			{\ty{\x}{3+.5*(\x-225)}});
			
			\node[text=scWarm] at (-.46,-.91) {$u$};
			\node at (0,0) {$A$};
			
		\end{scope}
		
	\end{tikzpicture}
	
	\caption{A typical orbit of $g$ in $U$ and the cyclic
		permutation of the three coordinate directions near $e_2$.}
	\label{fig:saddle-cycle}
\end{figure}
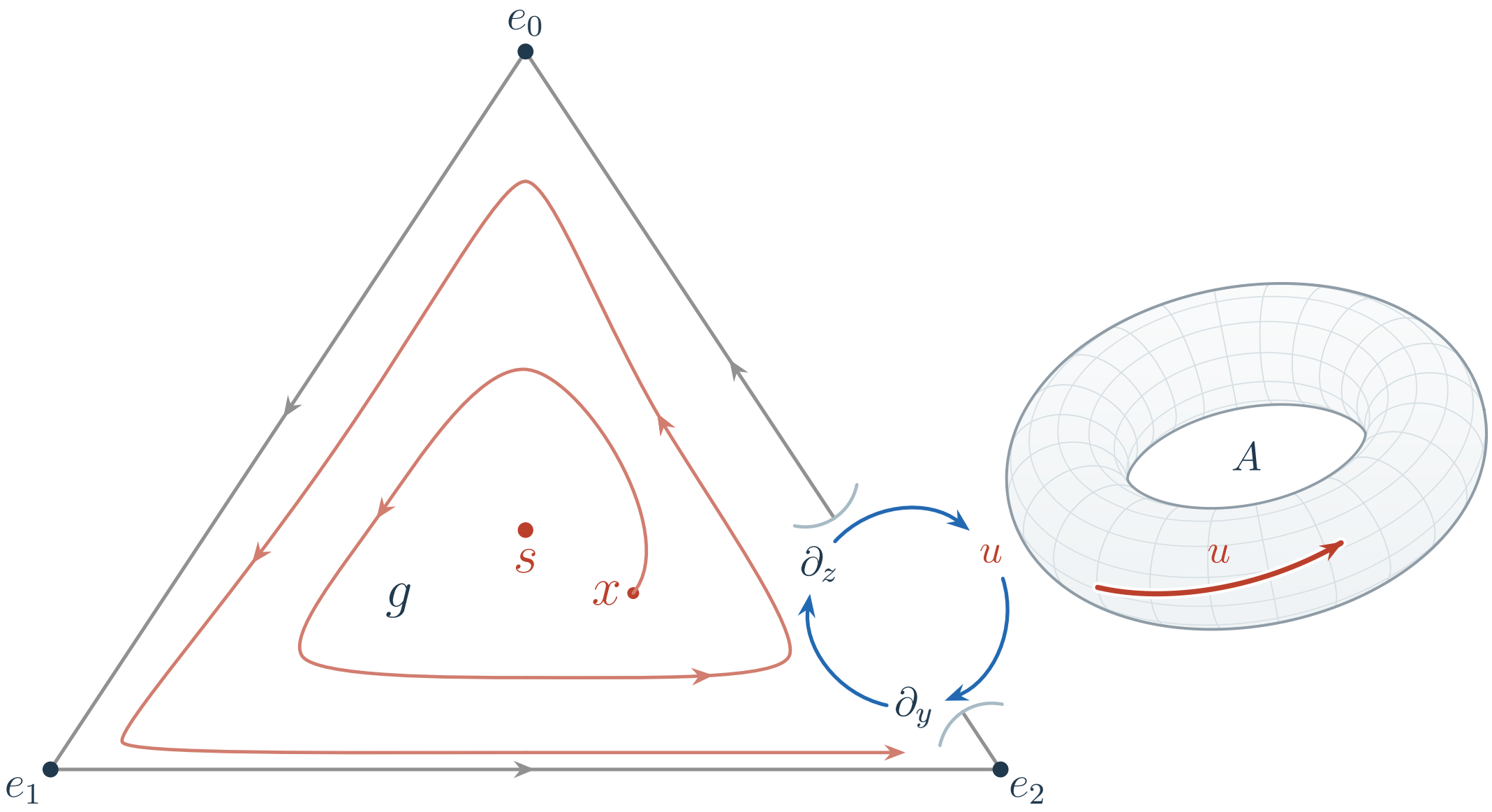

It is easy to construct a diffeomorphism $g$ of a triangular region $U$ on a surface such that, for Lebesgue almost every $x\in U$, the empirical measures $\frac{1}{n}\sum_{j=0}^{n-1}\delta_{g^j(x)}$ do not converge. As illustrated in Figure~\ref{fig:saddle-cycle}, the three vertices $e_0,e_1,e_2$ are hyperbolic saddles, and there is a source $s$ at the center of $U$. For Lebesgue almost every $x\in U$, the forward orbit of $x$ approaches the boundary of $U$, visiting neighbourhoods of the three vertices in cyclic order. Since contraction is much stronger than expansion at each saddle, the times spent near successive vertices grow geometrically, preventing the empirical measures from converging. Thus $g$ has no physical measure. The drawback is that, for Lebesgue almost every $x\in U$, the upper Lyapunov exponents of $g$ in the two coordinate directions $\partial_y$ and $\partial_z$ are both nonpositive.

To address this issue, we start with the product $A\times g$ on $\mathbb T^2\times U$, where $A$ is a linear Anosov automorphism of $\mathbb T^2$ with expanding direction $u$. We modify the product dynamics so that, after each complete circuit around the three vertices, the derivative cyclically permutes the three coordinate directions
$$
u\longmapsto\partial_y\longmapsto\partial_z\longmapsto u.
$$
Consequently, each of the three directions experiences the strong expansion of $A$ in turn. Since the times spent near successive vertices grow geometrically, each direction experiences this expansion for a positive proportion of every sufficiently long initial orbit segment. Taking the expanding eigenvalue of $A$ sufficiently large, we obtain~\eqref{positive exponent formula}.

The main difficulty is to realize this cyclic permutation without destroying the mechanism that prevents the empirical measures of $g$ from converging.  Indeed, interchanging a torus direction with a surface direction necessarily alters the dynamics in the surface coordinate. Fortunately, with a careful choice of parameters, we can make the interchanging operation gentle enough to preserve the long-term behavior of the surface dynamics.

Our example illustrates the essential difference between
\eqref{positive exponent formula} and \eqref{abv inequality}. At every iterate near a saddle, there is a contracting direction in $E^{cu}$, so the expansion condition of Alves--Bonatti--Viana~\eqref{abv inequality} fails. However, due to the cyclic permutation, each of
the three directions experiences the expansion of $A$ in turn,
which is much stronger than the accumulated contraction. Thus,
\eqref{positive exponent formula} holds for Lebesgue almost every $x$.

The same phenomenon explains why the expansion in~\eqref{positive exponent formula} need not carry over to the limit measures. Indeed, for Lebesgue almost every $x$, every weak $*$ limit of $\frac1n\sum_{j=0}^{n-1}\delta_{f^j(x)}$ is supported on the invariant tori over the vertices, where the interchanges never occur. Hence, although all three directions in $E^{cu}$ have positive lower Lyapunov exponents at $x$, every limit measure has a negative Lyapunov exponent along $E^{cu}$.

\subsection{The significant role of AI}

\smallskip
The basic idea behind the example in Theorem~\ref{thm:main} is quite natural and intuitive. The choice of parameters, however, is rather delicate and requires repeated adjustments to ensure that all the estimates hold simultaneously. AI helped us coordinate the massive adjustments to the parameters to ensure that all the estimates held simultaneously, saving us considerable time and effort. It also helped us check the proof and improve its presentation.

\smallskip
Our initial attempt was to show that Lebesgue almost every point visits some Pesin set with positive frequency, in the hope of following a strategy similar to that of Climenhaga--Luzzatto--Pesin~\cite{CLP22} and Ben Ovadia~\cite{BO21}. AI assisted us throughout the process of exploring and testing various approaches, which gradually led us to realize that an SRB measure need not exist in this setting. The authors take full
responsibility for the mathematical content and the final text.

%
%
%

\section{Construction of the component maps}
\subsection{Conventions}
\subsubsection{Coordinates and constants}

\begin{enumerate}
	\item On $\T^2=\R^2/\Z^2$ take the automorphism
	$A=\left(\begin{smallmatrix}5&3\\3&2\end{smallmatrix}\right)^{1000}$
	and unit eigenvectors $e_u,e_v$ for the eigenvalues
	$\lambda=\bigl(\left(7+3\sqrt5\right)/2\bigr)^{1000}$ and $\lambda^{-1}$, respectively.
	Use $(u,v)$ along these vectors on the universal cover. The open disc
	$V$ of radius $1/2$ about the origin projects injectively to $\T^2$.
	Identify $V$ with this chart and fix
	$$
	 h=1/10,\qquad \Omega=[-h,h]^2\subset V .
	$$

	\item For each vertex $\alpha$, we choose a small neighbourhood $V_\alpha$
	and smooth local coordinates $(y_\alpha,z_\alpha)$ centered at $\alpha$
	which identify $\overline{V_\alpha}$ with the square $[-2,2]^2$.
	We simply write $(y,z)$ for these coordinates and use them as
	Cartesian coordinates on the square.
	The $y$-axis and the $z$-axis correspond to the stable and unstable
	directions at $\alpha$, respectively.
	In particular, the incoming edges lie on $\{z=0\}$ and the outgoing
	edges lie on $\{y=0\}$. 
	
	We also fix the following constants for the sphere dynamics (see Section~\ref{sphere dynamics}).

	$$
	q=2^{1/200},\qquad T=10,\qquad \delta=1/10,\qquad \varepsilon=\frac{1}{100}, \quad \rho=\varepsilon^2=\frac{1}{10000}.
	$$

\end{enumerate}
\subsubsection{Terminology on the sphere}

Write $x=(x_0,x_1,x_2)\in S^2$. Indices are taken modulo $3$,
and signs are chosen independently.

\begin{enumerate}
	\item \textbf{Spherical triangle.}
	An open spherical triangle is any one of the eight sets
	$$
	U=\left\{x\in S^2 \;\middle|\;
	\pm x_0>0,\ \pm x_1>0,\ \pm x_2>0\right\}.
	$$
	
	\item \textbf{Barycentre.}
	The barycentre $s_U$ of $U$ is given by
	$$
	\left\{s_U\right\}
	=U\cap\left\{\frac{1}{\sqrt{3}}(\pm1,\pm1,\pm1)\right\}.
	$$
	
	\item \textbf{Vertex.}
	Let $e_0=(1,0,0)$, $e_1=(0,1,0)$ and $e_2=(0,0,1)$. The vertices of $U$ are the three points in
	$$
	\overline U\cap\{\pm e_0,\pm e_1,\pm e_2\}.
	$$
	
	\item \textbf{Edge.}
	The boundary $\partial U$ consists of three arcs. Each of these arcs is called an edge of $U$. We use $\alpha\to\alpha'$ to denote the oriented edge from the vertex $\alpha$ to the vertex $\alpha'$. Each edge joining $\pm e_i$ to $\pm e_{i+1}$ is oriented from $\pm e_i$ to $\pm e_{i+1}$.
\end{enumerate}
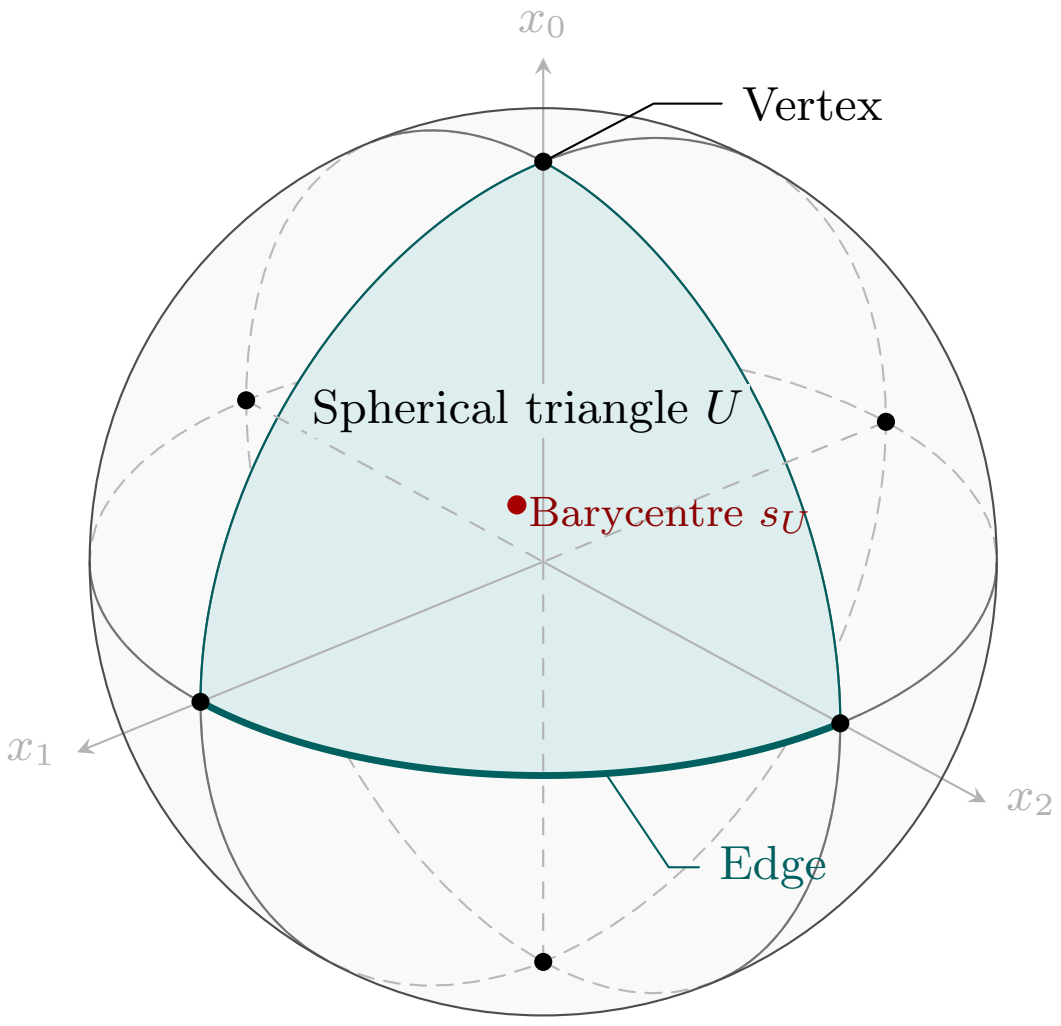
\begin{figure}[htbp]
	\centering
	\begin{tikzpicture}[
		font=\footnotesize, line cap=round, line join=round, >=stealth,
		samples=80, variable=\t,
		axis/.style={gray!60,thin},
		back/.style={gray!55,thin,densely dashed},
		front/.style={black!55,thin}]
		
		\colorlet{region}{teal!13}
		\colorlet{edge}{teal!75!black}
		\fill[gray!5] (0,0) circle[radius=3cm];
		
		\begin{scope}[x={(0cm,2.646cm)},
			y={(-2.267cm,-0.926cm)},
			z={(1.965cm,-1.068cm)}]
			
			\def\arcXY#1#2{plot[domain=#1:#2] ({cos(\t)},{sin(\t)},0)}
			\def\arcYZ#1#2{plot[domain=#1:#2] (0,{cos(\t)},{sin(\t)})}
			\def\arcZX#1#2{plot[domain=#1:#2] ({sin(\t)},0,{cos(\t)})}
			
			\foreach \curve in {\arcXY,\arcYZ,\arcZX}
			\draw[back] \curve{0}{360};
			
			\fill[region,domain=0:90]
			plot ({cos(\t)},{sin(\t)},0)
			-- plot (0,{cos(\t)},{sin(\t)})
			-- plot ({sin(\t)},0,{cos(\t)}) -- cycle;
			
			\draw[front] \arcXY{-39.19}{140.81};
			\draw[front] \arcYZ{-40.91}{139.09};
			\draw[front] \arcZX{-54.75}{125.25};
			
			\draw[edge] \arcXY{0}{90};
			\draw[edge] \arcZX{0}{90};
			\draw[edge,line width=1.3pt] \arcYZ{0}{90};
			
			\draw[axis,dashed] (-1,0,0) -- (0,0,0)
			(0,-1,0) -- (0,0,0)
			(0,0,-1) -- (0,0,0);
			\draw[axis,->] (0,0,0) -- (1.26,0,0) node[above] {$x_0$};
			\draw[axis,->] (0,0,0) -- (0,1.36,0) node[left]  {$x_1$};
			\draw[axis,->] (0,0,0) -- (0,0,1.49) node[right] {$x_2$};
			
			\foreach \p in {(1,0,0),(-1,0,0),(0,1,0),(0,-1,0),(0,0,1),(0,0,-1)}
			\fill[black] \p circle[radius=1.7pt];
			
			\pgfmathsetmacro{\bary}{1/sqrt(3)}
			\coordinate (B) at (\bary,\bary,\bary);
			\coordinate (V) at (1,0,0);
			\coordinate (E) at (0,{cos(57)},{sin(57)});
		\end{scope}
		
		\draw[black!70] (0,0) circle[radius=3cm];
		
		\node[fill=region,inner sep=1pt] at (-0.1,1)
		{Spherical triangle $U$};
		
		\fill[red!65!black] (B) circle[radius=1.8pt]
		node[right,inner xsep=2pt,yshift=-2pt,font=\scriptsize,
		text=red!55!black] {Barycentre $s_U$};
		
		\draw[thin] (V) -- (0.73,3.03) -- (1.18,3.03)
		node[right] {Vertex};
		
		\draw[edge,thin] (E) -- (0.83,-2.02) -- (1.03,-2.02)
		node[right] {Edge};
	\end{tikzpicture}
	
	\captionsetup{justification=centering}
	\caption{Spherical triangles, barycentres, vertices, edges.}
	\label{fig:spherical-triangle}
\end{figure}

\subsection{The sphere dynamics}\label{sphere dynamics}
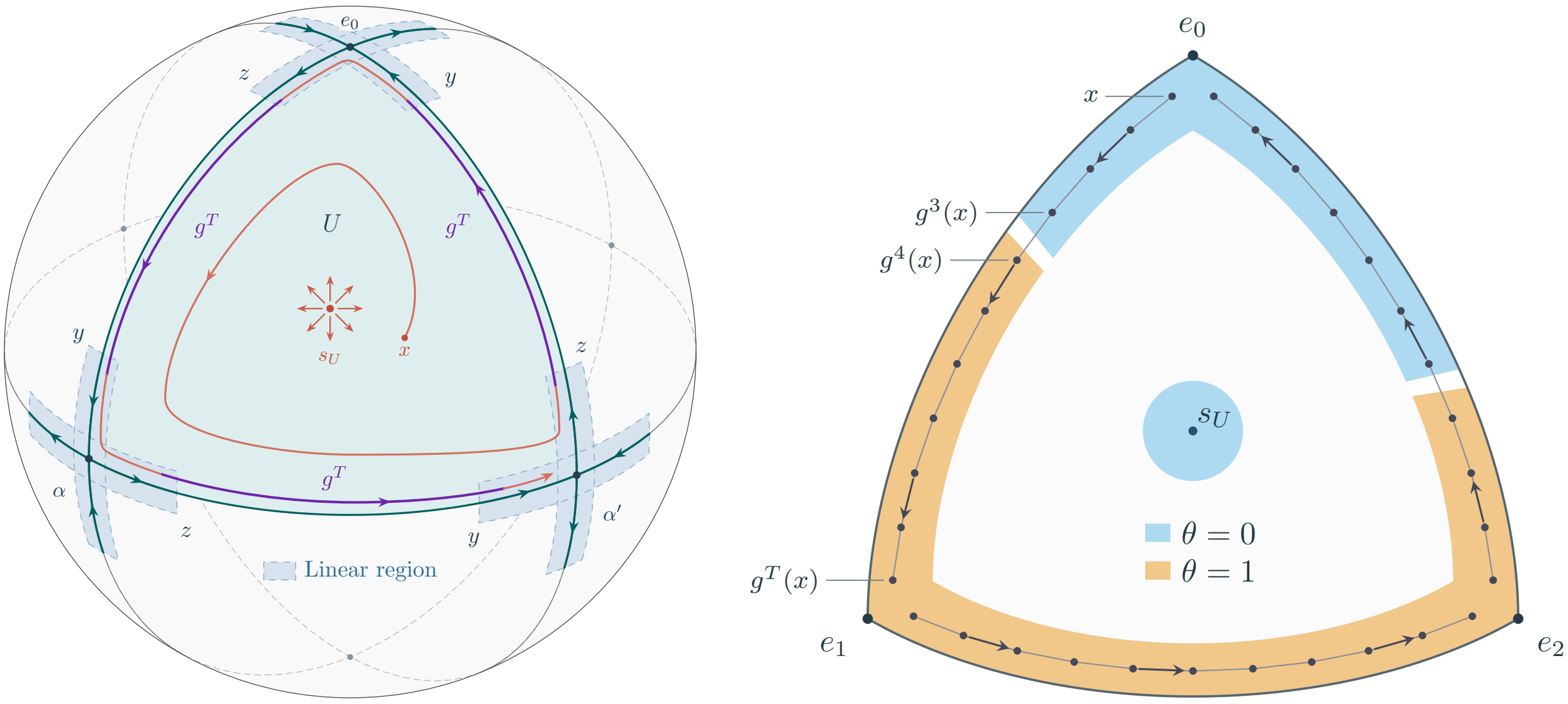
\begin{figure}[htbp]
	\centering
	\captionsetup{skip=5pt}
	\definecolor{stInk}{HTML}{253E53}
	\definecolor{stBlue}{HTML}{27669E}
	\definecolor{stRed}{HTML}{C74A36}
	\definecolor{stPurple}{HTML}{7024AA}
	
	\begin{minipage}[c]{.44\linewidth}
		\centering
		\resizebox{\linewidth}{!}{%
			\begin{tikzpicture}[
				scale=.88,font=\small,
				line cap=round,line join=round,
				every node/.style={text=stInk,inner sep=2pt},
				edge line/.style={draw=teal!75!black,line width=.95pt},
				orbit/.style={draw=stRed!79,line width=.95pt},
				transit/.style={draw=stPurple,line width=1.2pt,arrow at=.67},
				linear/.style={fill=stBlue!19,draw=stBlue!58,thin,dashed},
				arrow at/.style={
					postaction={decorate},
					decoration={markings,
						mark=at position #1 with {
							\arrow{Stealth[length=2.1mm,width=1.6mm]}
						}
					}
				},
				samples=80,variable=\t
				]
				
				\def\rect#1#2{
					plot[domain=-#1:#1,samples=21]
					({-sin(#2)},{cos(#2)*cos(\t)},{cos(#2)*sin(\t)})
					-- plot[domain=-#2:#2,samples=21]
					({sin(\t)},{cos(\t)*cos(#1)},{cos(\t)*sin(#1)})
					-- plot[domain=#1:-#1,samples=21]
					({sin(#2)},{cos(#2)*cos(\t)},{cos(#2)*sin(\t)})
					-- plot[domain=#2:-#2,samples=21]
					({sin(\t)},{cos(\t)*cos(#1)},{-cos(\t)*sin(#1)})
					-- cycle}
				
				\def\linearregions{
					\path[linear] \rect{19}{4} \rect{4}{19};
				}
				
				\fill[gray!5] (0,0) circle (6.6cm);
				
				\begin{scope}[
					x={(0cm,5.821cm)},
					y={(-4.987cm,-2.037cm)},
					z={(4.323cm,-2.350cm)}]
					
					\def\arcXY#1#2{plot[domain=#1:#2] ({cos(\t)},{sin(\t)},0)}
					\def\arcYZ#1#2{plot[domain=#1:#2] (0,{cos(\t)},{sin(\t)})}
					\def\arcZX#1#2{plot[domain=#1:#2] ({sin(\t)},0,{cos(\t)})}
					
					\foreach \curve in {\arcXY,\arcYZ,\arcZX}
					\draw[gray!55,thin,densely dashed] \curve{0}{360};
					
					\fill[teal!13,domain=0:90]
					plot ({cos(\t)},{sin(\t)},0)
					-- plot (0,{cos(\t)},{sin(\t)})
					-- plot ({sin(\t)},0,{cos(\t)}) -- cycle;
					
					\draw[black!55,thin] \arcXY{-39.19}{140.81};
					\draw[black!55,thin] \arcYZ{-40.91}{139.09};
					\draw[black!55,thin] \arcZX{-54.75}{125.25};
					
					\linearregions
					
					\begin{scope}[
						x={(4.323cm,-2.350cm)},
						y={(0cm,5.821cm)},
						z={(-4.987cm,-2.037cm)}]
						\linearregions
					\end{scope}
					
					\begin{scope}[
						x={(-4.987cm,-2.037cm)},
						y={(4.323cm,-2.350cm)},
						z={(0cm,5.821cm)}]
						\linearregions
					\end{scope}
					
					\foreach \curve in {\arcXY,\arcYZ,\arcZX}{
						
						\draw[edge line] \curve{-19}{109};
						
						\draw[edge line,arrow at=.63] \curve{0}{-19};
						\draw[edge line,arrow at=.63] \curve{0}{19};
						
						\draw[edge line,arrow at=.52] \curve{71}{90};
						\draw[edge line,arrow at=.52] \curve{109}{90};
					}
					
					\coordinate (C) at (1,0,0);
					\coordinate (A) at (0,1,0);
					\coordinate (B) at (0,0,1);
					\coordinate (S) at ({1/sqrt(3)},{1/sqrt(3)},{1/sqrt(3)});
					
					\foreach \p in {(-1,0,0),(0,-1,0),(0,0,-1)}
					\fill[stInk!55] \p circle (1.6pt);
					
				\end{scope}
				
				\draw[black!70] (0,0) circle (6.6cm);
				
				\coordinate (X) at (1.04,.27);
				
				\draw[orbit,arrow at=.54] (X)
				.. controls (1.74,1.60) and (.39,3.59) .. (-.25,3.59)
				.. controls (-1.36,3.59) and (-3.53,.81) .. (-3.53,-.89)
				.. controls (-3.53,-1.55) and (-1.51,-1.96) .. (.05,-1.96);
				
				\draw[orbit] (.05,-1.96)
				.. controls (1.75,-1.96) and (3.99,-1.94) .. (3.99,-1.50)
				.. controls (3.99,-1.212) and (3.964,-.923) .. (3.917,-.635);
				
				\draw[transit] (3.917,-.635)
				.. controls (3.565,1.497) and (2.38,3.575) .. (1.077,4.808);
				
				\draw[orbit] (1.077,4.808)
				.. controls (.796,5.074) and (.479,5.301) .. (.18,5.48)
				.. controls (.02,5.58) and (-.07,5.59) .. (-.24,5.50)
				.. controls (-.612,5.303) and (-.974,5.068) .. (-1.321,4.801);
				
				\draw[transit] (-1.321,4.801)
				.. controls (-2.962,3.534) and (-4.261,1.549) .. (-4.644,-.433);
				
				\draw[orbit] (-4.644,-.433)
				.. controls (-4.720,-.824) and (-4.76,-1.215) .. (-4.76,-1.60)
				.. controls (-4.76,-1.84) and (-4.71,-1.88) .. (-4.50,-1.98)
				.. controls (-4.218,-2.114) and (-3.912,-2.232) .. (-3.589,-2.335);
				
				\draw[transit] (-3.589,-2.335)
				.. controls (-2.445,-2.700) and (-1.093,-2.870) .. (.10,-2.87)
				.. controls (1.120,-2.870) and (2.140,-2.778) .. (2.934,-2.605);
				
				\draw[orbit,-{Stealth[length=2.1mm,width=1.6mm]}]
				(2.934,-2.605)
				.. controls (3.307,-2.524) and (3.630,-2.425) .. (3.88,-2.31);
				
				\foreach \p in {(-2.73,2.41),(2.06,2.41),(-.30,-2.41)}
				\node[text=stPurple,font=\normalsize] at \p {$g^T$};
				
				\begin{scope}[shift={(S)}]
					
					\foreach \a in {0,45,...,315}
					\draw[stRed!90,line width=.68pt,
					-{Stealth[length=1.65mm,width=1.25mm]}]
					(\a:.15)--(\a:.63);
					
					\fill[stRed] (0,0) circle (2.05pt);
					
					\node[text=stRed] at (0,-.94) {$s_U$};
					
				\end{scope}
				
				\foreach \p in {A,B,C}
				\fill[stInk] (\p) circle (2.1pt);
				
				\node[fill=gray!5,inner sep=.6pt] at (0,6.28) {$e_0$};
				\node at (-5.55,-2.67) {$\alpha$};
				\node at (5.01,-3.06) {$\alpha'$};
				
				\fill[stRed] (X) circle (1.75pt)
				node[below=2pt,text=stRed] {$x$};
				
				\node[font=\large] at (-.34,2.46) {$U$};
				
				\begin{scope}[font=\normalsize]
					
					\node at (-2.02,5.30) {$z$};
					\node at (1.92,5.19) {$y$};
					
					\node at (-5.18,.30) {$y$};
					\node at (-3.13,-3.43) {$z$};
					
					\node at (2.36,-3.58) {$y$};
					\node at (4.41,.09) {$z$};
					
				\end{scope}
				
				\path[linear]
				(-1.65,-4.35) rectangle (-1.04,-4.01);
				
				\node[right=2pt,text=stBlue,font=\normalsize]
				at (-1.04,-4.18) {Linear region};
				
			\end{tikzpicture}%
		}
	\end{minipage}\hfill%
	\begin{minipage}[c]{.53\linewidth}
		\centering
		\resizebox{\linewidth}{!}{%
			\begin{tikzpicture}[
				scale=.90,font=\small,
				line cap=round,line join=round,>=stealth]
				
				\definecolor{bluePatch}{HTML}{ADDAF1}
				\definecolor{goldPatch}{HTML}{F1C78A}
				\definecolor{blueText}{HTML}{225475}
				\definecolor{ink}{HTML}{253A47}
				\definecolor{orbitInk}{HTML}{454858}
				\definecolor{paperTint}{HTML}{FAFBFA}
				
				\begin{scope}[
					x={(0cm,4.57238cm)},
					y={(-3.95980cm,-2.28619cm)},
					z={(3.95980cm,-2.28619cm)},
					variable=\t,samples=81]
					
					\coordinate (V0) at (1,0,0);
					\coordinate (V1) at (0,1,0);
					\coordinate (V2) at (0,0,1);
					
					\pgfmathsetmacro{\bary}{1/sqrt(3)}
					\coordinate (B) at (\bary,\bary,\bary);
					
					\def\triangleBoundary{(1,0,0)
						-- plot[domain=0:90] ({cos(\t)},{sin(\t)},0)
						-- plot[domain=0:90] (0,{cos(\t)},{sin(\t)})
						-- plot[domain=0:90] ({sin(\t)},0,{cos(\t)})
						-- cycle}
					
					\fill[goldPatch] \triangleBoundary;
					
					\fill[bluePatch] (0,0,0)
					-- plot[domain=35:90] ({sin(\t)},0,{cos(\t)})
					-- plot[domain=0:32.5] ({cos(\t)},{sin(\t)},0)
					-- cycle;
					
					\fill[white] (0,0,0)
					-- plot[domain=32.5:35] ({cos(\t)},{sin(\t)},0)
					-- cycle;
					
					\fill[white] (0,0,0)
					-- plot[domain=32.5:35] ({sin(\t)},0,{cos(\t)})
					-- cycle;
					
					\begin{scope}[scale=.80]
						\fill[paperTint] \triangleBoundary;
					\end{scope}
					
					\fill[bluePatch] (B) circle[radius=.61cm];
					
					\draw[ink!78,line width=.72pt] \triangleBoundary;
					
					\foreach \k in {0,...,10}{
						\pgfmathsetmacro{\ang}{7.5*(\k+1)}
						\pgfmathsetmacro{\a}{cos(3.8)*cos(\ang)}
						\pgfmathsetmacro{\b}{cos(3.8)*sin(\ang)}
						\pgfmathsetmacro{\c}{sin(3.8)}
						
						\coordinate (A\k) at (\a,\b,\c);
						\coordinate (B\k) at (\c,\a,\b);
						\coordinate (C\k) at (\b,\c,\a);
					}
					
				\end{scope}
				
				\foreach \row in {A,B,C}{
					
					\draw[orbitInk!62,line width=.42pt] (\row0)
					\foreach \k in {1,...,10}{--(\row\k)};
					
					\foreach \k/\j in {1/2,4/5,8/9}{
						\draw[orbitInk,->,line width=.62pt,
						shorten <=2pt,shorten >=2.6pt]
						(\row\k)--(\row\j);
					}
					
					\foreach \k in {0,...,10}{
						\fill[orbitInk] (\row\k) circle[radius=1.32pt];
					}
				}
				
				\foreach \pt/\sample in {
					A0/{x},A3/{g^3(x)},A4/{g^4(x)},A10/{g^T(x)}}{
					\draw[ink!65,line width=.36pt,shorten <=2.8pt]
					(\pt)--++(-23pt,0)
					node[anchor=east,inner sep=2pt,
					font=\scriptsize,text=ink] {$\sample$};
				}
				
				\fill[blueText] (B) circle[radius=1.55pt]
				node[above right,inner sep=1pt,text=ink] {$s_U$};
				
				\begin{scope}[shift={(0,-1.47)}]
					
					\foreach \col/\rowY/\val in {
						bluePatch/0.23/0,goldPatch/-0.23/1}{
						
						\fill[\col]
						(-0.58,{\rowY-0.11}) rectangle (-0.28,{\rowY+0.11});
						
						\node[anchor=west,inner sep=0pt,text=ink]
						at (-0.15,\rowY) {$\theta=\val$};
					}
					
				\end{scope}
				
				\foreach \k/\pos in {0/above,1/below left,2/below right}{
					\fill[ink] (V\k) circle[radius=1.8pt]
					node[\pos=2pt,text=ink] {$e_\k$};
				}
				
			\end{tikzpicture}%
		}
	\end{minipage}
	
	\caption{Sphere dynamics and function $\theta$.}
	\label{fig:sphere-map}
	\label{fig:theta-triangle}
\end{figure}

	The following construction is inspired by Buzzi's example of a diffeomorphism of the disc exhibiting a homoclinic loop~\cite[Proposition~2.1]{Buzzi14}. In our setting, the edges of each spherical triangle form a heteroclinic cycle, and the forward orbit of Lebesgue almost every point on $S^2$ approaches the union of the three coordinate great circles (see Figure~\ref{fig:sphere-map}).
\begin{Proposition}\label{prop:sphere-map}
	There exist a $C^\infty$ diffeomorphism $g\colon S^2\to S^2$
	and a $C^\infty$ function $\theta\colon S^2\to[0,1]$ with the following properties.
	\begin{enumerate}
		\item\label{locallinear}\textbf{Local linearity}
		
		\textbf{1)} Each barycentre is a source, each vertex is a hyperbolic saddle point and each edge $\alpha\to\alpha'$ is an unstable/stable manifold of $\alpha/\alpha'$.
		
		\textbf{2)} On the two rectangles $\{|z|\le\varepsilon,\ |y|\le q^4\}$ and $\{|y|\le\varepsilon,\ |z|\le q^4\}$ at each vertex, we have
		$$
		g(y,z)=\left(q^{-4}y,q^2z\right).
		$$
		
		\item \label{cbtv}\textbf{Connections between two vertices}
		
		\textbf{1)} At a vertex $\alpha$, suppose $x=(y,z)$ satisfies
		$|y|<\varepsilon$ and $q^{-1}\le |z|<q$.
		Let $\alpha'$ be the terminal vertex of the edge through $(0,z)$.
		In the chart at $\alpha'$, the point $g^T(x)=(y',z')$ satisfies
		\[
		q^{-2}\le|y'|\le q^2,\qquad |y|\le|z'|\le q^6|y|.
		\] Moreover, if $q^{-2\delta}\le|z|\le q^{2\delta}$, then
		\begin{equation}\label{transition}
		|y'|=|z|^{-\delta},\qquad z'=y .
		\end{equation}
		
		\textbf{2)} For any $1\le k\le T$,
		\[
		g^k\!\left(
		\left\{x=(y,z):~ |y|<\varepsilon,\ q^{-1}\le |z|<q\right\}
		\right)
		\cap
		\left\{x=(y',z'):~ |y'|\le \frac12,\ |z'|\le q^{2\delta}\right\}
		=\varnothing,
		\]
		where the first set is written in the vertex chart at $\alpha$ and the
		second in the vertex chart at $\alpha'$.
		
		\item\label{interior-to-saddle-exit} \textbf{From the interior to a saddle exit}
		
		\textbf{1)} For every $x\in U\setminus\{s_U\}$ and every $0<a\le\varepsilon$,
		there is an integer $n\ge0$ such that, in a vertex chart of $U$,
		the point $g^n(x)=(y,z)$ satisfies
		\begin{equation}\label{saddle-exit}
		0<|y|<a,\qquad q^{-1}\le |z|<q.
		\end{equation}
		
		\textbf{2)} For Lebesgue almost every $x\in U$ and every $0<a\le\varepsilon$,
		there exist integers $n,k\ge0$ such that, in a vertex chart of $U$,
		the point $g^n(x)=(y,z)$ satisfies both \eqref{saddle-exit} and
		\begin{equation}\label{narrow}
		q^{-2\delta}\le q^{2k}|y|\le q^{2\delta},\qquad
		q^{-2\delta}\le |z|\le q^{2\delta}.
		\end{equation}
		
		\item\label{theta} \textbf{Local constancy of $\theta$}
		
		\textbf{1)} The function $\theta$ equals $0$ near the barycentre $s_U$
		of each spherical triangle $U$ and $1$ near the great circle
		$\{x\in S^2\mid x_0=0\}$.
		
		\textbf{2)} At each vertex $\pm e_i$, $\theta$ is constant on a neighbourhood
		of the two rectangles in \ref{locallinear}, with value $0$ if $i=0$ and $1$
		if $i=1$ or $2$.
		
		\textbf{3)} If $x=(y,z)$ in a vertex chart satisfies
		$|y|<\varepsilon$ and $q^{-2\delta}\le |z|\le q^{2\delta}$,
		then $\theta$ is locally constant at each of the points
		$x,g(x),\ldots,g^T(x)$.
	\end{enumerate}
\end{Proposition}

We briefly describe the four properties of the above proposition in turn. Its proof is given in Appendix.

\begin{enumerate}
	\item The three edges of each spherical triangle form a heteroclinic cycle surrounding a source. Near each vertex, $g$ is linear, with contraction stronger than expansion. As a consequence, Lebesgue almost every point lies outside the basin of every invariant probability measure (all such measures are supported on the saddles and sources). See Figure~\ref{fig:sphere-map}.
	
	\item The passage from one vertex neighbourhood to the next takes $T$ iterates. Along this passage, the stable and unstable coordinates ($y$ and $z$) exchange roles. We impose quantitative bounds on the dynamics during each passage to rule out any undesirable behavior. The exponent $-\delta$ is introduced for technical reasons explained in the remarks preceding Lemma~\ref{lem:saddle-residence-times}.
	
	\item For Lebesgue almost every initial point, the orbit comes arbitrarily close to the edges and visits a prescribed region infinitely often as it leaves saddle neighbourhoods (see Lemma~\ref{lem:saddle-residence-times} for details).
	
	\item The function $\theta$ is locally constant near the sources and saddles, as well as along certain orbit segments connecting successive vertex neighbourhoods. See Figure~\ref{fig:theta-triangle}. It will be used to assign different torus dynamics to different points on the sphere (see Lemma~\ref{lem:coupling-map}).
\end{enumerate}

\subsection{The torus dynamics}

%

We use a local modification of a hyperbolic toral automorphism
of derived-from-Anosov type \cite{Smale1967}.
A related construction producing an interval of fixed points
appears in \cite[Section~7]{RHUY2022}.
Here we construct an attracting fixed interval and prove the
uniform derivative and entrance-time estimates needed below.

\begin{lemma}\label{lem:torus-map}
	There is a $C^\infty$ diffeomorphism $\mathcal{Q}:\T^2\to\T^2$ of the form
	\[
	\mathcal{Q}(p)=A(p)+\psi(p)e_u\qquad(p\in\T^2),
	\]
	where $\psi\colon\T^2\to\R$ is a $C^\infty$ function.
	The map $\mathcal{Q}$ has the following properties.
	\begin{enumerate}
		\item\label{local-formula} On $\Omega$,
		$$
		\mathcal{Q}(u,v)=\left(P(u),\lambda^{-1}v\right),
		$$
		where $P:[-h,h]\to[-h,h]$ is $1$-Lipschitz and fixes every point of $[-h/4,h/4]$.
		\item\label{der} We have
		\begin{equation}\label{eq:torus-horizontal-growth}
			\liminf_{n\to\infty}\inf_{p\in\T^2}
			\frac1n\log\|D\mathcal{Q}_p^ne_u\|\ge0.
		\end{equation}
		\item \label{Qtail-l}There is $C>0$ such that every horizontal arc $I$ of length one satisfies
		\begin{equation}\label{Qtail}
			|I\cap \mathcal{Q}^{-n}\left(\T^2\setminus \Omega\right)|\le C/n^2\qquad(n\ge1),
		\end{equation}
		where $|\cdot|$ denotes arc length.
	\end{enumerate}
\end{lemma}

\begin{figure}[htbp]
	\centering
	\begingroup
	\usetikzlibrary{svg.path,arrows.meta}
	\definecolor{dfgrey}{HTML}{536779}
	\definecolor{dfink}{HTML}{253E53}
	\definecolor{region}{HTML}{315390}
	\definecolor{imageR}{HTML}{AA4824}
	
	\begin{tikzpicture}[
		x=1.10cm,y=1.10cm,font=\small,
		line cap=round,line join=round,
		qaxis/.style={
			draw=dfgrey!82,line width=.45pt,
			-{Stealth[length=1.65mm]}
		}
		]
		
		\def\Qband#1#2{%
			\path[even odd rule,fill=dfgrey!#1!white]
			svg[scale={1.10cm/(1000pt)}]{#2};}
		\def\Qoutline#1{%
			\draw[dfgrey!65,line width=.43pt]
			svg[scale={1.10cm/(1000pt)}]{#1};}
		\def\Qgrid#1{%
			\draw[dfgrey!35,line width=.21pt]
			svg[scale={1.10cm/(1000pt)}]{#1};}
		
		\Qband{29}{M-217,-1947 l 429,-4 397,37 462,95 377,123 396,189 321,217 213,194 217,274 160,321 75,303 10,302
			-66,340 -123,284 -151,226 -278,289 -283,208 -274,151 -292,123 -595,160 -566,66 -424,0 -397,-37
			-594,-133 -292,-104 -349,-170 -208,-132 -264,-217 -279,-336 -113,-208 -85,-236 -47,-274 0,-208
			28,-198 76,-246 141,-274 142,-189 137,-147 264,-217 311,-189 246,-113 292,-104 330,-85 415,-66 z
			M-90,-515 l -481,57 -443,141 -264,161 -118,128 -19,85 240,175 274,132 377,104 434,47 425,-19 424,-85
			350,-142 306,-212 -19,-85 -118,-128 -169,-113 -208,-95 -491,-123 z}
		
		\Qband{26}{M-212,-1947 l 424,0 397,38 462,95 424,141 349,171 321,217 208,189 217,274 160,321 76,303 9,302
			-66,340 -123,284 -151,226 -273,284 -283,208 -274,151 -292,123 -595,160 -566,67 -424,0 -397,-38
			-594,-132 -292,-104 -349,-170 -208,-133 -264,-217 -274,-331 -113,-208 -85,-236 -47,-274 0,-208
			28,-198 76,-246 141,-274 142,-189 132,-142 264,-217 311,-189 246,-114 292,-104 330,-85 z
			M-90,-520 l -481,57 -443,142 -264,160 -123,133 -19,85 311,217 293,123 406,94 377,29 443,-29
			349,-75 350,-142 311,-217 -19,-85 -123,-133 -169,-113 -208,-95 -491,-122 z}
		
		\Qband{23}{M-212,-1947 l 424,0 397,38 462,95 424,141 349,171 321,217 208,189 217,274 160,321 76,303 9,302
			-66,340 -123,284 -151,226 -273,284 -283,208 -274,151 -292,123 -595,160 -566,67 -424,0 -397,-38
			-594,-132 -292,-104 -349,-171 -208,-132 -264,-217 -274,-331 -113,-208 -85,-236 -47,-274 0,-208
			28,-198 76,-246 141,-274 142,-189 132,-142 264,-217 311,-189 246,-114 292,-104 330,-85 z
			M-90,-520 l -481,57 -443,142 -264,160 -123,133 -19,85 245,179 331,151 434,104 377,29 443,-29
			349,-75 350,-142 311,-217 -19,-85 -123,-133 -169,-113 -208,-95 -491,-122 z}
		
		\Qband{19}{M-212,-1947 l 424,0 453,48 405,85 444,151 359,179 300,208 266,256 179,247 132,274 76,301 9,302
			-66,340 -123,284 -151,226 -273,284 -283,208 -274,151 -292,123 -595,160 -566,67 -424,0 -397,-38
			-594,-132 -292,-104 -349,-171 -208,-132 -264,-217 -274,-331 -113,-208 -85,-236 -47,-274 0,-208
			28,-198 76,-246 141,-274 142,-189 132,-142 264,-217 311,-189 246,-114 292,-104 330,-85 z
			M-90,-520 l -320,29 -246,47 -245,75 -208,95 -169,113 -123,133 -19,37 13,133 63,68 113,62
			472,159 434,73 415,16 434,-48 377,-103 274,-133 245,-179 -19,-85 -123,-133 -169,-113 -208,-95
			-491,-122 z}
		
		\Qband{16}{M-198,-1937 l 493,9 382,48 414,94 378,132 360,180 303,208 260,243 198,261 132,258 85,293 19,345
			-48,272 -132,322 -151,226 -273,284 -283,208 -274,151 -292,123 -595,160 -566,67 -424,0 -397,-38
			-594,-132 -292,-104 -349,-171 -208,-132 -264,-217 -274,-331 -113,-208 -85,-236 -47,-274 0,-208
			28,-198 76,-246 141,-274 142,-189 132,-142 264,-217 226,-142 315,-151 289,-104 330,-85 341,-57 z
			M-90,-520 l -320,29 -246,47 -245,75 -208,95 -169,113 -156,180 -47,142 29,122 60,70 95,57 330,87
			575,66 519,-6 406,-60 349,-103 274,-134 264,-203 -19,-85 -123,-133 -169,-113 -208,-95 -491,-122 z}
		
		\Qband{13}{M-309,-1890 l 424,0 399,40 407,83 382,123 351,160 305,189 272,227 227,258 170,280 103,277 47,300
			-18,286 -85,291 -132,247 -189,236 -265,235 -245,160 -283,142 -603,199 -349,66 -397,38 -670,-19
			-613,-114 -302,-94 -292,-123 -274,-151 -226,-161 -208,-189 -151,-179 -122,-189 -123,-284 -57,-246
			-9,-302 85,-397 94,-206 151,-227 173,-190 214,-180 248,-161 265,-132 299,-113 309,-85 360,-65 z
			M-99,-511 l -311,20 -349,75 -255,95 -246,137 -181,156 -105,160 -30,161 51,151 77,83 104,64 301,81
			529,25 585,-35 462,-81 387,-124 321,-173 111,-95 58,-85 10,-95 -142,-170 -169,-113 -161,-76 -292,-94
			-246,-47 -320,-29 z}
		
		\Qband{10}{M-213,-1805 l 416,18 390,58 374,95 373,141 326,170 297,208 249,233 195,249 149,274 89,283 27,284
			-32,274 -97,273 -151,245 -209,228 -254,199 -259,151 -276,123 -314,104 -329,75 -612,67 -299,0
			-438,-38 -633,-142 -330,-123 -283,-142 -208,-132 -264,-217 -274,-331 -113,-208 -85,-240 -38,-207
			0,-283 48,-240 75,-201 123,-216 151,-191 197,-189 219,-160 249,-142 282,-123 298,-96 330,-73 z
			M-165,-520 l -377,42 -340,85 -302,126 -240,154 -175,179 -96,199 -6,189 83,176 90,88 118,74 301,93
			387,23 529,-43 585,-103 481,-142 405,-195 132,-98 69,-91 13,-132 -74,-142 -158,-147 -227,-131
			-255,-96 -283,-67 -311,-38 z}
		
		\Qband{7}{M-419,-1654 l 377,5 369,43 376,83 342,115 323,151 288,180 255,208 216,236 169,255 115,262 60,267
			5,265 -54,255 -107,236 -167,227 -213,198 -220,152 -252,132 -289,113 -300,85 -641,95 -658,-10
			-643,-113 -554,-198 -251,-133 -225,-151 -199,-170 -169,-189 -133,-199 -104,-226 -57,-210 -21,-225
			21,-236 57,-210 94,-206 133,-198 162,-180 202,-170 234,-151 251,-125 273,-103 311,-83 z
			M-231,-558 l -406,52 -406,113 -330,155 -257,191 -179,227 -77,236 29,236 135,212 236,171 311,107
			368,36 444,-32 688,-137 651,-200 453,-208 123,-92 80,-103 30,-85 3,-94 -73,-189 -172,-186
			-245,-158 -302,-124 -340,-85 -387,-45 z}
		
		\Qband{4}{M-546,-1408 l 371,7 359,48 344,87 316,123 306,170 249,198 180,217 49,104 2,67 -31,24 -66,-4
			-679,-205 -595,-86 -603,10 -566,102 -491,184 -217,123 -180,135 -167,170 -120,180 -75,179 -71,287
			-47,22 -76,-43 -104,-123 -83,-171 -45,-180 -9,-179 24,-181 60,-188 93,-179 126,-170 317,-284
			414,-227 486,-151 z M1676,1021 l 102,-3 27,50 -51,104 -116,123 -298,198 -375,151 -385,90 -405,38
			-425,-22 -132,-30 -56,-38 43,-38 106,-38 z}
		
		\Qband{2}{M-709,-1115 l 393,34 123,43 49,55 -96,66 -878,224 -755,276 -94,17 -50,-25 12,-95 94,-132 151,-132
			183,-114 402,-152 z}
		
		\Qoutline{M-217,-1947 l 429,-4 397,37 462,95 377,123 396,189 321,217 213,194 217,274 160,321 75,303 10,302
			-19,151 -47,189 -123,284 -151,226 -122,142 -156,147 -283,208 -274,151 -292,123 -302,94 -293,66
			-320,47 -246,19 -424,0 -397,-37 -264,-48 -330,-85 -292,-104 -349,-170 -208,-132 -264,-217 -184,-204
			-95,-132 -113,-208 -85,-236 -47,-274 0,-208 28,-198 76,-246 141,-274 142,-189 137,-147 264,-217
			311,-189 246,-113 292,-104 330,-85 415,-66 z}
		\Qoutline{M-90,-515 l -245,19 -236,38 -188,47 -255,94 -189,104 -75,57 -118,128 -19,37 0,48 42,14 198,161
			274,132 377,104 434,47 425,-19 189,-28 235,-57 189,-66 161,-76 122,-75 142,-123 42,-14 0,-48 -19,-37
			-118,-128 -169,-113 -208,-95 -245,-75 -246,-48 -320,-28 z}
		
		\Qgrid{M-2835,68 l 28,107 49,97 73,91 88,76 105,63 116,46 124,28 133,10 129,-10 128,-29 116,-46 104,-63
			89,-76 72,-92 49,-97 27,-106}
		\Qgrid{M-2573,-843 l -36,91 -15,105 8,107 30,112 51,111 69,103 88,97 103,85 113,70 121,52 123,33 118,13
			113,-7 108,-28 94,-47 78,-65}
		\Qgrid{M-1889,-1474 l -54,58 -38,77 -22,93 -5,106 43,235 109,244 156,212 183,153 95,49 91,27 86,4 77,-18}
		\Qgrid{M-995,-1833 l -35,31 -27,54 -29,171 10,228 46,262 78,254 97,212 101,137 49,36 47,12}
		\Qgrid{M0,-1950 l 0,1437}
		\Qgrid{M995,-1833 l 36,33 27,54 28,169 -10,228 -46,262 -78,254 -97,212 -101,137 -49,36 -47,12}
		\Qgrid{M1889,-1474 l 54,58 38,77 22,93 5,109 -45,236 -107,240 -156,212 -183,153 -95,49 -91,27 -86,4 -77,-18}
		\Qgrid{M2573,-843 l 36,91 15,105 -8,107 -30,112 -51,111 -69,103 -88,97 -103,85 -113,70 -121,52 -123,33
			-118,13 -113,-7 -108,-28 -94,-47 -78,-65}
		\Qgrid{M2835,68 l -28,107 -49,97 -73,91 -88,76 -105,63 -116,46 -124,28 -133,10 -129,-10 -128,-29 -116,-46
			-104,-63 -89,-76 -72,-92 -49,-97 -27,-106}
		\Qgrid{M1293,311 l 13,-112 37,-98}
		\Qgrid{M2509,933 l -64,56 -80,44 -90,30 -95,14 -206,-16 -209,-75 -189,-127 -151,-166 -97,-187 -26,-98
			-9,-97}
		\Qgrid{M990,575 l 8,-97 22,-85 38,-70 52,-56}
		\Qgrid{M1829,1509 l -121,18 -140,-35 -146,-86 -136,-127 -120,-159 -96,-182 -60,-188 -20,-175}
		\Qgrid{M536,752 l 24,-206 28,-65 39,-37}
		\Qgrid{M964,1840 l -67,-25 -73,-74 -74,-117 -69,-152 -60,-177 -46,-188 -29,-185 -10,-170}
		\Qgrid{M0,813 l 0,-299}
		\Qgrid{M0,1950 l 0,-1137}
		\Qgrid{M-536,752 l -24,-206 -28,-65 -39,-37}
		\Qgrid{M-964,1840 l 67,-25 73,-74 74,-117 69,-152 60,-177 46,-188 29,-185 10,-170}
		\Qgrid{M-990,575 l -8,-97 -22,-85 -39,-72 -51,-54}
		\Qgrid{M-1829,1509 l 121,18 140,-35 143,-84 139,-129 120,-159 96,-182 59,-184 21,-179}
		\Qgrid{M-1293,311 l -13,-112 -37,-98}
		\Qgrid{M-2509,933 l 64,56 80,44 87,29 98,15 206,-16 209,-75 189,-127 151,-166 97,-187 26,-98 9,-97}
		\Qgrid{M1395,66 l -44,148 -92,141 -134,129 -174,113 -206,92 -231,68 -249,42 -259,14 -258,-13 -250,-41
			-233,-67 -207,-90 -175,-112 -137,-128 -93,-141 -48,-153}
		\Qgrid{M1113,265 l -238,115 -273,85 -296,52 -308,18 -308,-18 -288,-51 -273,-85 -239,-114}
		\Qgrid{M-2624,-763 l 174,-221 229,-204 278,-181 335,-161 360,-124 403,-95 407,-56 434,-20 417,17 408,54
			405,93 361,123 326,152 293,187 240,211 175,221}
		\Qgrid{M-2797,200 l 15,-165 43,-163 77,-170 101,-154 127,-148 153,-140 176,-130 211,-125 219,-106 236,-92
			251,-78 279,-65 274,-46 297,-31 300,-11 285,6 282,23 276,39 268,56 272,76 242,87 226,100 218,121
			185,125 171,145 136,145 109,153 83,158 54,162 25,165 -3,166 -35,173}
		\Qgrid{M-2754,481 l -31,-135 -12,-146}
		\Qgrid{M-2480,507 l 11,-137 37,-145 58,-134 85,-138 102,-125 122,-119 150,-117 160,-103 176,-93 202,-87
			432,-134 469,-82 472,-26 473,25 469,82 432,133 192,81 188,98 160,102 151,118 122,118 103,125 86,137
			58,134 38,145 12,138 -11,138 -36,145 -57,134 -79,130 -100,126 -128,126 -150,118 -159,103 -365,176
			-430,136 -467,84 -487,29 -472,-25 -470,-80 -433,-132 -192,-82 -188,-97 -171,-109 -142,-110 -123,-118
			-109,-133 -81,-129 -62,-143 -37,-145 -11,-138}
		\Qgrid{M-1995,577 l 9,-111 28,-110 48,-114 64,-105 87,-107 98,-95 249,-177 305,-145 347,-108 365,-64
			392,-23 392,22 365,64 348,107 305,145 251,176 98,95 87,107 68,111 46,108 28,110 10,111 -9,111
			-26,109 -49,115 -63,105 -80,101 -104,101 -248,178 -304,145 -346,109 -365,65 -392,23 -380,-20
			-378,-65 -348,-106 -306,-144 -251,-176 -99,-95 -88,-107 -65,-104 -50,-114 -29,-110 -10,-118}
		\Qgrid{M-1568,377 l 12,-115 39,-117 66,-114 86,-103}
		\Qgrid{M1367,-70 l 79,93 59,98 41,101 20,103 0,103 -20,103 -41,101 -63,103 -79,93 -97,87 -242,152 -295,116
			-332,75 -352,30 -355,-18 -339,-64 -313,-110 -255,-144 -104,-84 -88,-91 -69,-95 -50,-100 -30,-102
			-10,-103}
		
		\tikzset{declare function={
				qang(\s)=7.4964+25.7272*\s;
				qmer(\t)=42.3417+36.1311*\t;
				qrad(\t)=2.11925+.71928*cos(qmer(\t));
				qx(\s,\t)=qrad(\t)*sin(qang(\s));
				qy(\s,\t)=-.58100*qrad(\t)*cos(qang(\s))
				+sqrt(1-.58100^2)*.71928*sin(qmer(\t));
		}}
		
		\def\Qrect#1#2#3{%
			\path[#3,samples=28,variable=\k]
			plot[domain=-#1:#1]    ({qx(\k,-#2)},{qy(\k,-#2)})
			-- plot[domain=-#2:#2] ({qx(#1,\k)},{qy(#1,\k)})
			-- plot[domain=#1:-#1] ({qx(\k,#2)},{qy(\k,#2)})
			-- plot[domain=#2:-#2] ({qx(-#1,\k)},{qy(-#1,\k)})
			-- cycle;
		}
		
		\Qrect{1}{1}{draw=region,fill=region!13,line width=.9pt}
		
		\Qrect{.65}{.20}{draw=imageR,fill=imageR!35,line width=.8pt}
		
		\draw[region,line width=.55pt]
		({qx(-1,0)},{qy(-1,0)}) -- (-1.25,-.88)
		node[left,text=region,inner sep=2pt] {$\Omega$};
		
		\draw[imageR,line width=.55pt]
		({qx(.65,0)},{qy(.65,0)}) -- (1.72,-1.20)
		node[right,text=imageR,inner sep=2pt] {$\mathcal{Q}(\Omega)$};
		
		\node[below,text=region,font=\scriptsize,inner sep=1.7pt]
		at ({qx(0,-1)},{qy(0,-1)}) {$2h$};
		
		\node[left,text=region,font=\scriptsize,inner sep=1.7pt]
		at ({qx(-1,-.50)},{qy(-1,-.50)}) {$2h$};
		
		\coordinate (uvOrigin) at (0,{-0.933+0.004*0.025/0.473});
		
		\draw[qaxis] (uvOrigin) -- (.469,-.908) -- (.938,-.826)
		node[above right,inner sep=1.5pt,text=dfink] {$u$};
		
		\draw[qaxis] (uvOrigin) -- (0,-.60)
		node[above,inner sep=1.5pt,text=dfink] {$v$};
		
	\end{tikzpicture}
	\caption{The function $\mathcal{Q}$.}
	\label{fig:map Q}
	\endgroup
\end{figure}
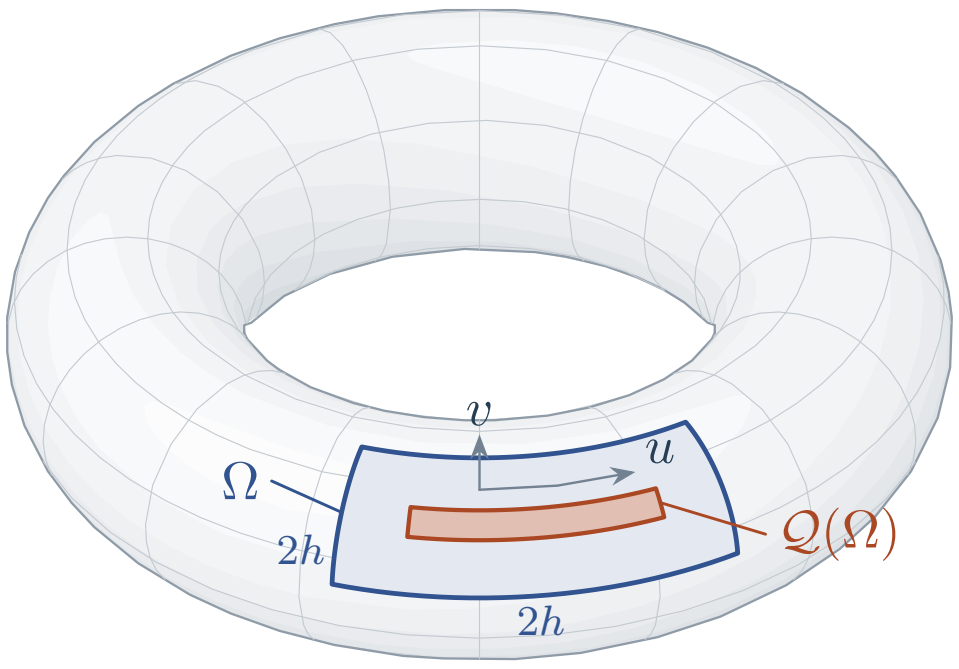

\begin{proof}
\noindent\textbf{Construction of $\mathcal{Q}$.}	
	Recall that $\Omega=[-h,h]^2$ and set $K=[-4h/5,4h/5]^2$. Choose a $C^\infty$ function $r\colon\R\to\R$ satisfying
	\[
	r(t)=0 \quad (t\le-h/20),\qquad r(t)=t \quad (t\ge h/20),\qquad
	0<r'(t)<1 \quad (|t|<h/20).
	\]
	For $u\ge0$, define
	\[
	\begin{aligned}
		\kappa(u)
		&=\lambda u+\lambda r\left(u-\frac{3h}{10}\right)
		-\left(2\lambda-\frac12\right)r\left(u-\frac{3h}{4}\right)\\
		&\quad+\frac12 r\left(u-\left(\frac{12\lambda}{5}
		-\frac34\right)h\right),
	\end{aligned}
	\]
	and extend $\kappa$ to $\R$ as an odd function. By construction, $\kappa$ is a $C^\infty$ diffeomorphism of $\R$.
	
	Next, choose a smooth cutoff $\zeta\colon\R\to[0,1]$ equal to $1$ on
	$[-h/\lambda,h/\lambda]$ and supported in $(-2h/\lambda,2h/\lambda)$.
	Define $\Phi\colon\T^2\to\T^2$ by
	\[
	\Phi(u,v)=
	\begin{cases}
		\bigl(u+\zeta(v)\left(\kappa(u)-u\right),v\bigr),
		& (u,v)\in A(V),\\
		(u,v), & (u,v)\notin A(V).
	\end{cases}
	\]
Since $\kappa(u)=u$ for $|u|\ge 12\lambda h/5$, the support of
$\varphi(u,v)=\zeta(v)\left(\kappa(u)-u\right)$ is contained in
\[
[-12\lambda h/5,12\lambda h/5]\times[-2h/\lambda,2h/\lambda]\subset A(V).
\]
Thus $\varphi$ extends by zero to a $C^\infty$ function on $\T^2$,
and $\Phi(p)=p+\varphi(p)e_u$.
On each horizontal section of $A(V)$, the first coordinate of $\Phi$
has derivative $1-\zeta(v)+\zeta(v)\kappa'(u)>0$ with respect to $u$
and agrees with $u$ near both endpoints.
Hence $\Phi$ is a $C^\infty$ diffeomorphism of $\T^2$.
Set $\mathcal{Q}=\Phi^{-1}\circ A$. Since
\[
A(p)=\Phi\left(\mathcal{Q}(p)\right)
=\mathcal{Q}(p)+\varphi\left(\mathcal{Q}(p)\right)e_u,
\]
we obtain
\[
\mathcal{Q}(p)=A(p)+\psi(p)e_u,\qquad
\psi=-\varphi\circ\mathcal{Q}.
\]
Moreover, $\mathcal{Q}=A$ on $\T^2\setminus V$.
	
	\medskip
	\noindent\textbf{Proof of \ref{local-formula}.}
	Define $P(u)=\kappa^{-1}(\lambda u)$ for $|u|\le h$.
	Since $\kappa(13h/20)=\lambda h$ and $\kappa$ is odd
	and strictly increasing, we have
	\[
	P([-h,h])=[-13h/20,13h/20]\subset[-h,h].
	\]
	For any $(u,v)\in \Omega$, we have
	$\left(P(u)/\lambda,v\right)\in \Omega\subset V$ and
	$|\lambda^{-1}v|\le h/\lambda$.
	Thus $\left(P(u),\lambda^{-1}v\right)\in A(V)$ and
	$\zeta\left(\lambda^{-1}v\right)=1$, so
	\[
	\Phi\left(P(u),\lambda^{-1}v\right)
	=\bigl(\kappa\left(P(u)\right),\lambda^{-1}v\bigr)
	=A(u,v).
	\]
	Hence $\mathcal{Q}(u,v)=\left(P(u),\lambda^{-1}v\right)$ on $\Omega$.
	Moreover, the definition of $\kappa$ gives
	\begin{itemize}
		\item $P(u)=u$ for $|u|\le h/4$.
		\item $P'(u)=\lambda/\kappa'\left(P(u)\right)\le1$
		for all $u\in[-h,h]$.
	\end{itemize}
	This establishes \ref{local-formula}. In particular,
	\begin{equation}\label{incuRK}
		\mathcal{Q}(\Omega)=[-13h/20,13h/20]\times[-h/\lambda,h/\lambda]
		\subset K\subset\operatorname{int}\Omega.
	\end{equation}
	
	
\medskip
	\noindent\textbf{Proof of \ref{der}.}
	Since $\mathcal{Q}^{-1}=A^{-1}\circ\Phi$, we have
	\[
	\|D\mathcal{Q}_p^{-1}e_u\|\le
	\begin{cases}
		\lambda^{-1}, & p\notin K,\\
		2, & p\in K.
	\end{cases}
	\]
	As $K\subset \Omega$, it follows that
	\begin{equation}\label{der-step}
		\|D\mathcal{Q}_pe_u\|
		=\|D\mathcal{Q}_{\mathcal{Q}(p)}^{-1}e_u\|^{-1}
		\ge
		\begin{cases}
			\lambda, & \mathcal{Q}(p)\notin \Omega,\\
			1/2, & \mathcal{Q}(p)\in \Omega.
		\end{cases}
	\end{equation}
	In particular, \ref{local-formula} implies $\|D\mathcal{Q}_pe_u\|=1$ for all $p\in[-h/4,h/4]\times\{0\}$. Since $h/4<P(u)<u$ on $(h/4,h]$, we have $P^j(h)\downarrow h/4$, so the nested rectangles
	\[
	\mathcal{Q}^j(\Omega)=[-P^j(h),P^j(h)]\times[-\lambda^{-j}h,\lambda^{-j}h]
	\]
	decrease to $[-h/4,h/4]\times\{0\}$. Thus, for every $\eta\in(0,1)$, there exists $k_\eta\ge1$ such that
	\begin{equation}\label{in-est}
		\|D\mathcal{Q}_pe_u\|\ge 1-\eta
		\quad\text{for all }p\in \mathcal{Q}^{k_\eta}(\Omega).
	\end{equation}
	
	Now fix $p\in\T^2$. If the forward orbit of $p$ never enters $\Omega$, then $\|D\mathcal{Q}_p^ne_u\|\ge\lambda^n$ for all $n\ge1$. Otherwise, let $m=\min\{j\ge0:\mathcal{Q}^j(p)\in \Omega\}$. By the forward invariance of $\Omega$, combining \eqref{der-step} and \eqref{in-est} gives
	\[
	\|D\mathcal{Q}_{\mathcal{Q}^j(p)}e_u\|\ge
	\begin{cases}
		\lambda, & 0\le j<m-1,\\
		1/2, & \max\{0,m-1\}\le j<m+k_\eta,\\
		1-\eta, & j\ge m+k_\eta.
	\end{cases}
	\]
	In either case, for every $n\ge1$,
	\[
	\|D\mathcal{Q}_p^ne_u\|
	\ge 2^{-(k_\eta+1)}(1-\eta)^n.
	\]
	Consequently,
	\[
	\liminf_{n\to\infty}\inf_{p\in\T^2}
	\frac1n\log\|D\mathcal{Q}_p^ne_u\|\ge\log(1-\eta).
	\]
	Letting $\eta\to0$ proves \ref{der}.
	
	\medskip
	\noindent\textbf{Proof of \ref{Qtail-l}.}
	Set $\ell=h/20$, so that $\operatorname{dist}(K,\Omega^c)=h/5>2\ell$. Since $e_u$ has irrational slope, the horizontal foliation of $\T^2$ is minimal \cite[Proposition~5.1.3]{HK2003}. By compactness, there exists $L>0$ such that every horizontal arc of length $L$ intersects $K$. Choose $N\ge1$ with $\lambda^N\ell>L$ and set
	\[
	M_0=\max_{0\le j\le N}\sup_{p\in\T^2}\|D\mathcal{Q}_p^je_u\|.
	\]
	
	\smallskip
	\begin{Claim}
	There exists $D\ge1$ such that for every horizontal arc $J$ with $|J|\le2\ell$ and $J\cap \Omega^c\ne\emptyset$,
	\begin{equation}\label{inverse-contraction}
		\mathcal{Q}^{-j}(J)\subset \Omega^c,\qquad
		|\mathcal{Q}^{-j}(J)|\le2^{-j}|J|
		\quad\text{for all }j\ge1,
	\end{equation}
	and
	\begin{equation}\label{bounded-distortion}
		D^{-1}\le
		\frac{\|D\mathcal{Q}^{-n}_p e_u\|}{\|D\mathcal{Q}^{-n}_q e_u\|}
		\le D
		\quad\text{for all }p,q\in J,\ n\ge1.
	\end{equation}
	\end{Claim}
	
	\begin{proof}
		Since $|J|\le2\ell<\operatorname{dist}(K,\Omega^c)$ and $J\cap \Omega^c\ne\emptyset$, we have $J\cap K=\emptyset$. Combining $\mathcal{Q}(\Omega)\subset K$ from \eqref{incuRK} with the horizontal derivative bound outside $K$ gives $\mathcal{Q}^{-1}(J)\subset \Omega^c$ and $|\mathcal{Q}^{-1}(J)|\le\lambda^{-1}|J|$. Since $\lambda>2$, induction yields \eqref{inverse-contraction}. Letting $C_0$ be a Lipschitz constant for $p\mapsto\log\|D\mathcal{Q}_p^{-1}e_u\|$, we obtain, for all $p,q\in J$ and $n\ge1$,
		\[
		\left|\log\frac{\|D\mathcal{Q}_p^{-n}e_u\|}{\|D\mathcal{Q}_q^{-n}e_u\|}\right|
		\le C_0\sum_{j=0}^{n-1}|\mathcal{Q}^{-j}(J)|
		\le C_0\sum_{j=0}^{n-1}2^{-j}|J|\le 2C_0|J|\le 4C_0\ell.
		\]
		Setting $D=e^{4C_0\ell}$ proves \eqref{bounded-distortion}.
	\end{proof}
	
	For any horizontal arc $J$ with $\ell\le|J|\le2\ell$, there exists $0\le j\le N$ such that
	\begin{equation}\label{Q-hit-K}
		\mathcal{Q}^j(J)\cap K\ne\varnothing;
	\end{equation}
	otherwise, $|\mathcal{Q}^N(J)|\ge\lambda^N|J|\ge\lambda^N\ell>L$, contradicting the choice of $L$. Choose $p\in J$ with $\mathcal{Q}^j(p)\in K$, and let $J_0\subset J$ be a subarc of length $\ell/(2M_0)$ having $p$ as an endpoint. By the definition of $M_0$,
	\[
	|\mathcal{Q}^j(J_0)|\le M_0|J_0|=\frac{\ell}{2}<\operatorname{dist}(K,\Omega^c),
	\]
	which implies $\mathcal{Q}^j(J_0)\subset \Omega$. Since $\Omega$ is forward invariant and $j\le N$, we have $J_0\subset J\cap \mathcal{Q}^{-N}(\Omega)$, and therefore
	\begin{equation}\label{Q-entry}
		|J\cap \mathcal{Q}^{-N}(\Omega)|\ge |J_0|=\frac{\ell}{2M_0}.
	\end{equation}
	
	Now fix a horizontal arc $I$ of length $1$ and write $E_n=I\cap \mathcal{Q}^{-n}(\Omega^c)$ for $n\ge0$. Whenever $n\ge1$ satisfies $E_n\ne\emptyset$, we must have $|\mathcal{Q}^n(I)|\ge\ell$; otherwise, applying \eqref{inverse-contraction} to $\mathcal{Q}^n(I)$ would give $1=|I|\le2^{-n}|\mathcal{Q}^n(I)|<\ell$, a contradiction. Partition $\mathcal{Q}^n(I)$ into horizontal subarcs with lengths in $[\ell,2\ell]$, and let $\mathcal J_n$ be the subcollection of those intersecting $\Omega^c$. For each $J\in\mathcal J_n$, \eqref{inverse-contraction} gives $\mathcal{Q}^{-1}(J)\subset \Omega^c$, whence
	\begin{equation}\label{qen-1}
		\mathcal{Q}^{-n}(J)\subset I\cap \mathcal{Q}^{-(n-1)}(\Omega^c)=E_{n-1}.
	\end{equation}
	Combining \eqref{Q-entry} with the distortion bound \eqref{bounded-distortion} yields
	\begin{equation}\label{frombou}
		\frac{|\mathcal{Q}^{-n}\left(J\cap \mathcal{Q}^{-N}(\Omega)\right)|}{|\mathcal{Q}^{-n}(J)|}
		\ge D^{-1}\frac{|J\cap \mathcal{Q}^{-N}(\Omega)|}{|J|}
		\ge\frac{1}{4DM_0}.
	\end{equation}
	Setting $c=1/(4DM_0)$ and summing over $J\in\mathcal J_n$, we deduce from \eqref{qen-1}, \eqref{frombou}, and $\mathcal{Q}^{-N}(\Omega^c)\subset \Omega^c$ that
	\[
	|E_{n+N}|=\sum_{J\in\mathcal J_n}|\mathcal{Q}^{-n}\left(J\cap \mathcal{Q}^{-N}(\Omega^c)\right)|
	\le(1-c)\sum_{J\in\mathcal J_n}|\mathcal{Q}^{-n}(J)|
	\le(1-c)|E_{n-1}|.
	\]
	This inequality holds trivially when $E_n=\emptyset$, since $E_{n+N}\subset E_n$. Iterating in steps of $N+1$ and using $|E_j|\le|I|=1$ gives
	\[
	|E_n|\le(1-c)^{\lfloor n/(N+1)\rfloor}\qquad(n\ge0).
	\]
	Consequently, there exists $C>0$ such that
	\[
	|I\cap \mathcal{Q}^{-n}\left(\T^2\setminus \Omega\right)|
	=|E_n|\le\frac{C}{n^2}
	\qquad(n\ge1).
	\]
	This proves \eqref{Qtail} and completes the proof of this lemma.
\end{proof}

Let $A$ be the toral automorphism fixed in the conventions,
$\mathcal{Q}$ the diffeomorphism constructed in Lemma~\ref{lem:torus-map},
and $\theta\colon S^2\to[0,1]$ the function from
Proposition~\ref{prop:sphere-map}.

\begin{lemma}\label{lem:coupling-map}
	There exists a $C^\infty$ diffeomorphism
	$\mathcal{L}\colon\T^2\times S^2\to\T^2\times S^2$
	of the form
	\[
	\mathcal{L}(p,x)=\left(\mathcal{L}_x(p),x\right),
	\]
	where each $\mathcal{L}_x\colon\T^2\to\T^2$ is a
	diffeomorphism. Moreover, for every $x\in S^2$, the
	following properties hold.
	\begin{itemize}
		\item $\mathcal{L}_x=A$ when $\theta(x)=0$ and
		$\mathcal{L}_x=\mathcal{Q}$ when $\theta(x)=1$.
		
		\item For every $p\in\T^2$, $w=ae_u+be_v\in T_p\T^2$
		and $\xi\in T_xS^2$, we have
		\[
		D\mathcal{L}_{(p,x)}(w,\xi)
		=\left(\left(*,\lambda^{-1}b\right),\xi\right),
		\]
		where the torus component is written in the
		basis $(e_u,e_v)$.
		
		\item If $\theta$ is locally constant at $x$, then
		\[
		D\mathcal{L}_{(p,x)}(0,\xi)=(0,\xi)
		\qquad\text{for every }p\in\T^2\text{ and }\xi\in T_xS^2.
		\]
	\end{itemize}
\end{lemma}

\begin{proof}
	Let $\psi$ be as in Lemma~\ref{lem:torus-map}.
	Define
	\[
	\mathcal{L}_x(p)=A(p)+\theta(x)\psi(p)e_u,\qquad
	\mathcal{L}(p,x)=\left(\mathcal{L}_x(p),x\right).
	\]
	Clearly, $\mathcal{L}_x=A$ when $\theta(x)=0$ and
	$\mathcal{L}_x=\mathcal{Q}$ when $\theta(x)=1$.
	
	Recall that $Ae_u=\lambda e_u$ and $Ae_v=\lambda^{-1}e_v$.
	Write $D\mathcal{Q}_pe_u=a_{\mathcal{Q}}(p)e_u$, where
	$a_{\mathcal{Q}}(p)=\lambda+D\psi_p(e_u)$.
	Since $\mathcal{Q}$ is a diffeomorphism,
	$a_{\mathcal{Q}}$ never vanishes.
	By Lemma~\ref{lem:torus-map}\ref{local-formula},
	$\mathcal{Q}$ fixes the horizontal segment
	$[-h/4,h/4]\times\{0\}$ pointwise, so $a_{\mathcal{Q}}(0)=1$.
	Thus $a_{\mathcal{Q}}>0$ on the connected torus $\T^2$.
	
	Fix $x\in S^2$ and $p\in\T^2$. With respect to the
	eigenbasis $(e_u,e_v)$ of $A$, we have
	\[
	D_p\mathcal{L}_x=
	\begin{pmatrix}
		\left(1-\theta(x)\right)\lambda+\theta(x)a_{\mathcal{Q}}(p)
		& \theta(x)D\psi_p(e_v)\\
		0 & \lambda^{-1}
	\end{pmatrix}.
	\]
	Moreover, for $w=ae_u+be_v$ and $\xi\in T_xS^2$, we have
	\[
	D\mathcal{L}_{(p,x)}(w,\xi)
	=\left(D_p\mathcal{L}_x(w)+\psi(p)D\theta_x(\xi)e_u,\xi\right).
	\]
	It follows from the second row of $D_p\mathcal{L}_x$ that
	\[
	D\mathcal{L}_{(p,x)}(w,\xi)
	=\left(\left(*,\lambda^{-1}b\right),\xi\right).
	\]
	If $\theta$ is locally constant at $x$, then $D\theta_x=0$,
	so $D\mathcal{L}_{(p,x)}(0,\xi)=(0,\xi)$.
	
	Since $0\le\theta(x)\le1$ and $a_{\mathcal{Q}}(p)>0$,
	we have $\det D_p\mathcal{L}_x>0$.
	The above expression for $D\mathcal{L}_{(p,x)}$ then shows
	that $\mathcal{L}$ is a local diffeomorphism.
	Replacing $\theta(x)$ by $t\theta(x)$, $0\le t\le1$,
	gives a homotopy from $A$ to $\mathcal{L}_x$.
	Thus, by the degree formula, for every $q\in\T^2$,
	\[
	\#\mathcal{L}_x^{-1}(q)=\deg\mathcal{L}_x=\deg A=1.
	\]
	Hence each $\mathcal{L}_x$ is a diffeomorphism.
	Since $\mathcal{L}$ preserves the sphere coordinate,
	it is bijective and hence a diffeomorphism.
\end{proof}

\subsection{Interchanging the sphere and torus dynamics}
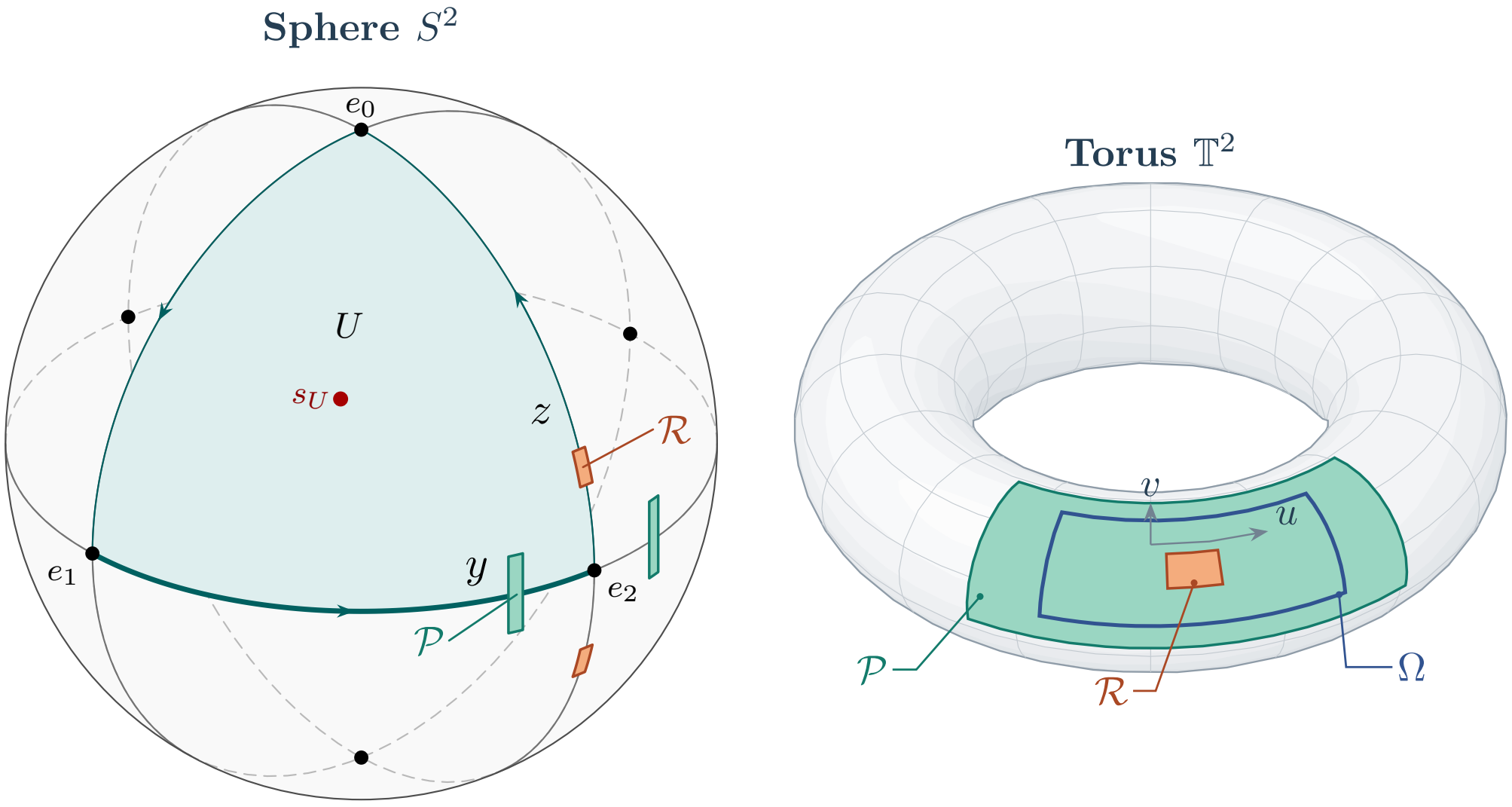
\begin{figure}[htbp]
	\centering
	\begingroup
	\definecolor{supportW}{HTML}{137B6B}
	\definecolor{supportWfill}{HTML}{9AD6C2}
	\definecolor{supportO}{HTML}{AA4824}
	\definecolor{supportOfill}{HTML}{F4AC7D}
	\definecolor{supportR}{HTML}{315390}
	\begin{tikzpicture}[x=1cm,y=1cm,font=\small,
		sw/.style={draw=supportW,fill=supportWfill,line width=.65pt},
		so/.style={draw=supportO,fill=supportOfill,line width=.65pt},
		wlead/.style={draw=supportW,line width=.52pt},
		olead/.style={draw=supportO,line width=.52pt},
		rlead/.style={draw=supportR,line width=.52pt}]
		\node[font=\small\bfseries,text=dfink] at (3.27,3.65) {Sphere $S^2$};
		\node[font=\small\bfseries,text=dfink] at (10.20,2.58) {Torus $\mathbb T^2$};
		\begin{scope}[shift={(3.27,0)},scale=1.041333,
			line cap=round,line join=round,samples=80,variable=\t,
			axis/.style={gray!60,thin},
			back/.style={gray!55,thin,densely dashed},
			front/.style={black!55,thin}]
			\colorlet{supportTriangle}{teal!13}
			\colorlet{supportEdge}{teal!75!black}
			\fill[gray!5] (0,0) circle[radius=3cm];
			\begin{scope}[x={(0cm,2.646cm)},
				y={(-2.267cm,-0.926cm)},
				z={(1.965cm,-1.068cm)}]
				\def\supportArcXY#1#2{plot[domain=#1:#2] ({cos(\t)},{sin(\t)},0)}
				\def\supportArcYZ#1#2{plot[domain=#1:#2] (0,{cos(\t)},{sin(\t)})}
				\def\supportArcZX#1#2{plot[domain=#1:#2] ({sin(\t)},0,{cos(\t)})}
				\foreach \curve in {\supportArcXY,\supportArcYZ,\supportArcZX}
				\draw[back] \curve{0}{360};
				\fill[supportTriangle,domain=0:90]
				plot ({cos(\t)},{sin(\t)},0)
				-- plot (0,{cos(\t)},{sin(\t)})
				-- plot ({sin(\t)},0,{cos(\t)}) -- cycle;
				\draw[front] \supportArcXY{-39.19}{140.81};
				\draw[front] \supportArcYZ{-40.91}{139.09};
				\draw[front] \supportArcZX{-54.75}{125.25};
				\draw[supportEdge] \supportArcXY{0}{90};
				\draw[supportEdge] \supportArcZX{0}{90};
				\draw[supportEdge,line width=1.3pt] \supportArcYZ{0}{90};
				\draw[supportEdge,-{Stealth[length=1.55mm,width=1.15mm]}]
				\supportArcXY{40}{49};
				\draw[supportEdge,-{Stealth[length=1.55mm,width=1.15mm]}]
				\supportArcYZ{39}{48};
				\draw[supportEdge,-{Stealth[length=1.55mm,width=1.15mm]}]
				\supportArcZX{40}{49};
				\foreach \a/\b in {73.7/76.3,103.7/106.3}{
					\path[sw]
					plot[domain=\a:\b] ({sin(7)},{cos(7)*cos(\t)},{cos(7)*sin(\t)})
					-- plot[domain=\b:\a] ({sin(-7)},{cos(7)*cos(\t)},{cos(7)*sin(\t)})
					-- cycle;
				}
				\foreach \a/\b in {15/21,-21/-15}{
					\path[so]
					plot[domain=\a:\b] ({cos(1.3)*sin(\t)},{sin(1.3)},{cos(1.3)*cos(\t)})
					-- plot[domain=\b:\a] ({cos(1.3)*sin(\t)},{sin(-1.3)},{cos(1.3)*cos(\t)})
					-- cycle;
				}
				\coordinate (supportV0) at (1,0,0);
				\coordinate (supportV1) at (0,1,0);
				\coordinate (supportV2) at (0,0,1);
				\coordinate (supportWP) at (0,{cos(75)},{sin(75)});
				\coordinate (supportOP) at ({sin(18)},0,{cos(18)});
				\pgfmathsetmacro{\supportBary}{1/sqrt(3)}
				\coordinate (supportB) at (\supportBary,\supportBary,\supportBary);
				\foreach \p in {(1,0,0),(-1,0,0),(0,1,0),(0,-1,0),(0,0,1),(0,0,-1)}
				\fill[black] \p circle[radius=1.7pt];
				\node[above=3pt,inner sep=1pt,font=\normalsize] at (0,{cos(68)},{sin(68)}) {$y$};
				\node[left=3pt,inner sep=1pt,font=\normalsize] at ({sin(27)},0,{cos(27)}) {$z$};
			\end{scope}
			\draw[black!70] (0,0) circle[radius=3cm];
			\node[fill=supportTriangle,inner sep=1pt,font=\footnotesize] at (-.1,1) {$U$};
			\fill[red!65!black] (supportB) circle[radius=1.8pt]
			node[left,inner xsep=2pt,text=red!55!black,font=\scriptsize] {$s_U$};
			\node[above=2pt,inner sep=1pt,font=\scriptsize] at (supportV0) {$e_0$};
			\node[below left=2pt,inner sep=1pt,font=\scriptsize] at (supportV1) {$e_1$};
			\node[below right=2pt,inner sep=1pt,font=\scriptsize] at (supportV2) {$e_2$};
			\draw[wlead] (supportWP) -- (.74,-1.66)
			node[left,text=supportW,inner sep=.8pt] {$\mathcal{P}$};
			\draw[olead] (supportOP) -- (2.46,.12)
			node[right,text=supportO,inner sep=.8pt] {$\mathcal{R}$};
		\end{scope}
		\begin{scope}[shift={(10.20,.14)},x=1.10cm,y=1.10cm]
			\path[even odd rule,fill=dfgrey!29!white] (-0.217,-1.947) -- (0.212,-1.951) -- (0.609,-1.914) -- (1.071,-1.819) -- (1.448,-1.696) -- (1.844,-1.507) -- (2.165,-1.290) -- (2.378,-1.096) -- (2.595,-0.822) -- (2.755,-0.501) -- (2.830,-0.198) -- (2.840,0.104) -- (2.774,0.444) -- (2.651,0.728) -- (2.500,0.954) -- (2.222,1.243) -- (1.939,1.451) -- (1.665,1.602) -- (1.373,1.725) -- (0.778,1.885) -- (0.212,1.951) -- (-0.212,1.951) -- (-0.609,1.914) -- (-1.203,1.781) -- (-1.495,1.677) -- (-1.844,1.507) -- (-2.052,1.375) -- (-2.316,1.158) -- (-2.595,0.822) -- (-2.708,0.614) -- (-2.793,0.378) -- (-2.840,0.104) -- (-2.840,-0.104) -- (-2.812,-0.302) -- (-2.736,-0.548) -- (-2.595,-0.822) -- (-2.453,-1.011) -- (-2.316,-1.158) -- (-2.052,-1.375) -- (-1.741,-1.564) -- (-1.495,-1.677) -- (-1.203,-1.781) -- (-0.873,-1.866) -- (-0.458,-1.932) -- cycle
			(-0.090,-0.515) -- (-0.571,-0.458) -- (-1.014,-0.317) -- (-1.278,-0.156) -- (-1.396,-0.028) -- (-1.415,0.057) -- (-1.175,0.232) -- (-0.901,0.364) -- (-0.524,0.468) -- (-0.090,0.515) -- (0.335,0.496) -- (0.759,0.411) -- (1.109,0.269) -- (1.415,0.057) -- (1.396,-0.028) -- (1.278,-0.156) -- (1.109,-0.269) -- (0.901,-0.364) -- (0.410,-0.487) -- cycle;
			\path[even odd rule,fill=dfgrey!26!white] (-0.212,-1.947) -- (0.212,-1.947) -- (0.609,-1.909) -- (1.071,-1.814) -- (1.495,-1.673) -- (1.844,-1.502) -- (2.165,-1.285) -- (2.373,-1.096) -- (2.590,-0.822) -- (2.750,-0.501) -- (2.826,-0.198) -- (2.835,0.104) -- (2.769,0.444) -- (2.646,0.728) -- (2.495,0.954) -- (2.222,1.238) -- (1.939,1.446) -- (1.665,1.597) -- (1.373,1.720) -- (0.778,1.880) -- (0.212,1.947) -- (-0.212,1.947) -- (-0.609,1.909) -- (-1.203,1.777) -- (-1.495,1.673) -- (-1.844,1.503) -- (-2.052,1.370) -- (-2.316,1.153) -- (-2.590,0.822) -- (-2.703,0.614) -- (-2.788,0.378) -- (-2.835,0.104) -- (-2.835,-0.104) -- (-2.807,-0.302) -- (-2.731,-0.548) -- (-2.590,-0.822) -- (-2.448,-1.011) -- (-2.316,-1.153) -- (-2.052,-1.370) -- (-1.741,-1.559) -- (-1.495,-1.673) -- (-1.203,-1.777) -- (-0.873,-1.862) -- cycle
			(-0.090,-0.520) -- (-0.571,-0.463) -- (-1.014,-0.321) -- (-1.278,-0.161) -- (-1.401,-0.028) -- (-1.420,0.057) -- (-1.109,0.274) -- (-0.816,0.397) -- (-0.410,0.491) -- (-0.033,0.520) -- (0.410,0.491) -- (0.759,0.416) -- (1.109,0.274) -- (1.420,0.057) -- (1.401,-0.028) -- (1.278,-0.161) -- (1.109,-0.274) -- (0.901,-0.369) -- (0.410,-0.491) -- cycle;
			\path[even odd rule,fill=dfgrey!23!white] (-0.212,-1.947) -- (0.212,-1.947) -- (0.609,-1.909) -- (1.071,-1.814) -- (1.495,-1.673) -- (1.844,-1.502) -- (2.165,-1.285) -- (2.373,-1.096) -- (2.590,-0.822) -- (2.750,-0.501) -- (2.826,-0.198) -- (2.835,0.104) -- (2.769,0.444) -- (2.646,0.728) -- (2.495,0.954) -- (2.222,1.238) -- (1.939,1.446) -- (1.665,1.597) -- (1.373,1.720) -- (0.778,1.880) -- (0.212,1.947) -- (-0.212,1.947) -- (-0.609,1.909) -- (-1.203,1.777) -- (-1.495,1.673) -- (-1.844,1.502) -- (-2.052,1.370) -- (-2.316,1.153) -- (-2.590,0.822) -- (-2.703,0.614) -- (-2.788,0.378) -- (-2.835,0.104) -- (-2.835,-0.104) -- (-2.807,-0.302) -- (-2.731,-0.548) -- (-2.590,-0.822) -- (-2.448,-1.011) -- (-2.316,-1.153) -- (-2.052,-1.370) -- (-1.741,-1.559) -- (-1.495,-1.673) -- (-1.203,-1.777) -- (-0.873,-1.862) -- cycle
			(-0.090,-0.520) -- (-0.571,-0.463) -- (-1.014,-0.321) -- (-1.278,-0.161) -- (-1.401,-0.028) -- (-1.420,0.057) -- (-1.175,0.236) -- (-0.844,0.387) -- (-0.410,0.491) -- (-0.033,0.520) -- (0.410,0.491) -- (0.759,0.416) -- (1.109,0.274) -- (1.420,0.057) -- (1.401,-0.028) -- (1.278,-0.161) -- (1.109,-0.274) -- (0.901,-0.369) -- (0.410,-0.491) -- cycle;
			\path[even odd rule,fill=dfgrey!19!white] (-0.212,-1.947) -- (0.212,-1.947) -- (0.665,-1.899) -- (1.070,-1.814) -- (1.514,-1.663) -- (1.873,-1.484) -- (2.173,-1.276) -- (2.439,-1.020) -- (2.618,-0.773) -- (2.750,-0.499) -- (2.826,-0.198) -- (2.835,0.104) -- (2.769,0.444) -- (2.646,0.728) -- (2.495,0.954) -- (2.222,1.238) -- (1.939,1.446) -- (1.665,1.597) -- (1.373,1.720) -- (0.778,1.880) -- (0.212,1.947) -- (-0.212,1.947) -- (-0.609,1.909) -- (-1.203,1.777) -- (-1.495,1.673) -- (-1.844,1.502) -- (-2.052,1.370) -- (-2.316,1.153) -- (-2.590,0.822) -- (-2.703,0.614) -- (-2.788,0.378) -- (-2.835,0.104) -- (-2.835,-0.104) -- (-2.807,-0.302) -- (-2.731,-0.548) -- (-2.590,-0.822) -- (-2.448,-1.011) -- (-2.316,-1.153) -- (-2.052,-1.370) -- (-1.741,-1.559) -- (-1.495,-1.673) -- (-1.203,-1.777) -- (-0.873,-1.862) -- cycle
			(-0.090,-0.520) -- (-0.410,-0.491) -- (-0.656,-0.444) -- (-0.901,-0.369) -- (-1.109,-0.274) -- (-1.278,-0.161) -- (-1.401,-0.028) -- (-1.420,0.009) -- (-1.407,0.142) -- (-1.344,0.210) -- (-1.231,0.272) -- (-0.759,0.431) -- (-0.325,0.504) -- (0.090,0.520) -- (0.524,0.472) -- (0.901,0.369) -- (1.175,0.236) -- (1.420,0.057) -- (1.401,-0.028) -- (1.278,-0.161) -- (1.109,-0.274) -- (0.901,-0.369) -- (0.410,-0.491) -- cycle;
			\path[even odd rule,fill=dfgrey!16!white] (-0.198,-1.937) -- (0.295,-1.928) -- (0.677,-1.880) -- (1.091,-1.786) -- (1.469,-1.654) -- (1.829,-1.474) -- (2.132,-1.266) -- (2.392,-1.023) -- (2.590,-0.762) -- (2.722,-0.504) -- (2.807,-0.211) -- (2.826,0.134) -- (2.778,0.406) -- (2.646,0.728) -- (2.495,0.954) -- (2.222,1.238) -- (1.939,1.446) -- (1.665,1.597) -- (1.373,1.720) -- (0.778,1.880) -- (0.212,1.947) -- (-0.212,1.947) -- (-0.609,1.909) -- (-1.203,1.777) -- (-1.495,1.673) -- (-1.844,1.502) -- (-2.052,1.370) -- (-2.316,1.153) -- (-2.590,0.822) -- (-2.703,0.614) -- (-2.788,0.378) -- (-2.835,0.104) -- (-2.835,-0.104) -- (-2.807,-0.302) -- (-2.731,-0.548) -- (-2.590,-0.822) -- (-2.448,-1.011) -- (-2.316,-1.153) -- (-2.052,-1.370) -- (-1.826,-1.512) -- (-1.511,-1.663) -- (-1.222,-1.767) -- (-0.892,-1.852) -- (-0.551,-1.909) -- cycle
			(-0.090,-0.520) -- (-0.410,-0.491) -- (-0.656,-0.444) -- (-0.901,-0.369) -- (-1.109,-0.274) -- (-1.278,-0.161) -- (-1.434,0.019) -- (-1.481,0.161) -- (-1.452,0.283) -- (-1.392,0.353) -- (-1.297,0.410) -- (-0.967,0.497) -- (-0.392,0.563) -- (0.127,0.557) -- (0.533,0.497) -- (0.882,0.394) -- (1.156,0.260) -- (1.420,0.057) -- (1.401,-0.028) -- (1.278,-0.161) -- (1.109,-0.274) -- (0.901,-0.369) -- (0.410,-0.491) -- cycle;
			\path[even odd rule,fill=dfgrey!13!white] (-0.309,-1.890) -- (0.115,-1.890) -- (0.514,-1.850) -- (0.921,-1.767) -- (1.303,-1.644) -- (1.654,-1.484) -- (1.959,-1.295) -- (2.231,-1.068) -- (2.458,-0.810) -- (2.628,-0.530) -- (2.731,-0.253) -- (2.778,0.047) -- (2.760,0.333) -- (2.675,0.624) -- (2.543,0.871) -- (2.354,1.107) -- (2.089,1.342) -- (1.844,1.502) -- (1.561,1.644) -- (0.958,1.843) -- (0.609,1.909) -- (0.212,1.947) -- (-0.458,1.928) -- (-1.071,1.814) -- (-1.373,1.720) -- (-1.665,1.597) -- (-1.939,1.446) -- (-2.165,1.285) -- (-2.373,1.096) -- (-2.524,0.917) -- (-2.646,0.728) -- (-2.769,0.444) -- (-2.826,0.198) -- (-2.835,-0.104) -- (-2.750,-0.501) -- (-2.656,-0.707) -- (-2.505,-0.934) -- (-2.332,-1.124) -- (-2.118,-1.304) -- (-1.870,-1.465) -- (-1.605,-1.597) -- (-1.306,-1.710) -- (-0.997,-1.795) -- (-0.637,-1.860) -- cycle
			(-0.099,-0.511) -- (-0.410,-0.491) -- (-0.759,-0.416) -- (-1.014,-0.321) -- (-1.260,-0.184) -- (-1.441,-0.028) -- (-1.546,0.132) -- (-1.576,0.293) -- (-1.525,0.444) -- (-1.448,0.527) -- (-1.344,0.591) -- (-1.043,0.672) -- (-0.514,0.697) -- (0.071,0.662) -- (0.533,0.581) -- (0.920,0.457) -- (1.241,0.284) -- (1.352,0.189) -- (1.410,0.104) -- (1.420,0.009) -- (1.278,-0.161) -- (1.109,-0.274) -- (0.948,-0.350) -- (0.656,-0.444) -- (0.410,-0.491) -- (0.090,-0.520) -- cycle;
			\path[even odd rule,fill=dfgrey!10!white] (-0.213,-1.805) -- (0.203,-1.787) -- (0.593,-1.729) -- (0.967,-1.634) -- (1.340,-1.493) -- (1.666,-1.323) -- (1.963,-1.115) -- (2.212,-0.882) -- (2.407,-0.633) -- (2.556,-0.359) -- (2.645,-0.076) -- (2.672,0.208) -- (2.640,0.482) -- (2.543,0.755) -- (2.392,1.000) -- (2.183,1.228) -- (1.929,1.427) -- (1.670,1.578) -- (1.394,1.701) -- (1.080,1.805) -- (0.751,1.880) -- (0.139,1.947) -- (-0.160,1.947) -- (-0.598,1.909) -- (-1.231,1.767) -- (-1.561,1.644) -- (-1.844,1.502) -- (-2.052,1.370) -- (-2.316,1.153) -- (-2.590,0.822) -- (-2.703,0.614) -- (-2.788,0.374) -- (-2.826,0.167) -- (-2.826,-0.116) -- (-2.778,-0.356) -- (-2.703,-0.557) -- (-2.580,-0.773) -- (-2.429,-0.964) -- (-2.232,-1.153) -- (-2.013,-1.313) -- (-1.764,-1.455) -- (-1.482,-1.578) -- (-1.184,-1.674) -- (-0.854,-1.747) -- cycle
			(-0.165,-0.520) -- (-0.542,-0.478) -- (-0.882,-0.393) -- (-1.184,-0.267) -- (-1.424,-0.113) -- (-1.599,0.066) -- (-1.695,0.265) -- (-1.701,0.454) -- (-1.618,0.630) -- (-1.528,0.718) -- (-1.410,0.792) -- (-1.109,0.885) -- (-0.722,0.908) -- (-0.193,0.865) -- (0.392,0.762) -- (0.873,0.620) -- (1.278,0.425) -- (1.410,0.327) -- (1.479,0.236) -- (1.492,0.104) -- (1.418,-0.038) -- (1.260,-0.185) -- (1.033,-0.316) -- (0.778,-0.412) -- (0.495,-0.479) -- (0.184,-0.517) -- cycle;
			\path[even odd rule,fill=dfgrey!7!white] (-0.419,-1.654) -- (-0.042,-1.649) -- (0.327,-1.606) -- (0.703,-1.523) -- (1.045,-1.408) -- (1.368,-1.257) -- (1.656,-1.077) -- (1.911,-0.869) -- (2.127,-0.633) -- (2.296,-0.378) -- (2.411,-0.116) -- (2.471,0.151) -- (2.476,0.416) -- (2.422,0.671) -- (2.315,0.907) -- (2.148,1.134) -- (1.935,1.332) -- (1.715,1.484) -- (1.463,1.616) -- (1.174,1.729) -- (0.874,1.814) -- (0.233,1.909) -- (-0.425,1.899) -- (-1.068,1.786) -- (-1.622,1.588) -- (-1.873,1.455) -- (-2.098,1.304) -- (-2.297,1.134) -- (-2.466,0.945) -- (-2.599,0.746) -- (-2.703,0.520) -- (-2.760,0.310) -- (-2.781,0.085) -- (-2.760,-0.151) -- (-2.703,-0.361) -- (-2.609,-0.567) -- (-2.476,-0.765) -- (-2.314,-0.945) -- (-2.112,-1.115) -- (-1.878,-1.266) -- (-1.627,-1.391) -- (-1.354,-1.494) -- (-1.043,-1.577) -- cycle
			(-0.231,-0.558) -- (-0.637,-0.506) -- (-1.043,-0.393) -- (-1.373,-0.238) -- (-1.630,-0.047) -- (-1.809,0.180) -- (-1.886,0.416) -- (-1.857,0.652) -- (-1.722,0.864) -- (-1.486,1.035) -- (-1.175,1.142) -- (-0.807,1.178) -- (-0.363,1.146) -- (0.325,1.009) -- (0.976,0.809) -- (1.429,0.601) -- (1.552,0.509) -- (1.632,0.406) -- (1.662,0.321) -- (1.665,0.227) -- (1.592,0.038) -- (1.420,-0.148) -- (1.175,-0.306) -- (0.873,-0.430) -- (0.533,-0.515) -- (0.146,-0.560) -- cycle;
			\path[even odd rule,fill=dfgrey!4!white] (-0.546,-1.408) -- (-0.175,-1.401) -- (0.184,-1.353) -- (0.528,-1.266) -- (0.844,-1.143) -- (1.150,-0.973) -- (1.399,-0.775) -- (1.579,-0.558) -- (1.628,-0.454) -- (1.630,-0.387) -- (1.599,-0.363) -- (1.533,-0.367) -- (0.854,-0.572) -- (0.259,-0.658) -- (-0.344,-0.648) -- (-0.910,-0.546) -- (-1.401,-0.362) -- (-1.618,-0.239) -- (-1.798,-0.104) -- (-1.965,0.066) -- (-2.085,0.246) -- (-2.160,0.425) -- (-2.231,0.712) -- (-2.278,0.734) -- (-2.354,0.691) -- (-2.458,0.568) -- (-2.541,0.397) -- (-2.586,0.217) -- (-2.595,0.038) -- (-2.571,-0.143) -- (-2.511,-0.331) -- (-2.418,-0.510) -- (-2.292,-0.680) -- (-1.975,-0.964) -- (-1.561,-1.191) -- (-1.075,-1.342) -- cycle
			(1.676,1.021) -- (1.778,1.018) -- (1.805,1.068) -- (1.754,1.172) -- (1.638,1.295) -- (1.340,1.493) -- (0.965,1.644) -- (0.580,1.734) -- (0.175,1.772) -- (-0.250,1.750) -- (-0.382,1.720) -- (-0.438,1.682) -- (-0.395,1.644) -- (-0.289,1.606) -- cycle;
			\path[even odd rule,fill=dfgrey!2!white] (-0.709,-1.115) -- (-0.316,-1.081) -- (-0.193,-1.038) -- (-0.144,-0.983) -- (-0.240,-0.917) -- (-1.118,-0.693) -- (-1.873,-0.417) -- (-1.967,-0.400) -- (-2.017,-0.425) -- (-2.005,-0.520) -- (-1.911,-0.652) -- (-1.760,-0.784) -- (-1.577,-0.898) -- (-1.175,-1.050) -- cycle;
			\path[draw=dfgrey!65,line width=.43pt] (-0.217,-1.947) -- (0.212,-1.951) -- (0.609,-1.914) -- (1.071,-1.819) -- (1.448,-1.696) -- (1.844,-1.507) -- (2.165,-1.290) -- (2.378,-1.096) -- (2.595,-0.822) -- (2.755,-0.501) -- (2.830,-0.198) -- (2.840,0.104) -- (2.821,0.255) -- (2.774,0.444) -- (2.651,0.728) -- (2.500,0.954) -- (2.378,1.096) -- (2.222,1.243) -- (1.939,1.451) -- (1.665,1.602) -- (1.373,1.725) -- (1.071,1.819) -- (0.778,1.885) -- (0.458,1.932) -- (0.212,1.951) -- (-0.212,1.951) -- (-0.609,1.914) -- (-0.873,1.866) -- (-1.203,1.781) -- (-1.495,1.677) -- (-1.844,1.507) -- (-2.052,1.375) -- (-2.316,1.158) -- (-2.500,0.954) -- (-2.595,0.822) -- (-2.708,0.614) -- (-2.793,0.378) -- (-2.840,0.104) -- (-2.840,-0.104) -- (-2.812,-0.302) -- (-2.736,-0.548) -- (-2.595,-0.822) -- (-2.453,-1.011) -- (-2.316,-1.158) -- (-2.052,-1.375) -- (-1.741,-1.564) -- (-1.495,-1.677) -- (-1.203,-1.781) -- (-0.873,-1.866) -- (-0.458,-1.932) -- cycle;
			\path[draw=dfgrey!65,line width=.43pt] (-0.090,-0.515) -- (-0.335,-0.496) -- (-0.571,-0.458) -- (-0.759,-0.411) -- (-1.014,-0.317) -- (-1.203,-0.213) -- (-1.278,-0.156) -- (-1.396,-0.028) -- (-1.415,0.009) -- (-1.415,0.057) -- (-1.373,0.071) -- (-1.175,0.232) -- (-0.901,0.364) -- (-0.524,0.468) -- (-0.090,0.515) -- (0.335,0.496) -- (0.524,0.468) -- (0.759,0.411) -- (0.948,0.345) -- (1.109,0.269) -- (1.231,0.194) -- (1.373,0.071) -- (1.415,0.057) -- (1.415,0.009) -- (1.396,-0.028) -- (1.278,-0.156) -- (1.109,-0.269) -- (0.901,-0.364) -- (0.656,-0.439) -- (0.410,-0.487) -- (0.090,-0.515) -- cycle;
			\path[draw=dfgrey!35,line width=.21pt] (-2.835,0.068) -- (-2.807,0.175) -- (-2.758,0.272) -- (-2.685,0.363) -- (-2.597,0.439) -- (-2.492,0.502) -- (-2.376,0.548) -- (-2.252,0.576) -- (-2.119,0.586) -- (-1.990,0.576) -- (-1.862,0.547) -- (-1.746,0.501) -- (-1.642,0.438) -- (-1.553,0.362) -- (-1.481,0.270) -- (-1.432,0.173) -- (-1.405,0.067);
			\path[draw=dfgrey!35,line width=.21pt] (-2.573,-0.843) -- (-2.609,-0.752) -- (-2.624,-0.647) -- (-2.616,-0.540) -- (-2.586,-0.428) -- (-2.535,-0.317) -- (-2.466,-0.214) -- (-2.378,-0.117) -- (-2.275,-0.032) -- (-2.162,0.038) -- (-2.041,0.090) -- (-1.918,0.123) -- (-1.800,0.136) -- (-1.687,0.129) -- (-1.579,0.101) -- (-1.485,0.054) -- (-1.407,-0.011);
			\path[draw=dfgrey!35,line width=.21pt] (-1.889,-1.474) -- (-1.943,-1.416) -- (-1.981,-1.339) -- (-2.003,-1.246) -- (-2.008,-1.140) -- (-1.965,-0.905) -- (-1.856,-0.661) -- (-1.700,-0.449) -- (-1.517,-0.296) -- (-1.422,-0.247) -- (-1.331,-0.220) -- (-1.245,-0.216) -- (-1.168,-0.234);
			\path[draw=dfgrey!35,line width=.21pt] (-0.995,-1.833) -- (-1.030,-1.802) -- (-1.057,-1.748) -- (-1.086,-1.577) -- (-1.076,-1.349) -- (-1.030,-1.087) -- (-0.952,-0.833) -- (-0.855,-0.621) -- (-0.754,-0.484) -- (-0.705,-0.448) -- (-0.658,-0.436);
			\path[draw=dfgrey!35,line width=.21pt] (0.000,-1.950) -- (0.000,-0.513);
			\path[draw=dfgrey!35,line width=.21pt] (0.995,-1.833) -- (1.031,-1.800) -- (1.058,-1.746) -- (1.086,-1.577) -- (1.076,-1.349) -- (1.030,-1.087) -- (0.952,-0.833) -- (0.855,-0.621) -- (0.754,-0.484) -- (0.705,-0.448) -- (0.658,-0.436);
			\path[draw=dfgrey!35,line width=.21pt] (1.889,-1.474) -- (1.943,-1.416) -- (1.981,-1.339) -- (2.003,-1.246) -- (2.008,-1.137) -- (1.963,-0.901) -- (1.856,-0.661) -- (1.700,-0.449) -- (1.517,-0.296) -- (1.422,-0.247) -- (1.331,-0.220) -- (1.245,-0.216) -- (1.168,-0.234);
			\path[draw=dfgrey!35,line width=.21pt] (2.573,-0.843) -- (2.609,-0.752) -- (2.624,-0.647) -- (2.616,-0.540) -- (2.586,-0.428) -- (2.535,-0.317) -- (2.466,-0.214) -- (2.378,-0.117) -- (2.275,-0.032) -- (2.162,0.038) -- (2.041,0.090) -- (1.918,0.123) -- (1.800,0.136) -- (1.687,0.129) -- (1.579,0.101) -- (1.485,0.054) -- (1.407,-0.011);
			\path[draw=dfgrey!35,line width=.21pt] (2.835,0.068) -- (2.807,0.175) -- (2.758,0.272) -- (2.685,0.363) -- (2.597,0.439) -- (2.492,0.502) -- (2.376,0.548) -- (2.252,0.576) -- (2.119,0.586) -- (1.990,0.576) -- (1.862,0.547) -- (1.746,0.501) -- (1.642,0.438) -- (1.553,0.362) -- (1.481,0.270) -- (1.432,0.173) -- (1.405,0.067);
			\path[draw=dfgrey!35,line width=.21pt] (1.293,0.311) -- (1.306,0.199) -- (1.343,0.101);
			\path[draw=dfgrey!35,line width=.21pt] (2.509,0.933) -- (2.445,0.989) -- (2.365,1.033) -- (2.275,1.063) -- (2.180,1.077) -- (1.974,1.061) -- (1.765,0.986) -- (1.576,0.859) -- (1.425,0.693) -- (1.328,0.506) -- (1.302,0.408) -- (1.293,0.311);
			\path[draw=dfgrey!35,line width=.21pt] (0.990,0.575) -- (0.998,0.478) -- (1.020,0.393) -- (1.058,0.323) -- (1.110,0.267);
			\path[draw=dfgrey!35,line width=.21pt] (1.829,1.509) -- (1.708,1.527) -- (1.568,1.492) -- (1.422,1.406) -- (1.286,1.279) -- (1.166,1.120) -- (1.070,0.938) -- (1.010,0.750) -- (0.990,0.575);
			\path[draw=dfgrey!35,line width=.21pt] (0.536,0.752) -- (0.560,0.546) -- (0.588,0.481) -- (0.627,0.444);
			\path[draw=dfgrey!35,line width=.21pt] (0.964,1.840) -- (0.897,1.815) -- (0.824,1.741) -- (0.750,1.624) -- (0.681,1.472) -- (0.621,1.295) -- (0.575,1.107) -- (0.546,0.922) -- (0.536,0.752);
			\path[draw=dfgrey!35,line width=.21pt] (0.000,0.813) -- (0.000,0.514);
			\path[draw=dfgrey!35,line width=.21pt] (0.000,1.950) -- (0.000,0.813);
			\path[draw=dfgrey!35,line width=.21pt] (-0.536,0.752) -- (-0.560,0.546) -- (-0.588,0.481) -- (-0.627,0.444);
			\path[draw=dfgrey!35,line width=.21pt] (-0.964,1.840) -- (-0.897,1.815) -- (-0.824,1.741) -- (-0.750,1.624) -- (-0.681,1.472) -- (-0.621,1.295) -- (-0.575,1.107) -- (-0.546,0.922) -- (-0.536,0.752);
			\path[draw=dfgrey!35,line width=.21pt] (-0.990,0.575) -- (-0.998,0.478) -- (-1.020,0.393) -- (-1.059,0.321) -- (-1.110,0.267);
			\path[draw=dfgrey!35,line width=.21pt] (-1.829,1.509) -- (-1.708,1.527) -- (-1.568,1.492) -- (-1.425,1.408) -- (-1.286,1.279) -- (-1.166,1.120) -- (-1.070,0.938) -- (-1.011,0.754) -- (-0.990,0.575);
			\path[draw=dfgrey!35,line width=.21pt] (-1.293,0.311) -- (-1.306,0.199) -- (-1.343,0.101);
			\path[draw=dfgrey!35,line width=.21pt] (-2.509,0.933) -- (-2.445,0.989) -- (-2.365,1.033) -- (-2.278,1.062) -- (-2.180,1.077) -- (-1.974,1.061) -- (-1.765,0.986) -- (-1.576,0.859) -- (-1.425,0.693) -- (-1.328,0.506) -- (-1.302,0.408) -- (-1.293,0.311);
			\path[draw=dfgrey!35,line width=.21pt] (1.395,0.066) -- (1.351,0.214) -- (1.259,0.355) -- (1.125,0.484) -- (0.951,0.597) -- (0.745,0.689) -- (0.514,0.757) -- (0.265,0.799) -- (0.006,0.813) -- (-0.252,0.800) -- (-0.502,0.759) -- (-0.735,0.692) -- (-0.942,0.602) -- (-1.117,0.490) -- (-1.254,0.362) -- (-1.347,0.221) -- (-1.395,0.068);
			\path[draw=dfgrey!35,line width=.21pt] (1.113,0.265) -- (0.875,0.380) -- (0.602,0.465) -- (0.306,0.517) -- (-0.002,0.535) -- (-0.310,0.517) -- (-0.598,0.466) -- (-0.871,0.381) -- (-1.110,0.267);
			\path[draw=dfgrey!35,line width=.21pt] (-2.624,-0.763) -- (-2.450,-0.984) -- (-2.221,-1.188) -- (-1.943,-1.369) -- (-1.608,-1.530) -- (-1.248,-1.654) -- (-0.845,-1.749) -- (-0.438,-1.805) -- (-0.004,-1.825) -- (0.413,-1.808) -- (0.821,-1.754) -- (1.226,-1.661) -- (1.587,-1.538) -- (1.913,-1.386) -- (2.206,-1.199) -- (2.446,-0.988) -- (2.621,-0.767);
			\path[draw=dfgrey!35,line width=.21pt] (-2.797,0.200) -- (-2.782,0.035) -- (-2.739,-0.128) -- (-2.662,-0.298) -- (-2.561,-0.452) -- (-2.434,-0.600) -- (-2.281,-0.740) -- (-2.105,-0.870) -- (-1.894,-0.995) -- (-1.675,-1.101) -- (-1.439,-1.193) -- (-1.188,-1.271) -- (-0.909,-1.336) -- (-0.635,-1.382) -- (-0.338,-1.413) -- (-0.038,-1.424) -- (0.247,-1.418) -- (0.529,-1.395) -- (0.805,-1.356) -- (1.073,-1.300) -- (1.345,-1.224) -- (1.587,-1.137) -- (1.813,-1.037) -- (2.031,-0.916) -- (2.216,-0.791) -- (2.387,-0.646) -- (2.523,-0.501) -- (2.632,-0.348) -- (2.715,-0.190) -- (2.769,-0.028) -- (2.794,0.137) -- (2.791,0.303) -- (2.756,0.476);
			\path[draw=dfgrey!35,line width=.21pt] (-2.754,0.481) -- (-2.785,0.346) -- (-2.797,0.200);
			\path[draw=dfgrey!35,line width=.21pt] (-2.480,0.507) -- (-2.469,0.370) -- (-2.432,0.225) -- (-2.374,0.091) -- (-2.289,-0.047) -- (-2.187,-0.172) -- (-2.065,-0.291) -- (-1.915,-0.408) -- (-1.755,-0.511) -- (-1.579,-0.604) -- (-1.377,-0.691) -- (-0.945,-0.825) -- (-0.476,-0.907) -- (-0.004,-0.933) -- (0.469,-0.908) -- (0.938,-0.826) -- (1.370,-0.693) -- (1.562,-0.612) -- (1.750,-0.514) -- (1.910,-0.412) -- (2.061,-0.294) -- (2.183,-0.176) -- (2.286,-0.051) -- (2.372,0.086) -- (2.430,0.220) -- (2.468,0.365) -- (2.480,0.503) -- (2.469,0.641) -- (2.433,0.786) -- (2.376,0.920) -- (2.297,1.050) -- (2.197,1.176) -- (2.069,1.302) -- (1.919,1.420) -- (1.760,1.523) -- (1.395,1.699) -- (0.965,1.835) -- (0.498,1.919) -- (0.011,1.948) -- (-0.461,1.923) -- (-0.931,1.843) -- (-1.364,1.711) -- (-1.556,1.629) -- (-1.744,1.532) -- (-1.915,1.423) -- (-2.057,1.313) -- (-2.180,1.195) -- (-2.289,1.062) -- (-2.370,0.933) -- (-2.432,0.790) -- (-2.469,0.645) -- (-2.480,0.507);
			\path[draw=dfgrey!35,line width=.21pt] (-1.995,0.577) -- (-1.986,0.466) -- (-1.958,0.356) -- (-1.910,0.242) -- (-1.846,0.137) -- (-1.759,0.030) -- (-1.661,-0.065) -- (-1.412,-0.242) -- (-1.107,-0.387) -- (-0.760,-0.495) -- (-0.395,-0.559) -- (-0.003,-0.582) -- (0.389,-0.560) -- (0.754,-0.496) -- (1.102,-0.389) -- (1.407,-0.244) -- (1.658,-0.068) -- (1.756,0.027) -- (1.843,0.134) -- (1.911,0.245) -- (1.957,0.353) -- (1.985,0.463) -- (1.995,0.574) -- (1.986,0.685) -- (1.960,0.794) -- (1.911,0.909) -- (1.848,1.014) -- (1.768,1.115) -- (1.664,1.216) -- (1.416,1.394) -- (1.112,1.539) -- (0.766,1.648) -- (0.401,1.713) -- (0.009,1.736) -- (-0.371,1.716) -- (-0.749,1.651) -- (-1.097,1.545) -- (-1.403,1.401) -- (-1.654,1.225) -- (-1.753,1.130) -- (-1.841,1.023) -- (-1.906,0.919) -- (-1.956,0.805) -- (-1.985,0.695) -- (-1.995,0.577);
			\path[draw=dfgrey!35,line width=.21pt] (-1.568,0.377) -- (-1.556,0.262) -- (-1.517,0.145) -- (-1.451,0.031) -- (-1.365,-0.072);
			\path[draw=dfgrey!35,line width=.21pt] (1.367,-0.070) -- (1.446,0.023) -- (1.505,0.121) -- (1.546,0.222) -- (1.566,0.325) -- (1.566,0.428) -- (1.546,0.531) -- (1.505,0.632) -- (1.442,0.735) -- (1.363,0.828) -- (1.266,0.915) -- (1.024,1.067) -- (0.729,1.183) -- (0.397,1.258) -- (0.045,1.288) -- (-0.310,1.270) -- (-0.649,1.206) -- (-0.962,1.096) -- (-1.217,0.952) -- (-1.321,0.868) -- (-1.409,0.777) -- (-1.478,0.682) -- (-1.528,0.582) -- (-1.558,0.480) -- (-1.568,0.377);
			\path[sw] (-1.458,-1.525) -- (-1.200,-1.605) -- (-0.929,-1.669) -- (-0.649,-1.717) -- (-0.361,-1.747) -- (-0.167,-1.758) -- (0.126,-1.759) -- (0.417,-1.743) -- (0.703,-1.709) -- (0.982,-1.658) -- (1.251,-1.591) -- (1.423,-1.537) -- (1.588,-1.477) -- (1.821,-1.374) -- (2.034,-1.258) -- (2.042,-1.206) -- (2.045,-1.151) -- (2.037,-1.034) -- (2.009,-0.909) -- (1.963,-0.783) -- (1.901,-0.659) -- (1.825,-0.542) -- (1.738,-0.437) -- (1.667,-0.369) -- (1.568,-0.294) -- (1.468,-0.239) -- (1.367,-0.296) -- (1.259,-0.349) -- (1.087,-0.420) -- (0.965,-0.461) -- (0.774,-0.513) -- (0.642,-0.542) -- (0.439,-0.574) -- (0.301,-0.589) -- (0.091,-0.601) -- (-0.050,-0.602) -- (-0.260,-0.592) -- (-0.399,-0.579) -- (-0.536,-0.560) -- (-0.737,-0.522) -- (-0.866,-0.490) -- (-1.052,-0.432) -- (-1.106,-0.480) -- (-1.142,-0.520) -- (-1.212,-0.612) -- (-1.293,-0.751) -- (-1.363,-0.908) -- (-1.417,-1.073) -- (-1.452,-1.238) -- (-1.466,-1.391) -- (-1.465,-1.448) -- cycle;
			\path[draw=supportR,line width=.95pt] (-0.887,-1.501) -- (-0.699,-1.532) -- (-0.571,-1.549) -- (-0.443,-1.563) -- (-0.249,-1.577) -- (-0.119,-1.582) -- (0.077,-1.583) -- (0.208,-1.579) -- (0.402,-1.567) -- (0.595,-1.547) -- (0.785,-1.519) -- (0.971,-1.484) -- (1.092,-1.456) -- (1.270,-1.409) -- (1.498,-1.335) -- (1.553,-1.314) -- (1.551,-1.294) -- (1.541,-1.211) -- (1.519,-1.102) -- (1.488,-0.992) -- (1.448,-0.883) -- (1.401,-0.778) -- (1.358,-0.698) -- (1.301,-0.607) -- (1.240,-0.526) -- (1.014,-0.602) -- (0.775,-0.662) -- (0.526,-0.705) -- (0.269,-0.732) -- (0.062,-0.741) -- (-0.199,-0.736) -- (-0.456,-0.714) -- (-0.708,-0.675) -- (-0.769,-0.841) -- (-0.827,-1.057) -- (-0.867,-1.285) -- (-0.880,-1.396) -- cycle;
			\path[so] (0.135,-1.283) -- (0.351,-1.272) -- (0.577,-1.249) -- (0.537,-0.976) -- (0.327,-0.997) -- (0.125,-1.007) -- cycle;
			\draw[wlead] (-1.361,-1.347) -- (-1.870,-1.930) -- (-2.060,-1.930);
			\fill[supportW] (-1.361,-1.347) circle[radius=.85pt];
			\node[anchor=east,text=supportW,inner sep=1pt] at (-2.060,-1.930) {$\mathcal{P}$};
			\draw[olead] (0.347,-1.238) -- (0.040,-2.100) -- (-0.140,-2.100);
			\fill[supportO] (0.347,-1.238) circle[radius=.85pt];
			\node[anchor=east,text=supportO,inner sep=1pt] at (-0.140,-2.100) {$\mathcal{R}$};
			\draw[rlead] (1.504,-1.332) -- (1.560,-1.910) -- (1.930,-1.910);
			\fill[supportR] (1.504,-1.332) circle[radius=.85pt];
			\node[anchor=west,text=supportR,inner sep=1pt] at (1.930,-1.910) {$\Omega$};
			\coordinate (uvOrigin) at (0,{-0.933+0.004*0.025/0.473});
			\draw[dfaxis] (uvOrigin) -- (0.469,-0.908) -- (0.938,-0.826)
			node[above right,inner sep=1.5pt,text=dfink] {$u$};
			\draw[dfaxis] (uvOrigin) -- (0,-0.60)
			node[above,inner sep=1.5pt,text=dfink] {$v$};
		\end{scope}
	\end{tikzpicture}
	\par\smallskip
	{\footnotesize
		\setlength{\tabcolsep}{6pt}\renewcommand{\arraystretch}{1.24}
		\begin{tabular}{@{}l@{\quad}ll@{}}
			& Sphere projection (at each of $\pm e_2$) & Torus projection \\
			\textcolor{supportW}{$\supp \mathcal{P}$} & $q^{-3}\le 4|y|\le q^3,\quad |z|\le 3/8$
			& $|u|,|v|\le 3h/2$ \\
			\textcolor{supportO}{$\supp \mathcal{R}$} & $|y|\le 3\rho/4,\quad \bigl||z|-1\bigr|\le \sqrt{3}(q^\delta-1)$
			& $|u|\le \sqrt{3}h/10,\quad |v|\le 3\rho/4$
		\end{tabular}\par}
	\caption{Projections of the supports of $\mathcal{P}$ and $\mathcal{R}$. The sphere shows the two incoming and two outgoing branches at $+e_2$. The same patches occur at $-e_2$ on the far side. The blue boundary on the torus is $\partial \Omega$. The drawing uses $\rho\le h/2$ and enlarges the local regions and their widths for visibility.}
	\label{fig:support-projections}
	\endgroup
\end{figure}

The map $\mathcal{P}$ changes the torus coordinate $u$ near $\pm e_2$
to control whether the orbit reaches the region where $\mathcal{R}$ interchanges
the toral and spherical directions. The map $\mathcal{R}$ performs this interchange
near this saddle exit. Their supports \footnote{The support of a diffeomorphism $F\colon M\to M$ is defined by $\operatorname{supp}(F)=\overline{\{x\in M:F(x)\ne x\}}$.} are chosen so that these changes
preserve the long visits near the spherical vertices.
Figure~\ref{fig:support-projections} illustrates the projections of the supports of $\mathcal{P}$ and $\mathcal{R}$ onto the torus and the sphere.

\subsubsection{The inspection map: \texorpdfstring{$\mathcal{P}$}{P}}
\begin{enumerate}
	\item On $[q^{-1},q]$, choose a smooth function $d$ such that
	$$
	d(t)=
	\begin{cases}
		0,   & q^{-\delta}\le t\le q^\delta,\\[2pt]
		h/4, & t\notin\left(q^{-2\delta},q^{2\delta}\right).
	\end{cases}
	$$
	Interpolate smoothly and monotonically on the two remaining intervals,
	then extend $d$ to $(0,\infty)$ by the formula $d(q^2t)=d(t)$.
	
	\item Choose a smooth function $\gamma:(0,\infty)\to[1/100,1]$ such that
	$$
	\gamma(t)=
	\begin{cases}
		1/100, & q^{-2}\le 4t\le q^2,\\[2pt]
		1,     & 4t\notin\left(q^{-3},q^3\right).
	\end{cases}
	$$
	Interpolate smoothly and monotonically on the two remaining
	intervals.
\end{enumerate}

\begin{Definition}\label{def:inspection-map}
	
In the vertex $\pm e_{2}$ chart, for $(u,v)\in \Omega$, $y\ne0$ and $|z|\le1/4$, set
$$
\mathcal{P}(u,v,y,z)
=\bigl(\gamma(|y|)u+\left(1-\gamma(|y|)\right)d(|y|),\,v,\,y,\,z\bigr).
$$

Let $\mathcal{P}$ be any $C^\infty$ diffeomorphism of $M$ that agrees with the
above formula, changes only the $u$-coordinate, and has support contained
in the union, in the vertex $\pm e_{2}$ charts, of the sets
$$
\bigl\{|u|,|v|\le 3h/2,\quad q^{-3}\le 4|y|\le q^3,\quad |z|\le 3/8\bigr\}.
$$
\end{Definition}

The map $\mathcal{P}$ acts on the $u$-coordinate by an affine transformation, where $d(|y|)$ determines the target position and $\gamma(|y|)$ determines the scaling factor. By moving $u$ close to $0$, $\mathcal{P}$ allows the orbit to enter the region where $\mathcal{R}$ (see Definition~\ref{def:interchange-map} below) interchanges the $u$- and $z$-directions, while moving $u$ close to $h/4$ keeps the orbit outside the support of $\mathcal{R}$, thereby preventing the interchange.

\subsubsection{The interchange map: \texorpdfstring{$\mathcal{R}$}{R}}

\begin{Definition}\label{def:interchange-map}
	Recall $\rho=1/10000$ and set $\beta=10(q^\delta-1)/h$.
In the vertex $\pm e_{2}$ chart, whenever
$$
(\beta u)^2+(|z|-1)^2\le 2(q^\delta-1)^2,
\qquad |v|,|y|\le \rho/2,
$$
define
$$
\mathcal{R}(u,v,y,z)
=\left(\frac{|z|-1}{\beta},\,v,\,y,\,
\operatorname{sgn}(z)(1-\beta u)\right).
$$
This is a clockwise quarter-turn in the $(\beta u,|z|-1)$-plane.
Extend it to a $C^\infty$ diffeomorphism $\mathcal{R}\colon M\to M$ by smoothly
cutting off the rotation angle as a function of the squared radius
and of $(v,y)$, taking $\mathcal{R}$ to be the identity outside
$$
(\beta u)^2+(|z|-1)^2<3(q^\delta-1)^2,
\qquad |v|,|y|<3\rho/4
$$
in the charts at $\pm e_2$.
\end{Definition}

The factor $\beta$ matches the torus and sphere scales in the
interchange. The small parameter $\rho$ localizes the modification near
the saddle exit, while the two radius bounds allow a smooth extension.

Since $\mathcal{R}$ leaves the $y$-coordinate unchanged, it preserves the distance to the edge of the spherical triangle and hence the time spent near the saddles. In this way, the interchange preserves the asymptotic behavior of $g$ responsible for the absence of physical measures.

\section{The diffeomorphism $f$ and its properties}
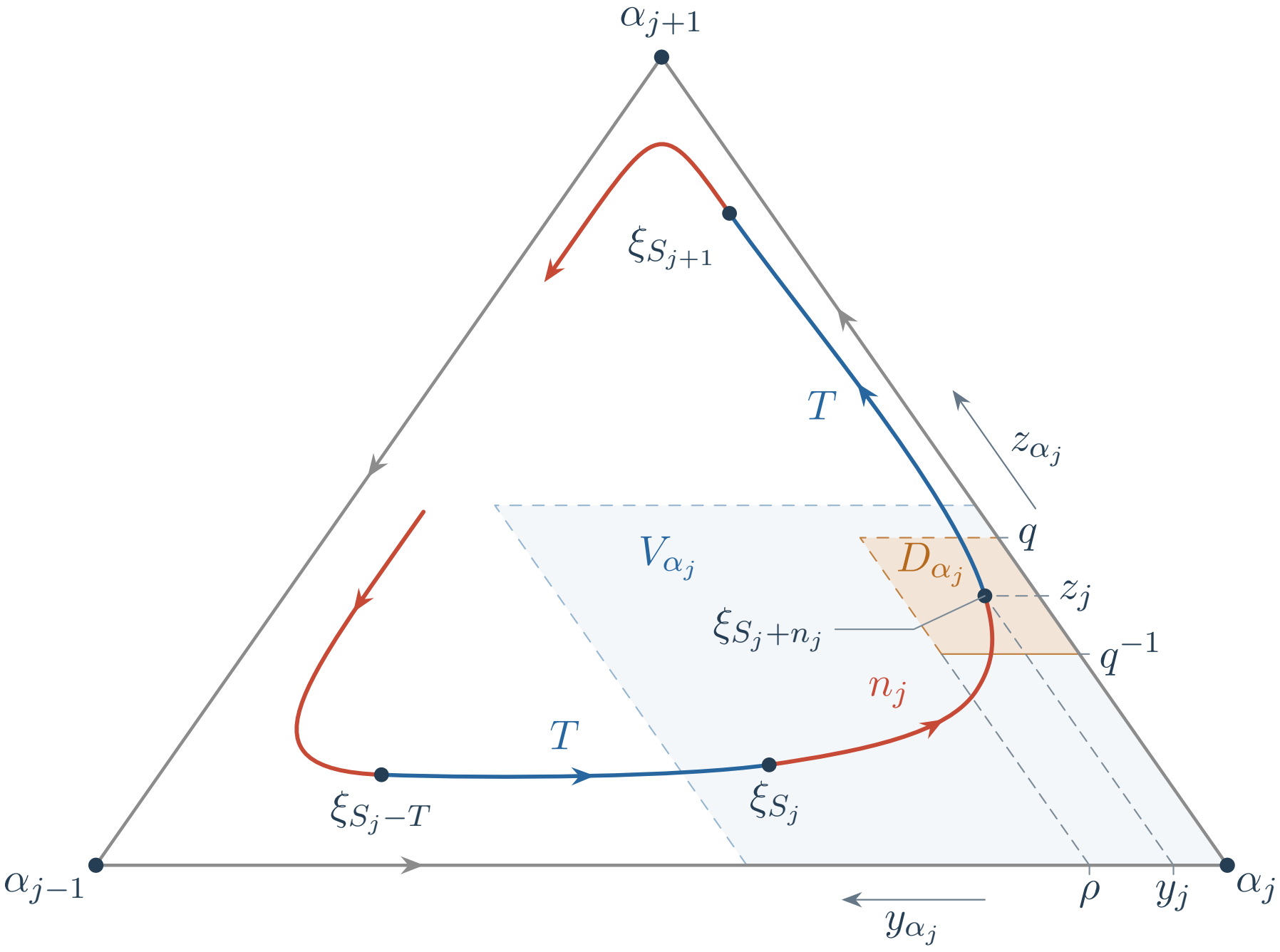
\begin{figure}[htbp]
	\centering
	\definecolor{stInk}{HTML}{253E53}
	\definecolor{stBlue}{HTML}{27669E}
	\definecolor{stRed}{HTML}{C74A36}
	\definecolor{stGold}{HTML}{B56A1E}
	
	\begin{tikzpicture}[
		line cap=round,line join=round,
		every node/.style={text=stInk,inner sep=2pt},
		edge line/.style={draw=black!45,line width=.85pt},
		orbit/.style={draw=stRed,line width=1.1pt},
		transit/.style={draw=stBlue,line width=1.05pt},
		proj/.style={draw=stInk!60,thin,densely dashed},
		arrow at/.style={
			postaction={decorate},
			decoration={markings,
				mark=at position #1 with {
					\arrow{Stealth[length=2.15mm,width=1.65mm]}
				}
			}
		}
		]
		
		\coordinate (A) at (0,0);
		\coordinate (B) at (10.5,0);
		\coordinate (C) at (5.25,7.5);
		
		\begin{scope}[shift={(B)},
			x={(-1cm,0cm)},y={(-.7cm,1cm)}]
			
			\fill[stBlue!5]
			(0,0)--(4.46,0)--(4.46,3.34)--(0,3.34)--cycle;
			
			\draw[stBlue!48,dashed]
			(4.46,0)--(4.46,3.34)--(0,3.34);
			
			\fill[stGold!18]
			(0,1.96)--(1.28,1.96)
			--(1.28,3.04)--(0,3.04)--cycle;
			
			\draw[stGold!85,thin]
			(0,1.96)--(1.28,1.96);
			
			\draw[stGold!85,thin,dashed]
			(1.28,1.96)--(1.28,3.04)--(0,3.04);
			
			\coordinate (P) at (3.6,.9317);
			\coordinate (Q) at (.5,2.5);
			
			\coordinate (Y) at (.5,0);
			\coordinate (Z) at (0,2.5);
			\coordinate (R) at (1.28,0);
			\coordinate (L) at (0,1.96);
			\coordinate (H) at (0,3.04);
			
			\draw[proj] (Y)--(Q)--(Z);
			\draw[proj] (R)--(1.28,1.96);
			
		\end{scope}
		
		\draw[edge line,arrow at=.52] (C)--(A);
		\draw[edge line,arrow at=.29] (A)--(B);
		\draw[edge line,arrow at=.69] (B)--(C);
		
		\foreach \p in {A,B,C}
		\fill[stInk] (\p) circle (2pt);
		
		\node[below left] at (A) {$\alpha_{j-1}$};
		\node[below right] at (B) {$\alpha_j$};
		\node[above=3pt] at (C) {$\alpha_{j+1}$};
		
		\foreach \p in {Y,R}
		\draw[stInk!60] (\p)--++(0,-.085);
		
		\foreach \p in {L,Z,H}
		\draw[stInk!60] (\p)--++(.09,0);
		
		\node[below=2pt] at (Y) {$y_j$};
		\node[below=2pt] at (R) {$\rho$};
		
		\node[right=3pt] at (Z) {$z_j$};
		\node[right=3pt] at (L) {$q^{-1}$};
		\node[right=3pt] at (H) {$q$};
		
		\draw[stInk!70,thin,-{Stealth[length=1.9mm]}]
		(8.25,-.32)--(6.92,-.32)
		node[midway,below=1pt] {$y_{\alpha_j}$};
		
		\draw[stInk!70,thin,-{Stealth[length=1.9mm]}]
		(8.72,3.31)--(7.95,4.41)
		node[midway,right=2pt] {$z_{\alpha_j}$};
		
		\node[text=stBlue] at (5.32,2.85)
		{$V_{\alpha_j}$};
		
		\node[text=stGold] at (7.76,2.79)
		{$D_{\alpha_j}$};
		
		\coordinate (I) at (2.65,.84);
		\coordinate (E) at (5.88,6.05);
		
		\draw[orbit,arrow at=.34] (3.04,3.28)
		.. controls (1.90,1.66) and (1.27,.89) .. (I);
		
		\draw[transit,arrow at=.55] (I)
		.. controls (3.75,.80) and (5.45,.82) .. (P);
		
		\draw[orbit,arrow at=.56] (P)
		.. controls (7.12,1.06) and (7.91,1.22) .. (8.17,1.62)
		.. controls (8.34,1.88) and (8.36,2.13) .. (Q);
		
		\draw[transit,arrow at=.54] (Q)
		.. controls (7.96,3.47) and (6.51,5.15) .. (E);
		
		\draw[orbit,-{Stealth[length=2.15mm]}] (E)
		.. controls (5.20,7.02) and (5.23,6.93) .. (4.16,5.41);
		
		\foreach \p in {I,P,Q,E}
		\fill[stInk] (\p) circle (1.95pt);
		
		\node[below=2pt] at (I)
		{$\xi_{S_j-T}$};
		
		\node[below=2pt,xshift=2pt] at (P)
		{$\xi_{S_j}$};
		
		\node[below left=1pt] at (E)
		{$\xi_{S_{j+1}}$};
		
		\node[above=2pt,text=stBlue] at (4.35,.93)
		{$T$};
		
		\node[text=stRed] at (7.36,1.60)
		{$n_j$};
		
		\node[text=stBlue] at (6.74,4.27)
		{$T$};
		
		\draw[stInk!60,thin]
		(Q)--++(-.66,-.31)--(6.86,2.19)
		node[left] {$\xi_{S_j+n_j}$};
		
	\end{tikzpicture}
	
	\caption{The orbit spends $n_j$ iterates near $\alpha_j$
		and reaches $D_{\alpha_j}$ at the point with local
		coordinates $(y_j,z_j)$. After another $T$ iterates,
		it arrives near $\alpha_{j+1}$.}
	\label{fig:saddle-visit-times}
\end{figure}

Using the maps of Proposition~\ref{prop:sphere-map}, Lemmas~\ref{lem:torus-map} and~\ref{lem:coupling-map}, and Definitions~\ref{def:inspection-map} and~\ref{def:interchange-map}, we define

\begin{equation}\label{eq:diffeomorphism}
	f=\left(\id_{\T^2}\times g\right)\circ \mathcal{L}\circ \mathcal{P}\circ \mathcal{R} .
\end{equation}
For each vertex $\alpha$, let $\left(y_\alpha,z_\alpha\right)$ be the coordinates on $V_\alpha$ and set
$$
D_\alpha=\left\{\xi\in V_\alpha:
0<\left|y_\alpha\left(\xi\right)\right|<\rho,\quad q^{-1}\le \left|z_\alpha\left(\xi\right)\right|<q\right\}.
$$
Write $f^n\left(x\right)=\left(p_n,\xi_n\right)\in\mathbb T^2\times S^2$. For $\xi_0$ in an open spherical triangle and distinct from its barycentre, set
$$
S_1=T+\min\left\{m\ge0:\xi_m\in\textstyle\bigcup_\alpha D_\alpha\right\}.
$$
Given $S_j$, define $\alpha_j$, $n_j$, $\left(y_j,z_j\right)$, and $S_{j+1}$ by

\begin{equation}\label{eq:saddle-visit-times}
	\begin{aligned}
		\left\{\alpha_j\right\}
		&=\left\{\alpha:\xi_{S_j}\in V_\alpha\right\},\\
		n_j
		&=\min\left\{n\ge0:q^{2n}\left|z_{\alpha_j}\left(\xi_{S_j}\right)\right|\ge q^{-1}\right\},\\
		\left(y_j,z_j\right)
		&=\left(y_{\alpha_j},z_{\alpha_j}\right)\left(\xi_{S_j+n_j}\right)
		=\left(q^{-4n_j}y_{\alpha_j}\left(\xi_{S_j}\right),\,
		q^{2n_j}z_{\alpha_j}\left(\xi_{S_j}\right)\right),\\
		S_{j+1}
		&=S_j+n_j+T.
	\end{aligned}
\end{equation}
See Figure~\ref{fig:saddle-visit-times} for an illustration of these quantities.

\subsection{Partial hyperbolicity}
We first show that the sphere coordinate of every recurrent point of $f$ is a vertex or a source. In this respect, the sphere coordinate has the same asymptotic behavior as under $g$, even though $\mathcal{R}$ interchanges a sphere direction and a torus direction.
\begin{lemma}\label{lem:recurrent-tori}
	The recurrent set of $f$ is contained in the union (denoted by $K$) of the tori over the vertices and sources on the sphere. Moreover, if $\xi_0\in U\setminus\{s_U\}$ for some open spherical triangle $U$, then $\xi_{S_j+n_j}\in D_{\alpha_j}$ for every $j\ge1$.
\end{lemma}

\begin{proof}
	The notation used in the following proof is illustrated in Figure~\ref{fig:recurrent-tori}.
	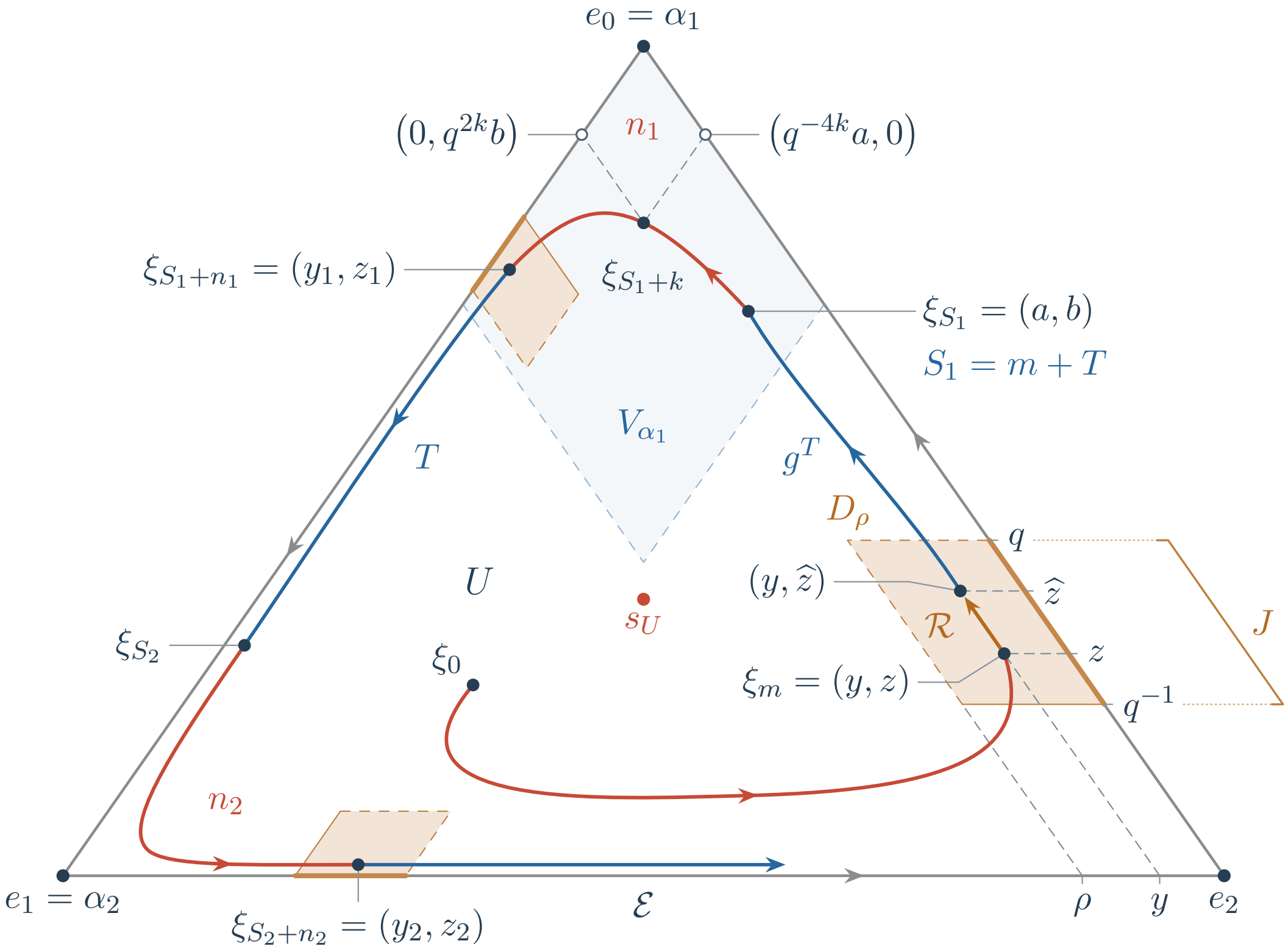
\begin{figure}[htbp]
		\centering
		\definecolor{stInk}{HTML}{253E53}
		\definecolor{stBlue}{HTML}{27669E}
		\definecolor{stRed}{HTML}{C74A36}
		\definecolor{stGold}{HTML}{B56A1E}
		\begin{tikzpicture}[
			line cap=round,line join=round,
			every node/.style={text=stInk,inner sep=2pt},
			edge line/.style={draw=black!45,line width=.85pt},
			orbit/.style={draw=stRed,line width=1.1pt},
			transit/.style={draw=stBlue,line width=1.05pt},
			proj/.style={draw=stInk!60,thin,densely dashed},
			guide/.style={draw=stInk!55,line width=.42pt},
			arrow at/.style={postaction={decorate},decoration={markings,
					mark=at position #1 with {\arrow{Stealth[length=2.15mm,width=1.65mm]}}}}
			]
			\coordinate (A) at (0,0);
			\coordinate (B) at (12.6,0);
			\coordinate (C) at (6.3,9);
			\coordinate (source) at (6.3,3);
			
			\def\exitstrip#1#2#3{%
				\fill[stGold!18] (0,#1)--(#3,#1)--(#3,#2)--(0,#2)--cycle;
				\draw[stGold!85,thin] (0,#1)--(#3,#1);
				\draw[stGold!85,thin,dashed] (#3,#1)--(#3,#2)--(0,#2);
			}
			\begin{scope}[shift={(C)},x={(.7cm,-1cm)},y={(-.7cm,-1cm)}]
				\fill[stBlue!5] (0,0)--(2.8,0)--(2.8,2.8)--(0,2.8)--cycle;
				\draw[stBlue!48,dashed] (2.8,0)--(2.8,2.8)--(0,2.8);
				\exitstrip{1.85}{2.65}{.84}
				\coordinate (P) at (2.25,.625);
				\coordinate (Q) at ({2.25*(.625/2.25)^2},2.25);
				\pgfmathsetmacro{\midcoord}{(2.25*.625^2)^(1/3)}
				\coordinate (K) at (\midcoord,\midcoord);
				\coordinate (Ky) at (\midcoord,0);
				\coordinate (Kz) at (0,\midcoord);
				\draw[proj] (Ky)--(K)--(Kz);
				\coordinate (Ltop) at (0,1.85);
				\coordinate (Htop) at (0,2.65);
			\end{scope}
			
			\begin{scope}[shift={(B)},x={(-1cm,0cm)},y={(-.7cm,1cm)}]
				\exitstrip{1.86}{3.64}{1.54}
				\coordinate (M) at (.70,2.41);
				\coordinate (Mh) at (.70,3.09);
				\coordinate (Y) at (.70,0);
				\coordinate (Rho) at (1.54,0);
				\coordinate (L) at (0,1.86);
				\coordinate (Z) at (0,2.41);
				\coordinate (Zh) at (0,3.09);
				\coordinate (H) at (0,3.64);
				\draw[proj] (Y)--(M)--(Z) (Mh)--(Zh) (Rho)--(1.54,1.86);
				\draw[stGold!60,thin,densely dotted] (-.48,3.64)--(-1.82,3.64)
				(-.86,1.86)--(-1.82,1.86);
				\draw[stGold!85,line width=.65pt] (-1.82,1.86)--(-1.94,1.86)
				--(-1.94,3.64)--(-1.82,3.64);
				\node[text=stGold] at (-2.34,2.75) {$J$};
			\end{scope}
			\begin{scope}[shift={(A)},x={(.7cm,1cm)},y={(1cm,0cm)}]
				\exitstrip{2.52}{3.72}{.70}
				\coordinate (Lleft) at (0,2.52);
				\coordinate (Hleft) at (0,3.72);
				\coordinate (Next) at (2.50,.22);
				\coordinate (End) at (.12,3.12);
			\end{scope}
			
			\draw[edge line,arrow at=.615] (C)--(A);
			\draw[edge line,arrow at=.69] (A)--(B);
			\draw[edge line,arrow at=.536] (B)--(C);
			\foreach \lo/\hi in {L/H,Ltop/Htop,Lleft/Hleft}
			\draw[stGold!80,line width=1.55pt] (\lo)--(\hi);
			\foreach \p in {A,B,C}
			\fill[stInk] (\p) circle (2pt);
			\node[below=3pt] at (A) {$e_1=\alpha_2$};
			\node[below=3pt] at (B) {$e_2$};
			\node[above=3pt] at (C) {$e_0=\alpha_1$};
			\node[below=3pt] at (6.3,0) {$\mathcal E$};
			\fill[stRed] (source) circle (2pt) node[below=2pt,text=stRed] {$s_U$};
			\node[font=\large] at (4.52,3.20) {$U$};
			\node[text=stBlue] at (6.3,4.88) {$V_{\alpha_1}$};
			
			\coordinate (Start) at (4.45,2.07);
			\draw[orbit,arrow at=.54] (Start) .. controls (3.3,.70) and (5.84,.83)
			.. (7.42,.87) .. controls (9.82,.93) and (10.55,1.38) .. (M);
			\node[above left=1pt] at (Start) {$\xi_0$};
			
			\draw[stGold,line width=1.12pt,-{Stealth[length=2mm,width=1.45mm]},
			shorten >=2.2pt] (M)--(Mh);
			\node[text=stGold] at (9.51,2.72) {$\mathcal{R}$};
			\draw[guide] (M)--(9.72,2.10)--(9.28,2.10) node[left] {$\xi_m=(y,z)$};
			\draw[guide] (Mh)--(9.18,3.19)--(8.37,3.19) node[left] {$\left(y,\widehat z\right)$};
			\node[text=stGold] at (8.52,3.94) {$D_\rho$};
			\foreach \p/\lab in {Y/y,Rho/\rho}
			\draw[guide] (\p)--++(0,-.085) node[below=1pt] {$\lab$};
			\foreach \p/\lab in {L/{q^{-1}},Z/z,Zh/{\widehat z},H/q}
			\draw[guide] (\p)--++(.09,0) node[right=1pt] {$\lab$};
			
			\draw[transit,arrow at=.525] (Mh)
			.. controls (9.18,3.98) and (7.94,5.24) .. (P);
			\node[text=stBlue] at (8.02,4.55) {$g^T$};
			\draw[guide] (P)--(9.25,6.125) node[right] {$\xi_{S_1}=(a,b)$};
			\node[text=stBlue,anchor=west] at (9.25,5.54) {$S_1=m+T$};
			
			\begin{scope}[shift={(C)},x={(.7cm,-1cm)},y={(-.7cm,-1cm)}]
				\draw[orbit,arrow at=.22] plot[variable=\t,domain=.625:2.25,
				samples=85] ({2.25*(.625/\t)^2},\t);
			\end{scope}
			\node[text=stRed] at (6.3,8.10) {$n_1$};
			\node[below=9pt] at (K) {$\xi_{S_1+k}$};
			\draw[guide] (Kz)--++(-.58,0) node[left] {$\left(0,q^{2k}b\right)$};
			\draw[guide] (Ky)--++(.58,0) node[right] {$\left(q^{-4k}a,0\right)$};
			\draw[guide] (Q)--++(-1.14,0) node[left] {$\xi_{S_1+n_1}=(y_1,z_1)$};
			
			\draw[transit,arrow at=.43] (Q)
			.. controls (4.01,5.60) and (2.64,3.47) .. (Next);
			\node[text=stBlue] at (3.95,4.55) {$T$};
			\draw[orbit,arrow at=.72] (Next)
			.. controls (1.08,1.22) and (.67,.54) .. (.91,.29)
			.. controls (1.09,.09) and (2.02,.12) .. (End);
			\node[text=stRed] at (1.77,.78) {$n_2$};
			\draw[transit,-{Stealth[length=2.15mm,width=1.65mm]}]
			(End) .. controls (4.45,.12) and (5.95,.12) .. (7.84,.12);
			\draw[guide] (Next)--++(-.81,0) node[left] {$\xi_{S_2}$};
			\draw[guide] (End)--++(0,-.40) node[below] {$\xi_{S_2+n_2}=(y_2,z_2)$};
			\foreach \p in {Start,M,Mh,P,K,Q,Next,End}
			\fill[stInk] (\p) circle (1.95pt);
			\foreach \p in {Ky,Kz}
			\filldraw[draw=stInk!80,fill=white,line width=.6pt] (\p) circle (1.65pt);
		\end{tikzpicture}
		
		\caption{Notation in the proof of Lemma~\ref{lem:recurrent-tori}.}
		\label{fig:recurrent-tori}
	\end{figure}

	Let $\pi(p,\xi)=\xi$ and let $\mathcal E$ be the union of the edges.
	In the vertex charts put
	$$
	D_\rho=\bigcup_\alpha\{|y|<\rho,\ q^{-1}\le |z|<q\},\qquad
	J=\bigcup_\alpha\{y=0,\ q^{-1}\le |z|\le q\}.
	$$
	Note that $D_\rho\setminus\mathcal E=\bigcup_\alpha D_\alpha$.
	
	By Definition~\ref{def:interchange-map}, for every $(u,v,y,z)\in\supp(\mathcal{R})$, we have
	$$
	\mathcal{R}(u,v,y,z)=\left(\widehat u,v,y,\widehat z\right)
	$$
	with
	$$
	\left(\beta\widehat u\right)^2+\left(|\widehat z|-1\right)^2
	=(\beta u)^2+(|z|-1)^2\le 3(q^\delta-1)^2.
	$$
	Consequently,
	$$
	|z|,\,|\widehat z|\in\left[1-\sqrt3(q^\delta-1),\,1+\sqrt3(q^\delta-1)\right]
	\subset\left(q^{-2\delta},q^{2\delta}\right)\subset\left(q^{-1},q\right).
	$$
	On each open edge, $g$ moves every point towards the terminal vertex, and $g\left(0,\pm q^{-1}\right)=(0,\pm q)$ by Proposition~\ref{prop:sphere-map}\ref{locallinear}. Hence
	$$
	g^k(J)\cap\bigcup_{\alpha=\pm e_2}\{y=0,\ q^{-2\delta}\le |z|\le q^{2\delta}\}=\varnothing
	\qquad(k\ge1).
	$$
	
	For every $(y,z)\in\pi\left(\supp(\mathcal{R})\right)$ and $1\le k<T$, we have
	$$
	q^{4k}|y|\le q^{4T}\rho<\varepsilon,\qquad |z|\le q^{2\delta}<q^4.
	$$
	Thus, by Proposition~\ref{prop:sphere-map}\ref{locallinear},
	$$
	g^{-k}(y,z)=\left(q^{4k}y,q^{-2k}z\right).
	$$
	Since $q^{-2k}|z|\le q^{-2+2\delta}<q^{-1}$, it follows that
	$$
	g^k(D_\rho)\cap\pi\left(\supp(\mathcal{R})\right)=\varnothing
	\qquad(1\le k<T).
	$$
	
	Fix $x=(p_0,\xi_0)\in M$ with $\xi_0\in U\setminus\{s_U\}$. By Proposition~\ref{prop:sphere-map}\ref{interior-to-saddle-exit}, the time
	$$
	m:=\min\{k\ge0:g^k(\xi_0)\in D_\rho\}
	$$
	is well defined. Since $\pi\left(\supp(\mathcal{R})\right)\subset D_\rho$, we have
	$$
	\mathcal{R}\left(p',g^k(\xi_0)\right)=\left(p',g^k(\xi_0)\right)
	\qquad(p'\in\T^2,\ 0\le k<m).
	$$
	As $\mathcal{P}$ and $\mathcal{L}$ fix the sphere coordinate, it follows that
	$$
	\xi_k=g^k(\xi_0)\qquad(0\le k\le m).
	$$
	In particular, $\xi_m\in D_\rho\setminus\mathcal E=\bigcup_\alpha D_\alpha$, and hence $S_1=m+T$ by the definition of $S_1$.
	
	Write $(y,z)=\xi_m$ and $\left(y,\widehat z\right)=\pi\left(\mathcal{R}\left(f^m(x)\right)\right)$ in this chart. Then $q^{-1}\le|\widehat z|<q$. Since $\left(y,\widehat z\right)\in D_\rho$ and $g^k(D_\rho)\cap\pi\left(\supp(\mathcal{R})\right)=\varnothing$ for $1\le k<T$, we have
	$$
	\xi_{m+k}=g^k\left(y,\widehat z\right)\qquad(1\le k\le T).
	$$
	Thus, by Proposition~\ref{prop:sphere-map}\ref{cbtv}, in the terminal vertex chart,
	\begin{equation}\label{entrance states}
		(a,b):=\xi_{S_1}=g^T\left(y,\widehat z\right),\qquad
		q^{-2}\le |a|\le q^2,\qquad 0<|y|\le |b|\le q^6|y|.
	\end{equation}
	
	Recall from~\eqref{eq:saddle-visit-times} that
	$$
	n_1=\min\{k\ge0:q^{2k}|b|\ge q^{-1}\}.
	$$
	We claim that
	$$
	g^k(a,b)=\left(q^{-4k}a,q^{2k}b\right)\qquad(0\le k\le n_1).
	$$
	Indeed, for every $0\le k\le n_1$, we have
	$$
	|q^{-4k}a|\le q^2,\qquad |q^{2k}b|\le q^{2n_1}|b|<q,
	$$
	where the last inequality follows from the minimality of $n_1$ and $|b|\le q^6\rho<q^{-1}$. Moreover,
	$$
	\min\{|q^{-4k}a|,|q^{2k}b|\}^3
	\le |a||b|^2\le q^{14}|y|^2
	\le q^{14}\rho^2<\varepsilon^3.
	$$
	Thus $\left(q^{-4k}a,q^{2k}b\right)$ lies in one of the two rectangles in Proposition~\ref{prop:sphere-map}\ref{locallinear}, proving the claim.
	
	For $k<n_1$, one has $q^{2k}|b|<q^{-1}$, so $\mathcal{R}$ is the identity there. Consequently,
	$$
	\xi_{S_1+k}=g^k(a,b)=\left(q^{-4k}a,q^{2k}b\right)
	\qquad(0\le k\le n_1).
	$$
	At $k=n_1$, we obtain
	$$
	(y_1,z_1)=\left(q^{-4n_1}a,q^{2n_1}b\right).
	$$
	By the minimality of $n_1$, we have
	$$
	q^{-1}\le |z_1|<q,\qquad q^{-2n_1}=\frac{|b|}{|z_1|}\le q|b|.
	$$
	Consequently, by~\eqref{entrance states},
	$$
	0<|y_1|=q^{-4n_1}|a|\le q^2(q|b|)^2\le q^{16}|y|^2<\tfrac12|y|,
	$$
	since $|y|<\rho$ and $q^{16}\rho<1/2$. In particular, $\xi_{S_1+n_1}\in D_{\alpha_1}\subset D_\rho\setminus\mathcal E$.
	
	We now estimate the distance from $\xi_\ell$ to $\mathcal E$ for $m\le\ell\le S_1+n_1$. Let $C$ be a common Lipschitz constant for the maps $g^k\circ(y_\alpha,z_\alpha)^{-1}$ over all vertices $\alpha$ and $0\le k\le T$.
	
	Since $(0,z),\left(0,\widehat z\right)\in J$ and $g^k(J)\subset\mathcal E$ for $0\le k\le T$, we have
	$$
	\max_{m\le\ell\le S_1}d(\xi_\ell,\mathcal E)\le C|y|.
	$$
	For $0\le k\le n_1$, since both $\left(0,q^{2k}b\right)$ and $\left(q^{-4k}a,0\right)$ lie on the edges of the spherical triangle, we have
	$$
	\begin{aligned}
		d\left(\xi_{S_1+k},\mathcal E\right)
		&\le C\min\{|q^{-4k}a|,|q^{2k}b|\}\\
		&\le C\left(|a||b|^2\right)^{1/3}\\
		&\le C\left(q^{14}|y|^2\right)^{1/3}.
	\end{aligned}
	$$
	Combining these two estimates gives
	$$
	\max_{m\le\ell\le S_1+n_1}d(\xi_\ell,\mathcal E)
	\le C\max\left\{|y|,(q^{14}|y|^2)^{1/3}\right\}.
	$$
	
	Since $\xi_{S_1+n_1}\in D_{\alpha_1}\subset D_\rho\setminus\mathcal E$, we can repeat the same argument starting at time $S_1+n_1$. It follows that all the quantities in~\eqref{eq:saddle-visit-times} are well defined, that the equalities therein hold, and that
	$$
	\xi_{S_j+n_j}\in D_{\alpha_j},\qquad |y_j|\le 2^{-j}|y|\qquad(j\ge1).
	$$
	Consequently,
	$$
	\max_{S_j+n_j\le\ell\le S_{j+1}+n_{j+1}}d(\xi_\ell,\mathcal E)
	\le C\max\left\{|y_j|,(q^{14}|y_j|^2)^{1/3}\right\}
	\longrightarrow0.
	$$
	Therefore,
	$$
	d(\xi_\ell,\mathcal E)\longrightarrow0\qquad(\ell\to+\infty).
	$$
	Since $d(\xi_0,\mathcal E)>0$, $x$ is not recurrent.
	
	Finally, suppose that $\xi_0$ lies on an open edge with terminal vertex $\alpha'$. Until $\mathcal{R}$ first changes the sphere coordinate, $\xi_k=g^k(\xi_0)$. If this never occurs, then $\xi_k\to\alpha'$. Otherwise, the modified point has coordinates $\left(0,\widehat z\right)$ with $q^{-2\delta}\le|\widehat z|\le q^{2\delta}$ and hence belongs to $J$. As shown above,
	$$
	g^k(J)\cap\bigcup_{\alpha=\pm e_2}\{y=0,\ q^{-2\delta}\le |z|\le q^{2\delta}\}=\varnothing
	\qquad(k\ge1).
	$$
	All subsequent sphere iterates therefore follow $g$ and converge to $\alpha'$. Hence $x$ is not recurrent.
\end{proof}

We use the dynamics on the recurrent set to construct the uniformly contracting bundle $E^s$.
Although both $A$ and $\mathcal{Q}$ contract the $v$-coordinate, the $v$-direction is no longer $Df$-invariant since the cutoff functions in $\mathcal{P}$ and $\mathcal{R}$ depend on $v$.
\begin{lemma}\label{lem:partial-hyperbolicity}
	$f$ admits a partially hyperbolic splitting $TM=E^{s}\oplus E^{cu}$ where $E^{cu}=\mathbb R e_u\oplus TS^2$. Moreover, there is some constant $C>1$ such that
	\begin{equation}\label{eq:center-unstable-inverse-bound}
		\sup_{x\in M}\left\|\left(\left.Df_x^m\right|_{E^{cu}}\right)^{-1}\right\|<C\cdot 3^m \qquad\left(m\ge0\right).
	\end{equation}
\end{lemma}

\begin{proof}
	We first show that $E^{cu}$ is $Df$-invariant.
	\begin{Claim}
		$E^{cu}$ is $Df$-invariant.
	\end{Claim}
	\begin{proof}
		With respect to the splitting
		$$
		TM=E^{cu}\oplus\mathbb R e_v,
		\qquad E^{cu}=\mathbb R e_u\oplus TS^2,
		$$
		the derivatives of $\mathcal{R}$, $\mathcal{P}$, and $\mathrm{id}\times g$ all have the form
		$$
		\begin{pmatrix}
			* & *\\
			0 & 1
		\end{pmatrix},
		$$
		since these maps preserve the $v$-coordinate.
		Moreover, by Lemma~\ref{lem:coupling-map},
		$$
		D\mathcal{L}=\begin{pmatrix}
			* & *\\
			0 & \lambda^{-1}
		\end{pmatrix}.
		$$
		It follows from~\eqref{eq:diffeomorphism} that
		$$
		Df=\begin{pmatrix}
			* & *\\
			0 & \lambda^{-1}
		\end{pmatrix}.
		$$
		Thus $E^{cu}$ is $Df$-invariant.
	\end{proof}	
	
	We note the following facts from the definitions:
	\begin{itemize}
		\item By the support bounds in Definitions~\ref{def:inspection-map} and~\ref{def:interchange-map} and the properties of $\theta$ and $\mathcal{L}$ in Proposition~\ref{prop:sphere-map}\ref{theta} and Lemma~\ref{lem:coupling-map}, $f$ acts as the direct product of a toral diffeomorphism and the sphere diffeomorphism $g$ near each torus in $K$.
		\item For every vertex $\alpha$ on the sphere and every $m\ge1$, in the vertex coordinates,
		$$
		\left\|\left(Dg^m_{\alpha}\right)^{-1}\right\|
		=
		\left\|
		\begin{pmatrix}
			q^{4m} & 0\\
			0 & q^{-2m}
		\end{pmatrix}
		\right\|
		=q^{4m}.
		$$
		\item At each source $s$ (i.e., barycentre), we have $\left\|\left(Dg_s^m\right)^{-1}\right\|\to0$ as $m\to \infty$.
		
		\item The torus map on $K$ is $A$ or $\mathcal{Q}$ by Proposition~\ref{prop:sphere-map}\ref{theta} and Lemma~\ref{lem:coupling-map}. For every $p\in\mathbb T^2, m\ge1, t>0$, by \eqref{eq:torus-horizontal-growth}, there is some constant $C_{t}>0$ depending only on $t$ such that 
		$$
		\left\|\left(\left.DA^m_p\right|_{\mathbb Re_u}\right)^{-1}\right\|=\lambda^{-m},
		\qquad
		\left\|\left(\left.D\mathcal{Q}^m_p\right|_{\mathbb Re_u}\right)^{-1}\right\|
		\le C_t e^{tm}
		.$$
		
	\end{itemize}
	As a consequence, taking $t=2\log q$ and using the product structure
	on $K$, for all sufficiently
	large $m$,
	$$
	\sup_{x\in K}
	\left\|\left(\left.Df^m_x\right|_{E^{cu}}\right)^{-1}\right\|
	\le \max\left\{\lambda^{-m},\,C_{2\log q}\,q^{2m},\,q^{4m}\right\}
	<2^m,
	$$
	since $q^4<2$. Since every $f^m$-invariant probability is supported on $K$ by Lemma \ref{lem:recurrent-tori}, compactness
	of empirical measures and submultiplicativity give that for all sufficiently large $m$,
	$$
	\sup_{x\in M}\left\|\left(\left.Df^m_x\right|_{E^{cu}}\right)^{-1}\right\|<3^m.
	$$
	
	Hence for some constant $C>1$, we have 
	\begin{equation}\label{eq:global-inverse-bound}
		\sup_{x\in M}\left\|\left(\left.Df^m_x\right|_{E^{cu}}\right)^{-1}\right\|<C\cdot 3^m \qquad\left(m\ge0\right).
	\end{equation}
	On the complete metric space of continuous vector fields with $e_v$-component one,
	equipped with the supremum norm, define
	$$
	\left(\mathcal T\left(w\right)\right)\left(x\right)=\lambda^{-1}\left(Df_x\right)^{-1}\left(w\left(f\left(x\right)\right)\right).
	$$
	Since $Df$ multiplies the $e_v$-component by $\lambda^{-1}$ \footnote{Both $\mathcal{P}$ and $\mathcal{R}$ fix the $v$-coordinate, and $\mathrm{id}_{\mathbb T^2}\times g$ fixes the torus coordinate. Thus the factor $\lambda^{-1}$ comes from $D\mathcal{L}$ by Lemma~\ref{lem:coupling-map}.},
	$\mathcal T$ preserves this space. Since $\left(w_1-w_2\right)\left(f^n\left(x\right)\right)\in E^{cu}_{f^n\left(x\right)}$, iterating the definition
	of $\mathcal T$ and applying \eqref{eq:global-inverse-bound} give
	$$
	\begin{aligned}
		\left\|\mathcal T^n\left(w_1\right)-\mathcal T^n\left(w_2\right)\right\|_\infty
		&=\lambda^{-n}\sup_{x\in M}
		\left\|\left(Df_x^n\right)^{-1}\left(\left(w_1-w_2\right)\left(f^n\left(x\right)\right)\right)\right\|\\
		&\le \lambda^{-n}\sup_{x\in M}
		\left\|\left(\left.Df_x^n\right|_{E^{cu}}\right)^{-1}\right\|
		\left\|w_1-w_2\right\|_\infty\\
		&\le C\left(3/\lambda\right)^n\left\|w_1-w_2\right\|_\infty.
	\end{aligned}
	$$
	As $3<\lambda$, some iterate $\mathcal T^n$ is a contraction.
	Let $w$ be the unique fixed point of $\mathcal T^n$. Since
	$$
	\mathcal T^n\left(\mathcal T(w)\right)
	=\mathcal T\left(\mathcal T^n(w)\right)
	=\mathcal T(w),
	$$
	the uniqueness of the fixed point of $\mathcal T^n$ implies that
	$\mathcal T(w)=w$. As a consequence, we have
	$$
	w\left(x\right)=\left(\mathcal T\left(w\right)\right)\left(x\right)=\lambda^{-1}\left(Df_x\right)^{-1}\left(w\left(f\left(x\right)\right)\right),
	$$
	and hence $Df_x\left(w\left(x\right)\right)=\lambda^{-1}w\left(f\left(x\right)\right)$. Iterating this identity
	and using the chain rule gives
	$$
	Df_x^n\left(w\left(x\right)\right)
	=\lambda^{-1}Df_{f\left(x\right)}^{n-1}\left(w\left(f\left(x\right)\right)\right)
	=\cdots
	=\lambda^{-n}w\left(f^n\left(x\right)\right).
	$$ The invariant line $E^s_x:=\mathbb R w\left(x\right)$ satisfies
	$$
	\left\|\left.Df_x^n\right|_{E^s_x}\right\|
	=\frac{\left\|Df_x^n\left(w\left(x\right)\right)\right\|}{\left\|w\left(x\right)\right\|}
	=\lambda^{-n}\frac{\left\|w\left(f^n\left(x\right)\right)\right\|}{\left\|w\left(x\right)\right\|}.
	$$
	The ratio is uniformly bounded since $w$ is continuous and nowhere
	zero on the compact manifold $M$. Thus $E^s$ is uniformly contracting,
	and \eqref{eq:global-inverse-bound} gives domination since $3<\lambda$.
\end{proof}

\subsection{Expansion on $E^{cu}$}

We first show that, for almost every orbit, the torus coordinate lies in $\Omega$ at all sufficiently late entrances near $\pm e_2$.
The key observation is that the orbit spends sufficiently long near $\pm e_1$ for $\mathcal{Q}$ to send the torus coordinate into $\Omega$.
\begin{lemma}\label{lem:eventual-torus-entry}
	For Lebesgue almost every $x\in M$,
	$$
	\#\left\{j\ge1:\alpha_j\in\left\{+e_2,-e_2\right\},\ p_{S_j}\notin \Omega\right\}<\infty.
	$$
\end{lemma}
\begin{proof}
	
	Write $\Omega^c=\mathbb T^2\setminus \Omega$. For $N\ge2$, set
	$$
	B_N=\mathcal{Q}^{-\left\lfloor N/2\right\rfloor}\left(\Omega^c\right)
	$$
	and
	$$
	F_N=\left\{x\in M:\exists j\ge2,\ S_j=N,\ \alpha_j\in\left\{\pm e_1\right\},\
	n_j\ge N/2,\ S_{j-1}\le 3n_{j-1}/2,\ p_{S_{j+1}}\notin \Omega\right\}.
	$$
Intuitively, $B_N$ consists of the points whose images under $\mathcal{Q}^{\lfloor N/2\rfloor}$ lie outside $\Omega$, while $F_N$ consists of the points whose orbits enter a neighbourhood of $\pm e_1$ at time $N$ and whose torus coordinates still lie outside $\Omega$ upon the subsequent entrance near $\pm e_2$, despite the long stay near $\pm e_1$.
	
	\begin{Claim}\label{clm:summable-exceptional-sets}
		$$\sum_{N\ge2}\Leb\left(F_N\right)<\infty.$$
	\end{Claim}
	\begin{figure}[htbp]
		\centering
		\begin{tikzpicture}[
			x=1cm,y=1cm,font=\small,>=stealth,
			axis/.style={->,black!55,thin},
			guide/.style={densely dashed,black!38,thin},
			stay/.style={->,blue!58!black,line width=.9pt},
			passage/.style={->,red!60!black,line width=.9pt},
			dot/.style={circle,fill=black!75,inner sep=1.45pt},
			time/.style={font=\scriptsize,inner sep=2pt}
			]
			
			\coordinate (A) at (0,0);
			\coordinate (B) at (8,0);
			\coordinate (P) at (.23,2.12);
			\coordinate (Q) at (2.32,.26);
			\coordinate (R) at (5.68,.32);
			\coordinate (S) at (7.76,2.18);
			
			\draw[axis] (A)--(2.85,0) node[below] {$|z|$};
			\draw[axis] (A)--(0,2.68) node[above] {$|y|$};
			\draw[axis] (B)--(5.15,0) node[below] {$|y|$};
			\draw[axis] (B)--(8,2.68) node[above] {$|z|$};
			
			\node[dot,label=below:$\alpha_j$] at (A) {};
			\node[dot,label=below:$\alpha_{j+1}$] at (B) {};
			
			\draw[guide] (P)--(0,2.12)
			node[left,black] {$|y_{\alpha_j}\left(\xi_{S_j}\right)|\le q^2$};
			\draw[guide] (Q)--(0,.26)
			node[left,black] {$|y_j|$};
			
			\draw[guide] (R)--(8,.32)
			node[right,black] {$|z_{\alpha_{j+1}}\left(\xi_{S_{j+1}}\right)|$};
			\draw[guide] (S)--(8,2.18)
			node[right,black] {$|z_{j+1}|\ge q^{-1}$};
			
			\draw[stay] (P)
			.. controls (.33,.57) and (1.06,.32) .. (Q);
			\node[align=center,text=blue!58!black] at (1.65,1.38)
			{$n_j$ iterates\\[2pt]
				$y\mapsto q^{-4n_j}y$};
			
			\draw[passage] (Q)
			.. controls (3.28,1.55) and (4.72,1.55) .. (R);
			\node[align=center,text=red!60!black] at (4,2.38)
			{$T$ iterates\\[2pt]
				$|z_{\alpha_{j+1}}\left(\xi_{S_{j+1}}\right)|\le q^6|y_j|$};
			
			\draw[stay] (R)
			.. controls (6.94,.39) and (7.60,.64) .. (S);
			\node[align=center,text=blue!58!black] at (6.35,1.38)
			{$n_{j+1}$ iterates\\[2pt]
				$z\mapsto q^{2n_{j+1}}z$};
			
			\draw[guide] (Q)--(2.32,-.34);
			\draw[guide] (R)--(5.68,-.34);
			\foreach \pt in {P,Q,R,S}
			\node[dot] at (\pt) {};
			
			\node[time,above right] at (P) {$\xi_{S_j}$};
			\node[time] at (2.32,-.53) {$\xi_{S_j+n_j}$};
			\node[time] at (5.68,-.53) {$\xi_{S_{j+1}}$};
			\node[time,above left] at (S) {$\xi_{S_{j+1}+n_{j+1}}$};
			
		\end{tikzpicture}
		\caption{The exit coordinate $|y_j|$ at $\alpha_j$ controls the
			entrance coordinate $|z_{\alpha_{j+1}}\left(\xi_{S_{j+1}}\right)|$
			at $\alpha_{j+1}$.}
		\label{fig:successive-saddle-visits}
	\end{figure}
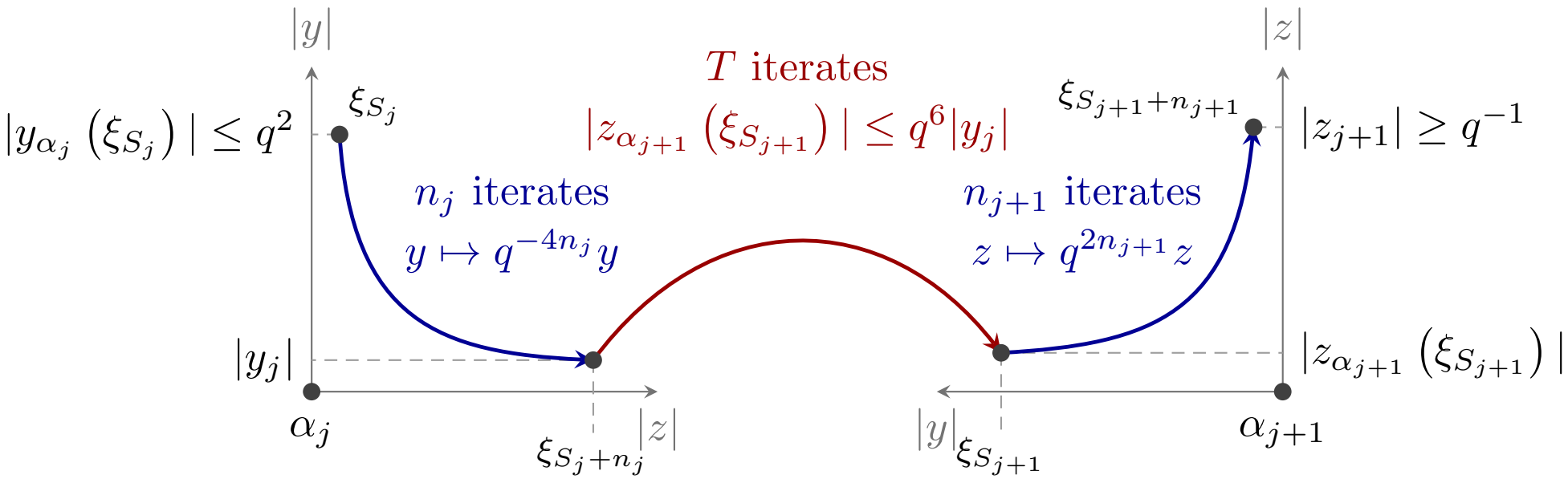
	We first deduce the lemma assuming Claim~\ref{clm:summable-exceptional-sets} and then
	give the proof of the claim.
	Since $\mathcal{R}$ preserves the $y$-coordinate, Proposition~\ref{prop:sphere-map}\ref{cbtv} gives (refer to \eqref{eq:saddle-visit-times} and Figure \ref{fig:successive-saddle-visits} for the notations)
	$$
	q^{-1}\le \left|z_{j+1}\right|
	=q^{2n_{j+1}}\left|z_{\alpha_{j+1}}\left(\xi_{S_{j+1}}\right)\right|
	\le q^{2n_{j+1}+6}\left|y_j\right|
	\le q^{2n_{j+1}+8-4n_j}.
	$$
	Thus $n_{j+1}\ge 2n_j-4$. Hence $n_j\ge S_j/2$ and $S_{j-1}\le 3n_{j-1}/2$
	for all sufficiently large $j$.
	Since $\alpha_{j+1}\in\left\{\pm e_2\right\}$ implies
	$\alpha_j\in\left\{\pm e_1\right\}$, the definition of $F_N$ gives
	$$
	\alpha_{j+1}\in\left\{\pm e_2\right\},\quad p_{S_{j+1}}\notin \Omega
	\quad\Longrightarrow\quad x\in F_{S_j}.
	$$
	As $\sum_{N\ge2}\Leb\left(F_N\right)<\infty$,
	the Borel--Cantelli lemma implies that Lebesgue almost every $x$
	belongs to only finitely many $F_N$.
	Since $S_j\to\infty$, for each such $x$,
	$$
	p_{S_j}\in \Omega
	\qquad\text{for all sufficiently large }j
	\text{ with }\alpha_j\in\left\{\pm e_2\right\}.
	$$
	
It remains to prove Claim~\ref{clm:summable-exceptional-sets}.
	
	The claim is natural because the long stay near $\pm e_1$ gives the torus
	coordinate at least $\lfloor N/2\rfloor$ iterates of $\mathcal{Q}$ to enter $\Omega$.
	Since $\mathcal{Q}(\Omega)\subset \Omega$, a point that still lies outside $\Omega$ at the next
	entrance near $\pm e_2$ must have had $p_N\in B_N$. We first establish
	bounded distortion for the Jacobian of $f^{-N}$ along $e_u$. Fubini's
	theorem then reduces the estimate of $\Leb(F_N)$ to a uniform bound on
	$|B_N\cap I|$ over unit segments $I$ parallel to $e_u$.
	Lemma~\ref{lem:torus-map}\ref{Qtail-l} gives $|B_N\cap I|=O(N^{-2})$, hence
	$\Leb(F_N)=O(N^{-2})$.
	
	\begin{proof}[Proof of Claim \ref{clm:summable-exceptional-sets}]
		For the following arguments, it is helpful to refer to Figure~\ref{fig:exceptional-orbit-segments} for the notation concerning the orbit segments.
		
		\begin{figure}[htbp]
			\centering
			\definecolor{orbitA}{HTML}{2869A2}
			\definecolor{orbitT}{HTML}{BF5937}
			\definecolor{orbitQ}{HTML}{147B72}
			\definecolor{ink}{HTML}{263C4B}
			
			\begin{tikzpicture}[
				font=\small,
				line cap=round,
				line join=round,
				every node/.style={text=ink,inner sep=2pt},
				guide/.style={draw=black!38,thin},
				atarrow/.style={
					postaction={decorate},
					decoration={
						markings,
						mark=at position #1 with {
							\arrow{Stealth[length=2.4mm,width=1.8mm]}
						}
					}
				},
				arcpart/.style={line width=1.05pt},
				note/.style={align=center,font=\small}
				]
				
				\coordinate (E0) at (5,8);
				\coordinate (E1) at (0,0);
				\coordinate (E2) at (10,0);
				
				\draw[black!34,line width=.7pt]
				(E0)--(E1)--(E2)--cycle;
				
				\foreach \i in {0,1,2}
				\fill[ink] (E\i) circle (2pt);
				
				\node[above=2pt] at (E0) {$\pm e_0$};
				\node[below left] at (E1) {$\pm e_1$};
				\node[below right] at (E2) {$\pm e_2$};
				
				\coordinate (a) at (6.52,4.79);
				\coordinate (b) at (3.48,4.79);
				\coordinate (c) at (1.53,1.67);
				\coordinate (d) at (2.55,.42);
				\coordinate (e) at (7.45,.42);
				
				\draw[guide] (a)--++(.9,0)
				node[right] {$S_{j-1}$};
				
				\draw[guide] (b)--++(-.9,0)
				node[left] {$N-T=S_{j-1}+n_{j-1}$};
				
				\draw[guide] (c)--++(-.9,0)
				node[left] {$N=S_j$};
				
				\draw[guide] (d)--++(0,-.78)
				node[below] {$N+n_j$};
				
				\draw[guide] (e)--++(0,-.78)
				node[below] {$S_{j+1}=N+n_j+T$};
				
				\draw[black!45,densely dashed,atarrow=.58]
				(8,2.42)--(a);
				
				\node[rotate=-58,text=black!60]
				at (8.58,3.17) {$0\le k<S_{j-1}$};
				
				\draw[arcpart,orbitA,atarrow=.66]
				(a)
				.. controls (5.74,6.04) and (5.38,6.91)
				.. (5,6.91)
				.. controls (4.62,6.91) and (4.26,6.04)
				.. (b);
				
				\node[note,text=orbitA] at (5,5.5)
				{$n_{j-1}$\\[8pt]
					$\mathcal{L}_{\xi_k}=A$\\[3pt]
					$\mathcal{P}=\mathcal{R}=\mathrm{id}$};
				
				\draw[arcpart,orbitT,atarrow=.57]
				(b)--(c);
				
				\node[rotate=58,text=orbitT]
				at (1.44,3.46) {$\mathcal{P}=\mathcal{R}=\mathrm{id}$};
				
				\node[text=orbitT]
				at (2.91,3.10) {$T$};
				
				\draw[arcpart,orbitQ,atarrow=.37]
				(c)
				.. controls (.81,.52) and (.98,.42)
				.. (d);
				
				\node[text=orbitQ]
				at (1.88,.86) {$n_j$};
				
				\draw[arcpart,orbitQ,atarrow=.60]
				(d)--(e);
				
				\node[text=orbitQ]
				at (5,.79) {$T$};
				
				\node[text=orbitQ] at (5,1.38)
				{$\mathcal{P}=\mathcal{R}=\mathrm{id},\qquad \mathcal{L}_{\xi_k}=\mathcal{Q}$};
				
				\foreach \p in {a,b,c,d,e}
				\fill[ink] (\p) circle (1.55pt);
				
				\node[
				align=center,
				draw=black!17,
				rounded corners=3pt,
				inner sep=6pt
				] at (5,3.16)
				{$x\in F_N$\\[3pt]
					$S_{j-1}\le \frac32 n_{j-1}$\\[3pt]
					$n_j\ge \frac N2$};
				
				\node[above right,xshift=9pt,yshift=2pt]
				at (c) {$p_N\in B_N$};
				
				\node[above=3pt]
				at (e) {$p_{S_{j+1}}\notin \Omega$};
				
			\end{tikzpicture}
			
			\caption{Orbit segments.}
			\label{fig:exceptional-orbit-segments}
		\end{figure}
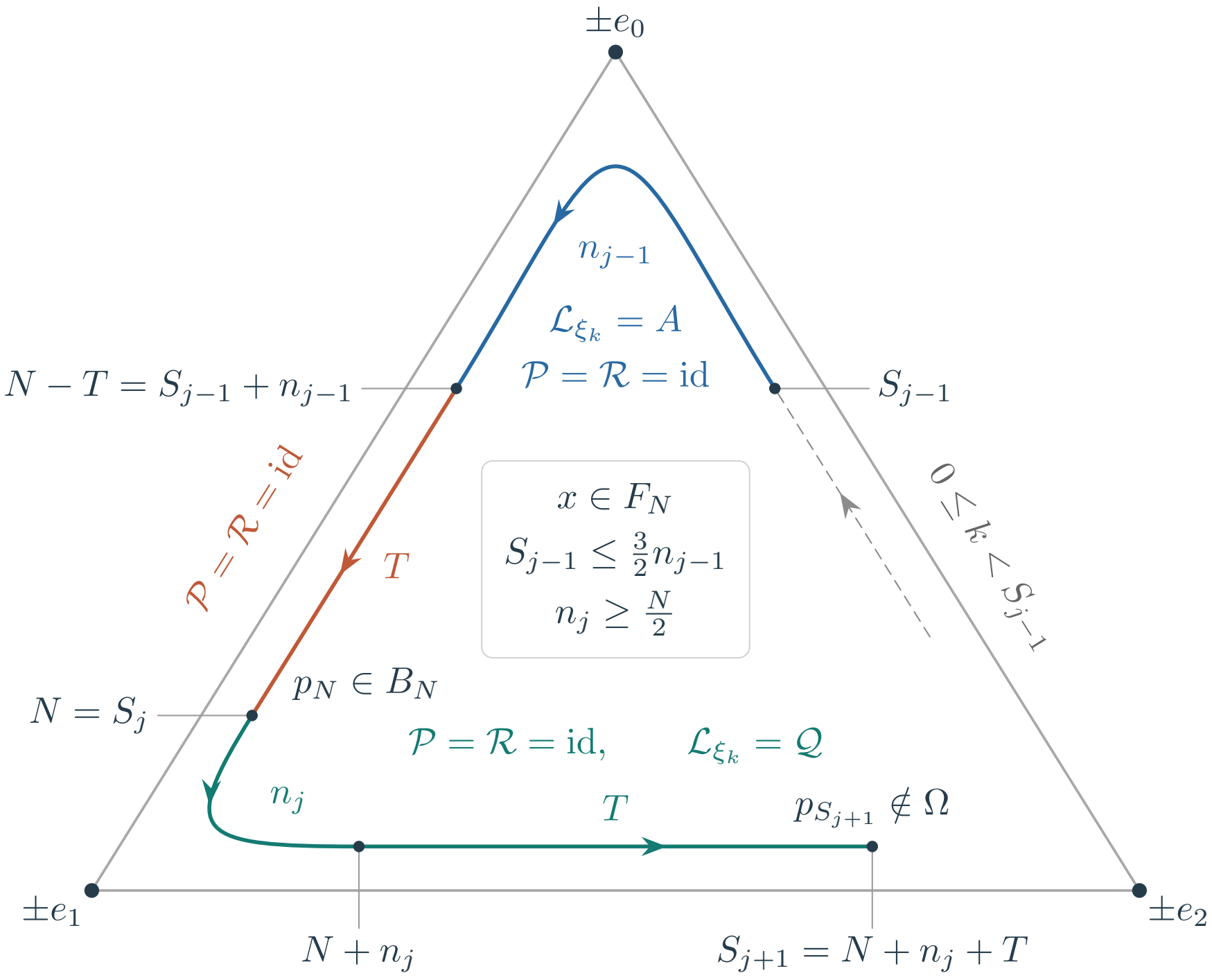
		
		For $x\in F_N$, choose some $j\geq 2$ as in its definition. Recall the notation $f^n\left(x\right)=\left(p_n,\xi_n\right)$. For $N=S_j\le k<S_{j+1}$,
		$\mathcal{P}$ and $\mathcal{R}$ are the identity at $f^k\left(x\right)$ by the definitions, and $\mathcal{L}_{\xi_k}=\mathcal{Q}$ by Proposition~\ref{prop:sphere-map}\ref{theta} and Lemma~\ref{lem:coupling-map}. Hence
		$$\mathcal{Q}^{n_j+T}\left(p_N\right)=p_{S_{j+1}}\notin \Omega.$$
		Since $\mathcal{Q}\left(\Omega\right)\subset \Omega$ and $\left\lfloor N/2\right\rfloor\le n_j+T$, it follows that
		$$p_N\in \mathcal{Q}^{-(n_j+T)}(\Omega^c)
		\subset \mathcal{Q}^{-\lfloor N/2\rfloor}(\Omega^c)=B_N.$$
		Consequently,
		$$
		f^N(F_N)\subset B_N\times S^2.
		$$
		
		Write $$J_n\left(w\right)=\left|\det\left(Df_w^{-n}\right)\right|.$$ Our next goal is to show the bounded distortion estimate of $J_N$ along $e_u$
		\begin{equation}\label{eq:horizontal-jacobian-distortion}
			\frac{J_N\left(p,\xi\right)}{J_N\left(p+se_u,\xi\right)}
			\le e^{C'}
			\qquad
			\left((p,\xi)\in f^N(F_N),\quad 0\le s\le 1\right).
		\end{equation}
\smallskip\noindent\textbf{Proof of Claim \ref{clm:summable-exceptional-sets} assuming (\ref{eq:horizontal-jacobian-distortion}):}

		By the change of variables under $f^{-N}$
		and the inclusion $f^N\left(F_N\right)\subset B_N\times S^2$, we then have
		$$
		\begin{aligned}
			\Leb\left(F_N\right)
			&=\int_{f^N\left(F_N\right)} J_N\left(p,\xi\right)\,d\Leb\left(p,\xi\right)\\
			&\le e^{C'}\int_{f^N\left(F_N\right)} J_N\left(p+se_u,\xi\right)\,d\Leb\left(p,\xi\right)\\
			&\le e^{C'}\int_M \mathbf 1_{B_N}\left(p\right)\,J_N\left(p+se_u,\xi\right)
			\,d\Leb\left(p,\xi\right)\\
			&=e^{C'}\int_M \mathbf 1_{B_N}\left(p-se_u\right)\,J_N\left(p,\xi\right)
			\,d\Leb\left(p,\xi\right),
		\end{aligned}
		$$
		where the last equality follows from translation invariance of Lebesgue measure on $\mathbb T^2$.
		Integrating over $s\in\left[0,1\right]$, we obtain
		$$
		\begin{aligned}
			\Leb\left(F_N\right)
			&\le e^{C'}\int_0^1
			\left(\int_M \mathbf 1_{B_N}\left(p-se_u\right)\,J_N\left(p,\xi\right)
			\,d\Leb\left(p,\xi\right)\right)ds\\
			&=e^{C'}\int_M J_N\left(p,\xi\right)
			\left(\int_0^1\mathbf 1_{B_N}\left(p-se_u\right)\,ds\right)
			d\Leb\left(p,\xi\right),
		\end{aligned}
		$$
		where the last equality follows from Fubini's theorem.
		Since $\left\|e_u\right\|=1$ and $B_N=\mathcal{Q}^{-\left\lfloor N/2\right\rfloor}\left(\Omega^c\right)$,
		Lemma~\ref{lem:torus-map}\ref{Qtail-l} gives, for every $p\in\mathbb T^2$,
		$$
		\int_0^1\mathbf 1_{B_N}\left(p-se_u\right)\,ds
		=\left|\left\{p-se_u:0\le s\le1\right\}\cap \mathcal{Q}^{-\left\lfloor N/2\right\rfloor}\left(\Omega^c\right)\right|
		\le \frac{C}{\left\lfloor N/2\right\rfloor^2}.
		$$
		Therefore,
		$$
		\Leb\left(F_N\right)
		\le \frac{Ce^{C'}}{\left\lfloor N/2\right\rfloor^2}\int_M J_N\,d\Leb
		=\frac{Ce^{C'}}{\left\lfloor N/2\right\rfloor^2}\Leb\left(M\right),
		$$
		which proves the claim.
		
\smallskip\noindent\textbf{Proof of (\ref{eq:horizontal-jacobian-distortion}):}
		
		Fix $x\in F_N$ and a corresponding $j$. Since $\alpha_j\in\left\{\pm e_1\right\}$,
		the preceding vertex satisfies $\alpha_{j-1}\in\left\{\pm e_0\right\}$.
		Then $N=S_{j-1}+n_{j-1}+T$.
		For $S_{j-1}\le k<N$, both $\mathcal{P}$ and $\mathcal{R}$ are the identity on
		$\mathbb T^2\times\{\xi_k\}$. Hence, by~\eqref{eq:diffeomorphism} and the definition
		of $\mathcal{L}$, for any $p\in\T^2$,
		$$
		\begin{aligned}
			f(p,\xi_k)
			&=\left(\id_{\T^2}\times g\right)\circ \mathcal{L}(p,\xi_k)\\
			&=\left(\id_{\T^2}\times g\right)\left(\mathcal{L}_{\xi_k}(p),\xi_k\right)\\
			&=\left(\mathcal{L}_{\xi_k}(p),g(\xi_k)\right).
		\end{aligned}
		$$
		Since $\alpha_{j-1}\in\left\{\pm e_0\right\}$, Proposition~\ref{prop:sphere-map}\ref{theta} and Lemma~\ref{lem:coupling-map} give
		$\mathcal{L}_{\xi_k}=A$ for $S_{j-1}\le k<N-T=S_{j-1}+n_{j-1}$.
		For $N-T\le k<N$, since $\mathcal{L}(p,\xi)=\left(\mathcal{L}_\xi(p),\xi\right)$ and $D\mathcal{L}$
		multiplies the $e_v$-component of every tangent vector by
		$\lambda^{-1}$ by Lemma~\ref{lem:coupling-map}, we have, with respect to
		$\mathbb R e_u\oplus\mathbb R e_v\oplus T_{\xi_k}S^2$,
		$$
		D\mathcal{L}_{\left(p,\xi_k\right)}=
		\begin{pmatrix}
			a & * & *\\
			0 & \lambda^{-1} & 0\\
			0 & 0 & \mathrm{id}
		\end{pmatrix},
		\qquad a\ne0,
		$$
		where $a\ne0$ follows from the invertibility of $D\mathcal{L}$.
		Hence $Df_{\left(p,\xi_k\right)}\left(e_u\right)=a e_u$, and for every
		$p\in\mathbb T^2$,
		$$
		Df_{\left(p,\xi_N\right)}^{-T}\left(e_u\right)=c\left(p\right)e_u,
		\qquad
		\left|c\left(p\right)\right|
		\le \sup_{z\in M}\left\|Df_z^{-T}\right\|.
		$$
		
		Since $A^{-1}\left(e_u\right)=\lambda^{-1}e_u$, we have
		$$
		Df_{\left(p,\xi_N\right)}^{-\left(T+k\right)}\left(e_u\right)
		=c\left(p\right)\lambda^{-k}e_u
		\qquad\left(0\le k\le n_{j-1}\right).
		$$
		By $e_u\in E^{cu}$ and \eqref{eq:center-unstable-inverse-bound},
		$$
		\left\|Df_{\left(p,\xi_N\right)}^{-\left(T+n_{j-1}+r\right)}
		\left(e_u\right)\right\|
		\le C\left|c\left(p\right)\right|\lambda^{-n_{j-1}}3^r
		\qquad\left(0\le r\le S_{j-1}\right).
		$$
		Differentiating
		$\log\left(J_N\right)=\sum_{r=0}^{N-1}\log\left(J_1\right)\circ f^{-r}$
		gives
		$$
		\begin{aligned}
			\sup_{p\in\mathbb T^2}
			\left|\partial_{e_u}\log J_N\left(p,\xi_N\right)\right|
			&= \sup_{p\in\mathbb T^2}
			\left|\partial_{e_u}
			\left(\sum_{r=0}^{N-1}(\log J_1)\circ f^{-r}\right)
			\left(p,\xi_N\right)\right|\\
			&= \sup_{p\in\mathbb T^2}
			\left|\sum_{r=0}^{N-1}
			D(\log J_1)_{f^{-r}\left(p,\xi_N\right)}
			\left(Df_{\left(p,\xi_N\right)}^{-r}(e_u)\right)\right|\\
			&\le \sup_{p\in\mathbb T^2}
			\sum_{r=0}^{N-1}
			\left|D(\log J_1)_{f^{-r}\left(p,\xi_N\right)}
			\left(Df_{\left(p,\xi_N\right)}^{-r}(e_u)\right)\right|\\
			&\le \left\|D(\log J_1)\right\|_\infty
			\sup_{p\in\mathbb T^2}
			\sum_{r=0}^{N-1}\left\|Df_{\left(p,\xi_N\right)}^{-r}(e_u)\right\|\\
			&= \left\|D(\log J_1)\right\|_\infty
			\sup_{p\in\mathbb T^2}
			\left(\sum_{r=0}^{T-1}
			+\sum_{r=T}^{T+n_{j-1}-1}
			+\sum_{r=T+n_{j-1}}^{N-1}\right)
			\left\|Df_{\left(p,\xi_N\right)}^{-r}(e_u)\right\|\\
			&\le C\left(
			\sum_{r=0}^{T-1}\left\|Df^{-r}\right\|_\infty
			+\sup_{p\in\mathbb T^2}|c(p)|
			\left(\sum_{k=0}^{n_{j-1}-1}\lambda^{-k}
			+\lambda^{-n_{j-1}}\sum_{r=0}^{S_{j-1}-1}3^r\right)
			\right)\\
			&\le C\left(1+\sum_{k=0}^{n_{j-1}}\lambda^{-k}
			+\lambda^{-n_{j-1}}\sum_{r=0}^{S_{j-1}}3^r\right)
			\le C',
		\end{aligned}
		$$
		since $S_{j-1}\le 3n_{j-1}/2$ and
		$\lambda^{-n_{j-1}}3^{S_{j-1}}\le\left(3^{3/2}/\lambda\right)^{n_{j-1}}\le1$.
		Fix $s\in\left[0,1\right]$. For $\left(p,\xi\right)\in f^N\left(F_N\right)$, the preceding derivative bound gives
		$$
		\left|\log\left(J_N\left(p,\xi\right)\right)-\log\left(J_N\left(p+se_u,\xi\right)\right)\right|
		\le \int_0^s
		\left|\partial_{e_u}\log\left(J_N\left(p+te_u,\xi\right)\right)\right|\,dt
		\le C'.
		$$ This proves (\ref{eq:horizontal-jacobian-distortion}).					
	\end{proof}
	The proof of Lemma \ref{lem:eventual-torus-entry} is then complete.
\end{proof}

For $a>0$, write $I_a=\left[q^{-a},q^a\right]$. Recall from (\ref{eq:saddle-visit-times}) that
$$
\left|y_{\alpha_j}\left(\xi_{S_j}\right)\right|
=q^{4n_j}\left|y_j\right|.
$$

\medskip
We next bound the entrance and exit coordinates and show that the residence times $n_j$ eventually double.

The choice of the exponent $-\delta$ in~\eqref{transition} is motivated by the fact that
$$
t\in I_{2\delta}\quad\Longrightarrow\quad t^{-\delta}\in I_{2\delta^2}
\subset\operatorname{int}(I_\delta).
$$
This contraction serves two purposes.
\begin{itemize}
	\item Once $\mathcal{R}$ interchanges the $u$- and $z$-directions at a sufficiently late visit to $\pm e_2$, it continues to do so at every subsequent visit to $\pm e_2$.
	\item Even if $\mathcal{R}$ has not yet interchanged these directions, this contraction eventually brings the orbit into the region where $\mathcal{R}$ interchanges them.
\end{itemize}
\medskip

\begin{lemma}\label{lem:saddle-residence-times}
	For Lebesgue almost every $x\in M$ and all sufficiently large $j$,
	we have
	$$
	n_{j+1}=2n_j.
	$$
	Moreover, the $y$-coordinate at time $S_j$ and the $z$-coordinate
	at time $S_j+n_j$ satisfy
	$$
	\begin{aligned}
		\left|y_{\alpha_j}\left(\xi_{S_j}\right)\right|
		&\in I_{2\delta^2},\\
		\left|z_j\right|
		=\left|z_{\alpha_j}\left(\xi_{S_j+n_j}\right)\right|
		&\in I_{2\delta^2}.
	\end{aligned}
	$$
\end{lemma}

\begin{proof}
	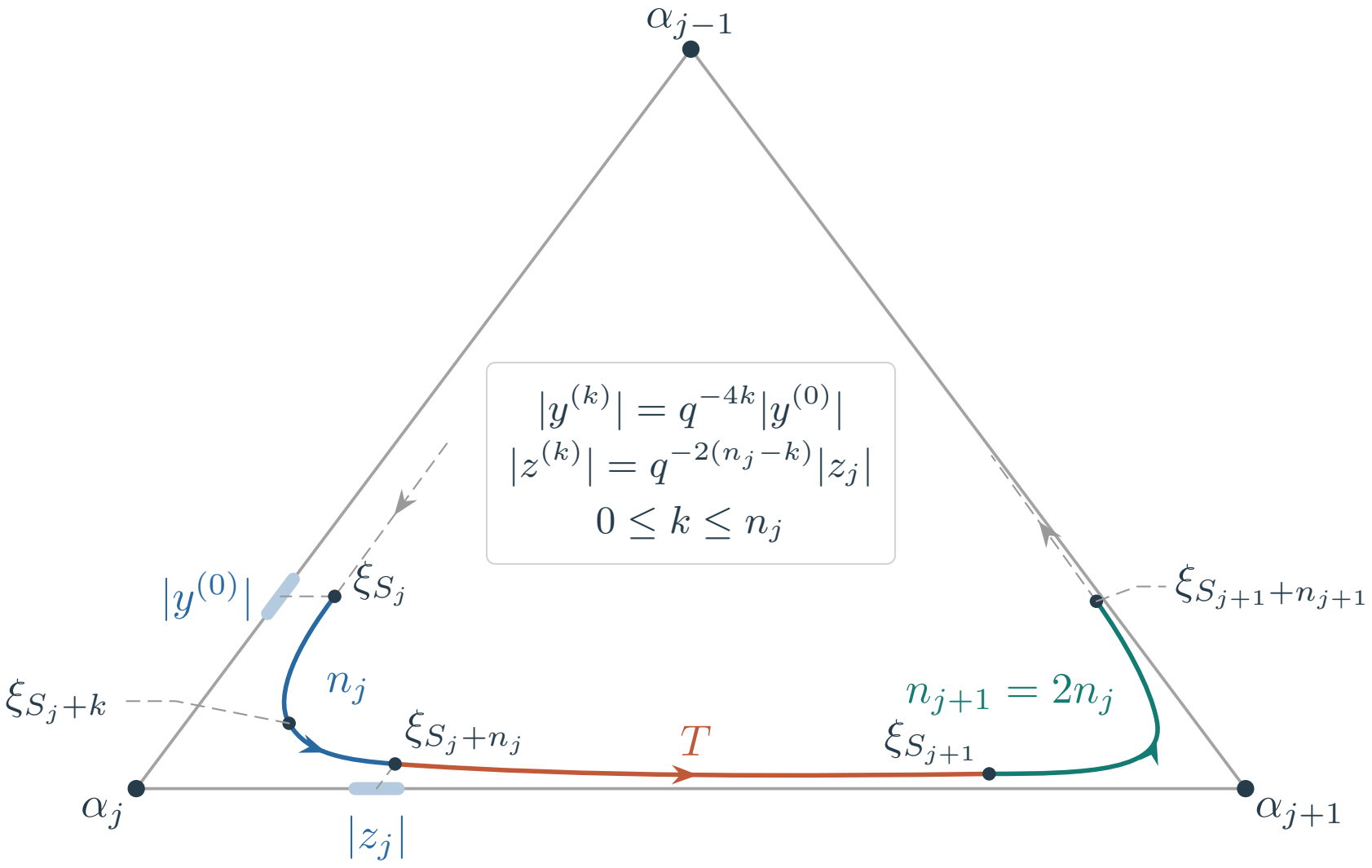
\begin{figure}[htbp]
		\centering
		\definecolor{saddleBlue}{HTML}{2869A2}
		\definecolor{saddleGreen}{HTML}{147B72}
		\definecolor{saddleRed}{HTML}{BF5937}
		\definecolor{saddleInk}{HTML}{263C4B}
		
		\begin{tikzpicture}[
			font=\small,
			line cap=round,
			line join=round,
			every node/.style={text=saddleInk,inner sep=2pt},
			boundary/.style={draw=black!36,line width=.7pt},
			guide/.style={draw=black!40,thin,densely dashed},
			orbit/.style={line width=1.05pt},
			markarrow/.style={
				postaction={decorate},
				decoration={
					markings,
					mark=at position #1 with {
						\arrow{Stealth[length=2.1mm,width=1.55mm]}
					}
				}
			}
			]
			
			\coordinate (A) at (0,0);
			\coordinate (B) at (9,0);
			\coordinate (C) at (4.5,6);
			
			\coordinate (P) at (1.61,1.56);
			\coordinate (K) at (1.24,.53);
			\coordinate (Q) at (2.10,.20);
			
			\coordinate (R) at (6.92,.12);
			\coordinate (S) at (7.79,1.52);
			
			\draw[boundary] (A)--(B)--(C)--cycle;
			\foreach \v in {A,B,C}
			\fill[saddleInk] (\v) circle (2pt);
			
			\node[below left]  at (A) {$\alpha_j$};
			\node[below right] at (B) {$\alpha_{j+1}$};
			\node[above]       at (C) {$\alpha_{j-1}$};
			
			\draw[saddleBlue!35,line width=3pt]
			(1.065,1.42)--(1.275,1.70);
			\draw[saddleBlue!35,line width=3pt]
			(1.775,0)--(2.125,0);
			
			\draw[guide] (P)--(1.17,1.56);
			\draw[guide] (Q)--(1.95,0);
			\node[left=4pt,text=saddleBlue] at (1.17,1.56)
			{$|y^{(0)}|$};
			\node[below=4pt,text=saddleBlue] at (1.95,0)
			{$|z_j|$};
			
			\draw[guide,markarrow=.47] (2.52,2.80)--(P);
			\draw[guide,markarrow=.55] (S)--(6.94,2.70);
			
			\draw[orbit,saddleBlue,markarrow=.73]
			(P) .. controls (1.31,1.17) and (1.11,.76) .. (K)
			.. controls (1.39,.27) and (1.72,.23) .. (Q);
			\node[text=saddleBlue] at (1.72,.81) {$n_j$};
			
			\draw[orbit,saddleRed,markarrow=.51]
			(Q) .. controls (3.65,.09) and (5.45,.10) .. (R);
			\node[text=saddleRed] at (4.54,.39) {$T$};
			
			\draw[orbit,saddleGreen,markarrow=.54]
			(R) .. controls (7.72,.12) and (8.36,.14) .. (8.28,.55)
			.. controls (8.23,.82) and (8.02,1.20) .. (S);
			\node[text=saddleGreen] at (7.10,.76) {$n_{j+1}=2n_j$};
			
			\foreach \v in {P,K,Q,R,S}
			\fill[saddleInk] (\v) circle (1.55pt);
			
			\node[right=2pt,yshift=3pt] at (P) {$\xi_{S_j}$};
			\node[above right] at (Q) {$\xi_{S_j+n_j}$};
			\node[above left] at (R) {$\xi_{S_{j+1}}$};
			\draw[guide] (S)--(8.12,1.64)--(8.35,1.64)
			node[right] {$\xi_{S_{j+1}+n_{j+1}}$};
			\draw[guide] (K)--(.32,.71)--(-.14,.71)
			node[left] {$\xi_{S_j+k}$};
			
			\node[
			font=\footnotesize,
			align=center,
			draw=black!17,
			rounded corners=2pt,
			inner sep=5pt
			] at (4.50,2.64)
			{$|y^{(k)}|=q^{-4k}|y^{(0)}|$\\[2pt]
				$|z^{(k)}|=q^{-2(n_j-k)}|z_j|$\\[2pt]
				$0\le k\le n_j$};
			
		\end{tikzpicture}
		
		\caption{Two successive saddle visits in Lemma~\ref{lem:saddle-residence-times}.
			The light blue intervals represent
			$I_{2\delta^2}=[q^{-2\delta^2},q^{2\delta^2}]$
			on the local $|y|$- and $|z|$-axes at $\alpha_j$.
			They contain
			$|y^{(0)}|=|y_{\alpha_j}\left(\xi_{S_j}\right)|$ and
			$|z_j|=|z_{\alpha_j}\left(\xi_{S_j+n_j}\right)|$, respectively.}
		\label{fig:saddle-coordinate-bounds}
	\end{figure}
	It is sufficient to prove the following result.
	\begin{Claim}\label{clm:eventual-coordinate-bounds}
		For Lebesgue almost every $x\in M$ and all sufficiently large $j$,
		there exists $k\in\mathbb Z$ such that
		\begin{equation}\label{eq:rescaled-exit-coordinate-bounds}
			q^{2k}\left|y_j\right|\in I_{2\delta}
			\qquad\text{and}\qquad
			\left|z_j\right|\in I_{2\delta}.
		\end{equation}
	\end{Claim}
	
	We first show how \eqref{eq:rescaled-exit-coordinate-bounds} at a single sufficiently
	large index $j$ determines the coordinates at the next visit.
	Suppose that \eqref{eq:rescaled-exit-coordinate-bounds} holds at $j$ with integer $k$.
	Let $\widehat z_j$ denote the $z$-coordinate of
	$\mathcal{R}\left(f^{S_j+n_j}(x)\right)$ in the chart at $\alpha_j$.
	Since $\mathcal{R}$ maps its support onto itself and its support lies in
	$\{|z|\in I_{2\delta}\}$, we have $|\widehat z_j|\in I_{2\delta}$.
	Moreover, $\mathcal{R}$ preserves the $y$-coordinate. Hence Proposition~\ref{prop:sphere-map}\ref{cbtv}
	gives
	$$
	z_{\alpha_{j+1}}\left(\xi_{S_{j+1}}\right)=y_j,
	\qquad
	\left|y_{\alpha_{j+1}}\left(\xi_{S_{j+1}}\right)\right|
	=|\widehat z_j|^{-\delta}\in I_{2\delta^2}.
	$$
	By Lemma~\ref{lem:recurrent-tori} and the definition of $D_{\alpha_j}$, we have
	$$
	0<|y_j|<\rho<q^{-1}<q^{2k}|y_j|<q,
	$$
	where the last two inequalities follow from~\eqref{eq:rescaled-exit-coordinate-bounds}.
	Thus $k\ge1$ and
	$$
	q^{2(k-1)}|y_j|<q^{-1}<q^{2k}|y_j|.
	$$
	It follows from \eqref{eq:saddle-visit-times} that
	\begin{equation}\label{eq:next-saddle-coordinates}
		\begin{aligned}
			n_{j+1}&=k,\\
			|z_{j+1}|&=q^{2k}|y_j|\in I_{2\delta},\\
			q^{4n_{j+1}}|y_{j+1}|
			&=\left|y_{\alpha_{j+1}}\left(\xi_{S_{j+1}}\right)\right|
			=|\widehat z_j|^{-\delta}\in I_{2\delta^2}.
		\end{aligned}
	\end{equation}
	In particular, since $I_{2\delta^2}\subset I_{2\delta}$,
	\eqref{eq:rescaled-exit-coordinate-bounds} holds at $j+1$ with integer $2n_{j+1}$.
	
	\smallskip\noindent
	\textbf{Proof of Lemma~\ref{lem:saddle-residence-times} assuming
		Claim~\ref{clm:eventual-coordinate-bounds}.}
	By the claim, we may fix a sufficiently large $j$ at which
	\eqref{eq:rescaled-exit-coordinate-bounds} holds.
	Applying \eqref{eq:next-saddle-coordinates} first at $j$ and then
	successively at each $s\ge j+1$ with $k=2n_s$, we obtain
	$$
	n_{s+1}=2n_s,\qquad
	|z_{s+1}|=q^{4n_s}|y_s|
	=\left|y_{\alpha_s}\left(\xi_{S_s}\right)\right|
	\in I_{2\delta^2}
	\qquad(s\ge j+1).
	$$
	Thus both coordinate bounds and the identity $n_{s+1}=2n_s$
	hold for all sufficiently large $s$, proving the lemma.
	
	\smallskip\noindent
\begin{proof}[Proof of Claim~\ref{clm:eventual-coordinate-bounds}]

By Lemma~\ref{lem:eventual-torus-entry} and the fact that $n_j\to\infty$, choose $r$
so that for every $j\ge r$ with $\alpha_j\in\{\pm e_2\}$,
$$
p_{S_j}\in \Omega
\qquad\text{and}\qquad
q^{1-2(n_j-101)}<\frac14.
$$
We distinguish two cases according to whether there exists $j\ge r$
such that $\mathcal{R}\left(f^{S_j+n_j}(x)\right)\ne f^{S_j+n_j}(x)$.
	
	\smallskip\noindent
	\textbf{\small Case 1.}
	$\mathcal{R}\left(f^{S_j+n_j}(x)\right)\ne f^{S_j+n_j}(x)$ for some $j\ge r$.
	
	Fix such a $j$. By Definition~\ref{def:interchange-map}, $\alpha_j\in\{\pm e_2\}$. Write $p_{S_j+n_j}=(u_j,v_j)$. The diagram in~\eqref{eq:inspection-implications} outlines the argument.
	
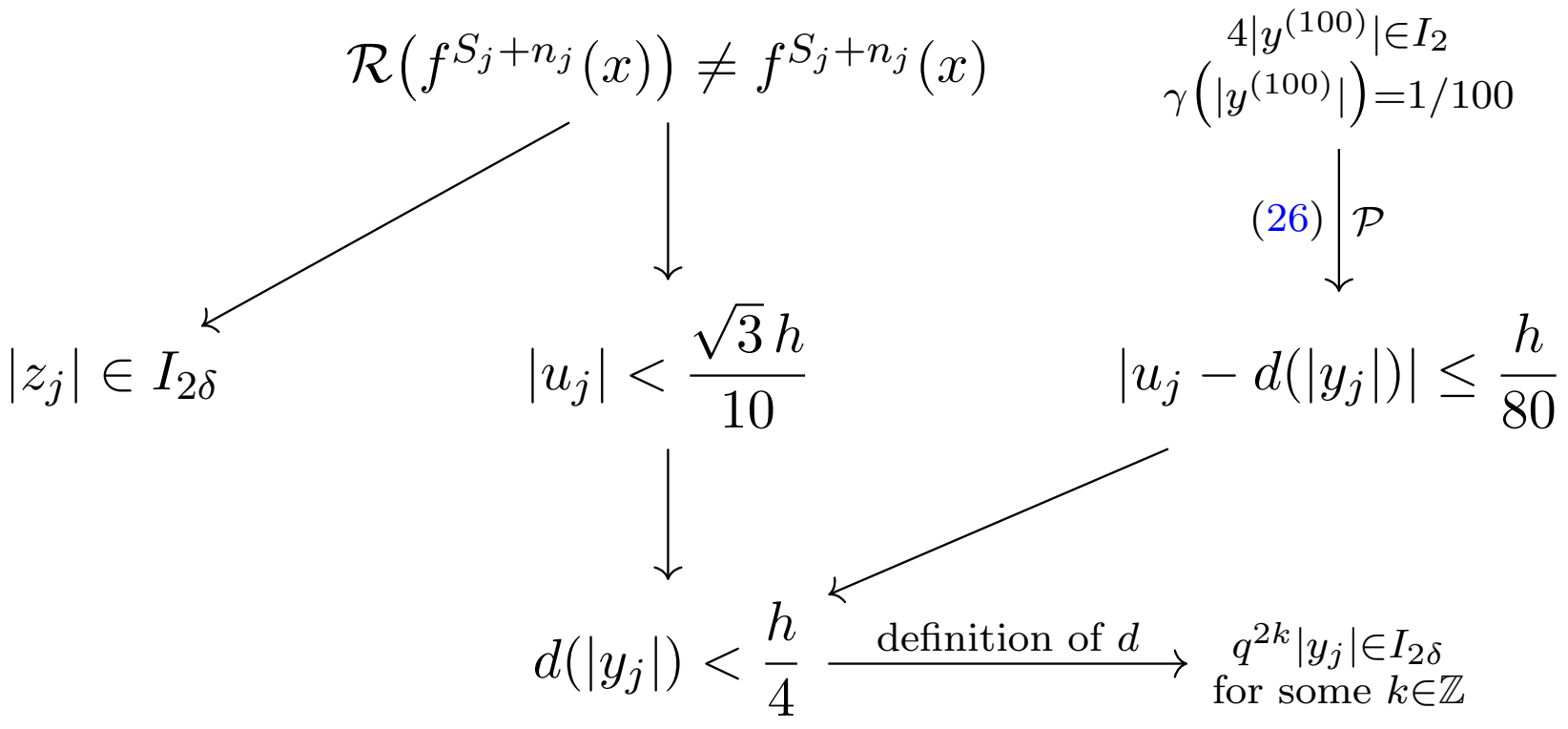
\begin{equation}\label{eq:inspection-implications}
		\begin{tikzcd}[column sep=1.4em, row sep=2.4em]
			& \mathcal{R}\bigl(f^{S_j+n_j}(x)\bigr)\ne f^{S_j+n_j}(x)
			\arrow[dl] \arrow[d]
			& \substack{
				4\lvert y^{(100)}\rvert\in I_2\\
				\gamma\bigl(\lvert y^{(100)}\rvert\bigr)=1/100
			}
			\arrow[d, "\mathcal{P}", "{\eqref{eq:inspection-contraction}}"']
			\\
			\lvert z_j\rvert\in I_{2\delta}
			& \lvert u_j\rvert<\dfrac{\sqrt{3}\,h}{10}
			\arrow[d]
			& \lvert u_j-d(\lvert y_j\rvert)\rvert\le\dfrac{h}{80}
			\arrow[dl]
			\\
			& d(\lvert y_j\rvert)<\dfrac{h}{4}
			\arrow[r, "{\text{definition of }d}"]
			& \substack{
				q^{2k}\lvert y_j\rvert\in I_{2\delta}\\
				\text{for some }k\in\mathbb Z
			}
		\end{tikzcd}
	\end{equation}
	
	We first determine the values of $k$ for which $\mathcal{P}$ may act
	nontrivially at time $S_j+k$. Recall the definitions
	in~\eqref{eq:saddle-visit-times}. Write
	$$
	\left(y^{(k)},z^{(k)}\right)
	=\left(y_{\alpha_j},z_{\alpha_j}\right)\left(\xi_{S_j+k}\right).
	$$
	By Proposition~\ref{prop:sphere-map}\ref{locallinear}, for $0\le k<n_j$,
	$$
	\left(y^{(k+1)},z^{(k+1)}\right)
	=\left(q^{-4}y^{(k)},q^2z^{(k)}\right).
	$$
	Since $4=q^{400}$ and
	$\left(y^{(n_j)},z^{(n_j)}\right)=\left(y_j,z_j\right)$,
	iteration gives, for $0\le k\le n_j$,
	$$
	\begin{aligned}
		4\left|y^{(k)}\right|
		&=4q^{-4k}\left|y^{(0)}\right|
		=q^{400-4k}\left|y^{(0)}\right|,\\
		\left|z^{(k)}\right|
		&=q^{-2(n_j-k)}\left|z^{(n_j)}\right|
		=q^{-2(n_j-k)}\left|z_j\right|.
	\end{aligned}
	$$
	Moreover, $y^{(k)}=q^{4(n_j-k)}y_j$ and $d(q^2t)=d(t)$ by the
	definition of $d$ preceding Definition~\ref{def:inspection-map}. Thus
	$$
	d\left(\left|y^{(k)}\right|\right)
	=d\left(\left(q^2\right)^{2(n_j-k)}\left|y_j\right|\right)
	=d\left(\left|y_j\right|\right).
	$$
	
	By Definition~\ref{def:inspection-map}, $\mathcal{P}$ fixes $f^{S_j+k}(x)$ unless
	$$
	4\left|y^{(k)}\right|
	=q^{400-4k}\left|y^{(0)}\right|\in I_3.
	$$
	By Proposition~\ref{prop:sphere-map}\ref{cbtv}, the $y$-coordinate at time $S_j$ satisfies
	$$
	q^{-2}\le \left|y^{(0)}\right|
	=\left|y_{\alpha_j}\left(\xi_{S_j}\right)\right|\le q^2.
	$$
	Thus $\left|y^{(0)}\right|\in I_2$, and
	$q^{400-4k}\left|y^{(0)}\right|\in I_3$ implies
	$\left|400-4k\right|\le5$, hence $k\in\{99,100,101\}$.
	During this visit, $\mathcal{P}$ can act nontrivially only at times $S_j+k$
	with $k\in\{99,100,101\}$, and the values of $k$ at which it does so
	may vary from orbit to orbit. For these three indices,
	$$
	\left|z^{(k)}\right|
	=q^{-2(n_j-k)}\left|z_j\right|
	<q^{1-2(n_j-101)}<\frac14
	$$
	by the choice of $r$.
	
	For $(u,v)\in \Omega$, the $u$-coordinate of $\mathcal{P}$ at these indices is given by
	$$
	u\longmapsto d\left(\left|y_j\right|\right)
	+\gamma\left(\left|y^{(k)}\right|\right)
	\left(u-d\left(\left|y_j\right|\right)\right).
	$$
	At these three indices, the affine formula maps $[-h,h]$ into itself
	and $\mathcal{P}$ fixes $v$, so $\mathcal{P}$ keeps the torus coordinate in $\Omega$.
	At all other indices $0\le k<n_j$, $\mathcal{P}$ is the identity.
	Since each step applies $\mathcal{Q}$ after $\mathcal{P}$ (by Proposition~\ref{prop:sphere-map}\ref{theta} and Lemma~\ref{lem:coupling-map}) and $\mathcal{Q}(\Omega)\subset \Omega$,
	induction from $p_{S_j}\in \Omega$ gives $p_{S_j+k}\in \Omega$
	for $0\le k\le n_j$.
	
	At $k=100$, we have
	$$
	4\left|y^{(100)}\right|=\left|y^{(0)}\right|\in I_2.
	$$
	Since $\gamma(t)=1/100$ whenever $4t\in I_2$, it follows that
	$\gamma\left(\left|y^{(100)}\right|\right)=1/100$.
	On $\Omega$, the $u$-coordinate of $\mathcal{Q}$ is given by $P$, which is
	$1$-Lipschitz and fixes $d\left(\left|y_j\right|\right)$.
	Since the initial $u$-coordinate lies in $[-h,h]$ and
	$d\left(\left|y_j\right|\right)\in[0,h/4]$, iterating the affine
	formula for $\mathcal{P}$ gives
	\begin{equation}\label{eq:inspection-contraction}
		\left|u_j-d\left(\left|y_j\right|\right)\right|
		\le \left(h+h/4\right)\prod_{k=0}^{n_j-1}
		\gamma\left(\left|y^{(k)}\right|\right)
		\le \left(h+h/4\right)
		\gamma\left(\left|y^{(100)}\right|\right)
		=\frac{h}{80}.
	\end{equation}
	
	By Definition~\ref{def:interchange-map}, $\mathcal{R}$ is the identity whenever
	$$
	(\beta u)^2+\left(|z|-1\right)^2
	\ge3\left(q^\delta-1\right)^2.
	$$
	Since $\mathcal{R}\left(f^{S_j+n_j}(x)\right)\ne f^{S_j+n_j}(x)$, we have
	$$
	\left(\beta u_j\right)^2+\left(\left|z_j\right|-1\right)^2
	<3\left(q^\delta-1\right)^2.
	$$
	Using $\beta=10(q^\delta-1)/h$, we obtain
	$$
	\left|u_j\right|
	<\frac{\sqrt{3}\left(q^\delta-1\right)}{\beta}
	=\frac{\sqrt{3}\,h}{10},
	\qquad
	\left|\left|z_j\right|-1\right|<\sqrt{3}\left(q^\delta-1\right).
	$$
	For $q^\delta=2^{1/2000}$, we have
	$$
	\sqrt{3}\left(q^\delta-1\right)
	<\left(q^{-\delta}+q^{-2\delta}\right)\left(q^\delta-1\right)
	=1-q^{-2\delta}<q^{2\delta}-1.
	$$
	Consequently, $\left|z_j\right|\in I_{2\delta}$.
	Moreover, \eqref{eq:inspection-contraction} gives
	$$
	d\left(\left|y_j\right|\right)
	\le \left|u_j\right|
	+\left|u_j-d\left(\left|y_j\right|\right)\right|
	<\frac{\sqrt{3}\,h}{10}+\frac{h}{80}<\frac{h}{4}.
	$$
	
	Since the intervals $q^{-2k}[q^{-1},q)$, $k\in\mathbb Z$, partition
	$(0,\infty)$, choose $k$ such that
	$q^{2k}\left|y_j\right|\in[q^{-1},q)$.
	Then
	$$
	d\left(q^{2k}\left|y_j\right|\right)
	=d\left(\left|y_j\right|\right)<\frac{h}{4}.
	$$
	Since $d=h/4$ on $[q^{-1},q)\setminus I_{2\delta}$, it follows that
	$q^{2k}\left|y_j\right|\in I_{2\delta}$.
	Thus \eqref{eq:rescaled-exit-coordinate-bounds} holds at this $j$.
	
	\smallskip\noindent
	\textbf{\small Case 2.}
	$\mathcal{R}\left(f^{S_j+n_j}(x)\right)=f^{S_j+n_j}(x)$ for every $j\ge r$.
	
	In this case the sphere coordinate follows $g$ from time $S_r$ onward,
	and we apply Proposition~\ref{prop:sphere-map}\ref{interior-to-saddle-exit}.
	
	Let $\mathcal N\subset S^2$ be the null exceptional set in
	Proposition~\ref{prop:sphere-map}\ref{interior-to-saddle-exit}. Since $f$ is a diffeomorphism,
	$$
	\Leb\left(
	\bigcup_{n\ge0}f^{-n}\left(\mathbb T^2\times\mathcal N\right)
	\right)=0.
	$$
	We may therefore assume that $\xi_n\notin\mathcal N$ for every $n\ge0$.
	
	For $j\ge r$ and $0\le k<n_j$, the definition of $n_j$ gives
	$$
	\left|z_{\alpha_j}\left(\xi_{S_j+k}\right)\right|<q^{-1},
	$$
	so $f^{S_j+k}(x)$ lies outside the support of $\mathcal{R}$.
Moreover, if $g^\ell\left(\xi_{S_j+n_j}\right)=(y,z)$ satisfies $|y|<\rho$ and $|z|\in I_{2\delta}$ in some vertex chart for some $1\le\ell<T$, then, since $q^{4T}\rho<\varepsilon$, Proposition~\ref{prop:sphere-map}\ref{locallinear} gives
$$
\xi_{S_j+n_j}=g^{-\ell}(y,z)=\left(q^{4\ell}y,q^{-2\ell}z\right).
$$
Hence $|z_j|=q^{-2\ell}|z|\le q^{-2+2\delta}<q^{-1}$, a contradiction. Thus, by Definition~\ref{def:interchange-map} and the assumption of Case~2, the points $f^{S_j+n_j+\ell}(x)$, $1\le\ell<T$, lie outside the support of $\mathcal{R}$. Since $S_{j+1}=S_j+n_j+T$, it follows that
	$\mathcal{R}$ fixes $f^m(x)$ for every $m\ge S_r$. Both $\mathcal{P}$ and $\mathcal{L}$ preserve
	the sphere coordinate, so
	$$
	\xi_{S_r+n}=g^n\left(\xi_{S_r}\right)
	\qquad(n\ge0).
	$$
	
	By Proposition~\ref{prop:sphere-map}\ref{locallinear}, choose $0<a\le\rho$ sufficiently small that,
	in each vertex chart, whenever $|y|<a$ and $|z|\in I_{2\delta}$,
	$$
	g^{-\ell}(y,z)=\left(q^{4\ell}y,q^{-2\ell}z\right)
	\qquad(1\le\ell<T).
	$$
	Such a choice is possible because the first $T-1$ inverse images of
	the compact set $\{y=0,\ |z|\in I_{2\delta}\}$ lie in the linear
	region of the same chart. Since $\xi_{S_r}\notin\mathcal N$,
	Proposition~\ref{prop:sphere-map}\ref{interior-to-saddle-exit} gives a time $m\ge S_r$ and an integer $k$ such
	that, in some vertex chart, $\xi_m=(y,z)$ satisfies
	$$
	0<|y|<a,\qquad q^{2k}|y|\in I_{2\delta},
	\qquad |z|\in I_{2\delta}.
	$$ 
	
	In fact, $m$ must be one of the exit times, i.e., $m=S_j+n_j$ for some $j\ge r$. To see this, choose $j\ge r$ such that $S_j\le m<S_{j+1}$.
	If $m<S_j+n_j$, then the definition of $n_j$ gives
	$|z|<q^{-1}<q^{-2\delta}$, contrary to $|z|\in I_{2\delta}$.
	If $m=S_j+n_j+\ell$ for some $1\le\ell<T$, then
	$\xi_{S_j+n_j}=g^{-\ell}(y,z)$ lies in the same vertex chart, and hence
	$$
	|z_j|=q^{-2\ell}|z|
	\le q^{-2+2\delta}<q^{-1},
	$$
	contrary to $|z_j|\ge q^{-1}$.
	Thus $m=S_j+n_j$, and hence $(y_j,z_j)=(y,z)$. Consequently,
	$$
	q^{2k}|y_j|=q^{2k}|y|\in I_{2\delta},\qquad |z_j|=|z|\in I_{2\delta},
	$$
	which establishes \eqref{eq:rescaled-exit-coordinate-bounds} at this $j$.
	
	\smallskip\noindent
	In either case, \eqref{eq:rescaled-exit-coordinate-bounds} holds at some $j\ge r$.
	By \eqref{eq:next-saddle-coordinates}, whenever
	\eqref{eq:rescaled-exit-coordinate-bounds} holds at an index $s\ge j$, it also holds
	at $s+1$ with integer $2n_{s+1}$. By induction,
	\eqref{eq:rescaled-exit-coordinate-bounds} holds at every $s\ge j$.
	This proves the claim.
\end{proof}
	 The proof of Lemma \ref{lem:saddle-residence-times} is complete.
	 
\end{proof}

In each vertex chart, write
$$
E=\mathbb Re_u,\qquad Y=\mathbb R\partial_y,\qquad
Z=\mathbb R\partial_z.
$$

\medskip
We now determine how the derivative acts on the three coordinate lines near each saddle and how it permutes them between successive saddles.

During each stay near a saddle, the derivative preserves all three directions, since even when $\mathcal{P}$ acts, it only rescales the $u$-coordinate.
In the transition to the next saddle, the derivative of $g^T$ interchanges the two sphere directions.
At $\pm e_2$, the contraction produced by $\mathcal{P}$ makes the $u$-coordinate small enough for $D\mathcal{R}$ to interchange the torus direction with one sphere direction first, so the two interchanges together give a cyclic permutation of all three directions.

\begin{lemma}\label{lem:coordinate-line-permutation}
	For Lebesgue almost every $x\in M$ and for all sufficiently large $j$,
	the following hold.
	\begin{enumerate}
		\item For $0\le k\le n_j$,
		$$
		Df^k_{f^{S_j}\left(x\right)}\left(G\right)=G
		\qquad\text{for every }G\in\left\{E,Y,Z\right\}.
		$$
		
		\item For the subsequent $T$ iterates,
		$$
		Df^T_{f^{S_j+n_j}\left(x\right)}\left(E,Y,Z\right)=
		\begin{cases}
			\left(E,Z,Y\right),
			&\alpha_j\in\left\{\pm e_0,\pm e_1\right\},\\
			\left(Y,Z,E\right),
			&\alpha_j\in\left\{\pm e_2\right\}.
		\end{cases}
		$$
	\end{enumerate}
\end{lemma}

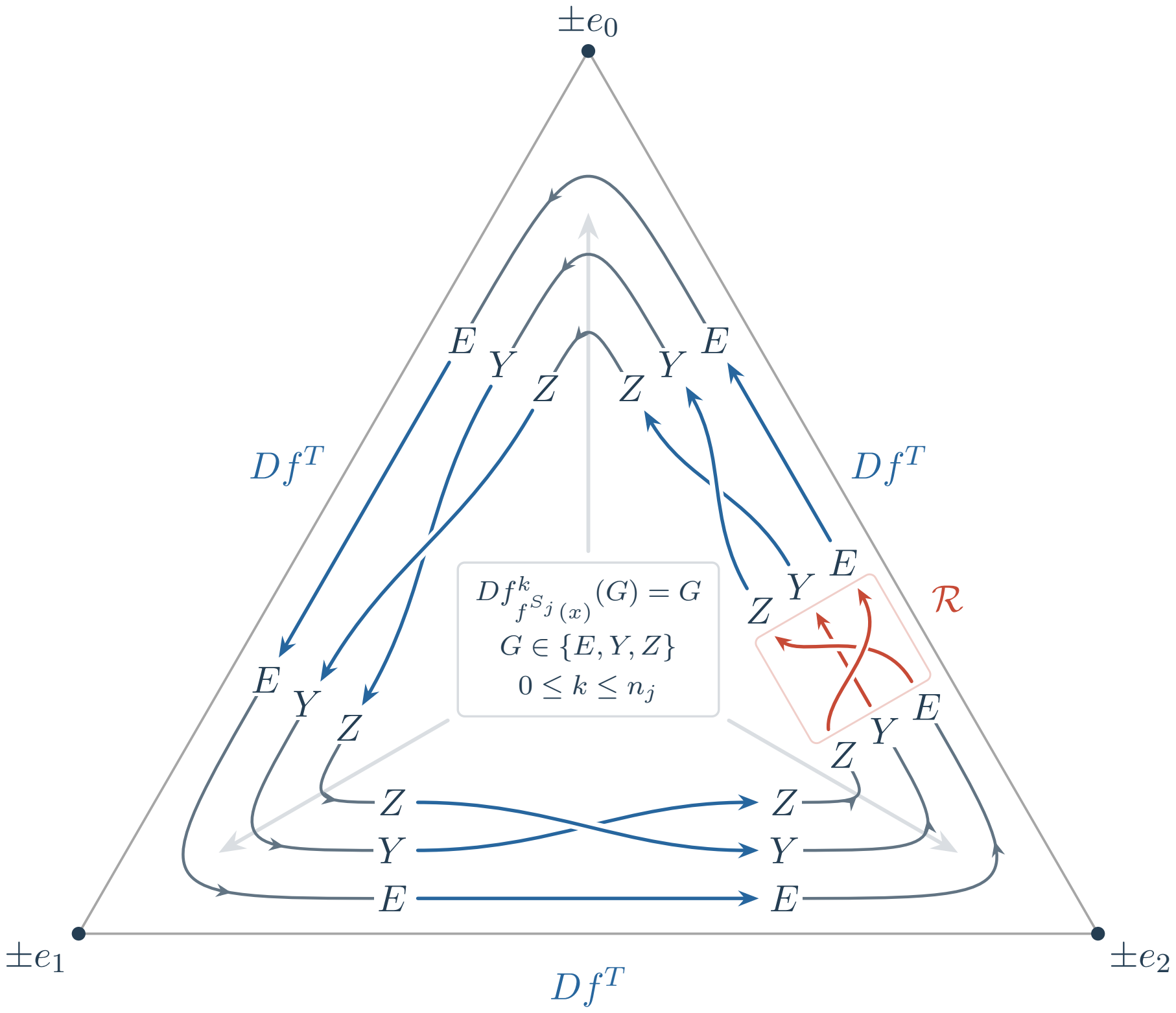
\begin{figure}[htbp]
	\centering
	\definecolor{pmInk}{HTML}{253E53}
	\definecolor{pmBlue}{HTML}{27669E}
	\definecolor{pmRed}{HTML}{C74A36}
	
	\begin{tikzpicture}[
		line cap=round,
		line join=round,
		every node/.style={
			text=pmInk,
			inner sep=1pt
		},
		pmstay/.style={
			draw=pmInk!72,
			line width=.85pt,
			postaction={decorate},
			decoration={
				markings,
				mark=at position .62 with {
					\arrow{Stealth[length=1.55mm,width=1.35mm]}
				}
			}
		},
		pmstep/.style={
			line width=1pt,
			-{Stealth[length=2.1mm,width=1.6mm]},
			preaction={draw=white,line width=3.5pt,-}
		},
		pmguide/.style={
			draw=pmInk!17,
			line width=1.1pt,
			-{Stealth[length=2.7mm,width=2.1mm]},
			shorten <=3pt,
			shorten >=1.65cm
		}
		]
		
		\coordinate (A) at (5.2,{5.2*sqrt(3)});
		\coordinate (B) at (0,0);
		\coordinate (C) at (10.4,0);
		
		\draw[black!35,line width=.7pt]
		(A)--(B)--(C)--cycle;
		
		\foreach \p in {A,B,C}
		\fill[pmInk] (\p) circle (2pt);
		
		\node[above=3pt]       at (A) {$\pm e_0$};
		\node[below left=2pt]  at (B) {$\pm e_1$};
		\node[below right=2pt] at (C) {$\pm e_2$};
		
		\node[
		align=center,
		font=\scriptsize,
		draw=pmInk!18,
		fill=none,
		line width=.65pt,
		rounded corners=2pt,
		inner xsep=5pt,
		inner ysep=4pt
		] (box) at (5.2,{5.2/sqrt(3)})
		{$Df^k_{f^{S_j}(x)}(G)=G$\\[2pt]
			$G\in\{E,Y,Z\}$\\[2pt]
			$0\le k\le n_j$};
		
		\foreach \p in {A,B,C}
		\draw[pmguide] (box) -- (\p);
		
		\foreach \p/\ang/\outpos in {
			A/240/3.2,
			B/0/3.2,
			C/120/2.88
		}{
			\begin{scope}[shift={(\p)},rotate=\ang]
				\foreach \d/\g in {.36/E,.85/Y,1.34/Z}{
					\pgfmathsetmacro{\u}{sqrt(3)*\d}
					\coordinate (P) at ([rotate=60]3.2,-\d);
					
					\draw[pmstay]
					(P)
					.. controls (\u,\d) and (\u,\d) ..
					(\outpos,\d);
					
					\node[fill=white] at (\outpos,\d) {$\g$};
					\node[fill=white] at (P) {$\g$};
				}
			\end{scope}
		}
		
		\begin{scope}[
			shift={(C)},
			rotate=120,
			switch/.style={
				pmstep,
				draw=pmRed,
				-{Stealth[length=1.7mm,width=1.4mm]}
			}
			]
			\node[text=pmRed] at (3.73,-.38) {$\mathcal{R}$};
			
			\draw[switch]
			(3.18,.85) -- (4.28,.85);
			
			\draw[switch]
			(3.18,.36)
			.. controls (3.86,.36) and (3.93,1.18) ..
			(4.28,1.34);
			
			\draw[switch]
			(3.18,1.34)
			.. controls (3.53,1.18) and (3.6,.36) ..
			(4.28,.36);
			
			\draw[
			pmRed!27,
			line width=.55pt,
			rounded corners=2pt
			]
			(3.11,.15) rectangle (4.35,1.55);
			
			\foreach \d/\g in {.36/E,.85/Y,1.34/Z}
			\node at (4.58,\d) {$\g$};
		\end{scope}
		
		\foreach \p/\ang/\start in {
			A/240/3.46,
			B/0/3.46,
			C/120/4.84
		}{
			\begin{scope}[shift={(\p)},rotate=\ang]
				\foreach \a/\b in {
					.36/.36,
					.85/1.34,
					1.34/.85
				}{
					\draw[pmstep,draw=pmBlue]
					(\start,\a)
					.. controls
					({\start+.4*(6.94-\start)},\a)
					and
					({6.94-.4*(6.94-\start)},\b)
					.. (6.94,\b);
				}
				
				\node[text=pmBlue] at (5.2,-.54) {$Df^T$};
			\end{scope}
		}
		
	\end{tikzpicture}
	
	\caption{The action of the derivative on $E$, $Y$ and $Z$
		in Lemma~\ref{lem:coordinate-line-permutation}. For $\alpha_j\in\{\pm e_2\}$,
		the red arrows show the action of $D\mathcal{R}$ within the $T$ iterates.}
	\label{fig:coordinate-line-permutation}
\end{figure}

\begin{proof}
	Fix $x$ as in Lemmas~\ref{lem:eventual-torus-entry} and~\ref{lem:saddle-residence-times}. Throughout the proof, we take $j$ sufficiently large for the conclusions of both lemmas to hold.
	As before, we write
	$$
	\left(y^{(k)},z^{(k)}\right)
	=\left(y_{\alpha_j},z_{\alpha_j}\right)\left(\xi_{S_j+k}\right).
	$$
	By Lemma~\ref{lem:saddle-residence-times},
	$$
	\left|y^{(0)}\right|
	=\left|y_{\alpha_j}\left(\xi_{S_j}\right)\right|
	\in I_{2\delta^2},
	\qquad
	\left|z_j\right|\in I_{2\delta^2},
	$$
	where $I_{2\delta^2}\subset\operatorname{int}\left(I_\delta\right)$.
	Suppose $\alpha_j\in\left\{\pm e_2\right\}$. For $0\le k<n_j$,
	Definition~\ref{def:inspection-map} implies that $\mathcal{P}$ is the identity near
	$f^{S_j+k}\left(x\right)$ unless
	$4\left|y^{(k)}\right|=q^{400-4k}\left|y^{(0)}\right|\in I_3$.
	Since $\left|\log_q\left|y^{(0)}\right|\right|\le 2\delta^2$
	by Lemma~\ref{lem:saddle-residence-times},
	$$
	\left|400-4k+\log_q\left|y^{(0)}\right|\right|\le3
	\quad\Longrightarrow\quad
	4\left|100-k\right|\le3+2\delta^2<4,
	$$
	and hence $k=100$.
	
	At $k=100$, Lemma~\ref{lem:saddle-residence-times} gives
	$$
	4\left|y^{(100)}\right|=\left|y^{(0)}\right|
	\in I_{2\delta^2}
	\subset\operatorname{int}\left(I_\delta\right)
	\subset\operatorname{int}\left(I_2\right).
	$$
	We then have $4t\in I_\delta$ for all $t$ sufficiently close to $|y^{(100)}|$. Thus, using $4=q^{400}$ and $d(q^2t)=d(t)$, the definitions of $d$ and $\gamma$ preceding Definition~\ref{def:inspection-map} give
	
	\begin{equation}\label{d and gamma}
		d(t)=d(4t)=0,\qquad \gamma(t)=1/100.
	\end{equation}

	By Lemma~\ref{lem:saddle-residence-times}, $|z_j|\in I_{2\delta^2}$. Hence, for $0\le k\le100$ and all sufficiently large $j$,
	$$
	|z^{(k)}|=q^{-2(n_j-k)}|z_j|<q^{1-2(n_j-100)}<1/4.
	$$
	Since $|z|\ge 1-\sqrt3(q^\delta-1)>1/4$ on $\supp(\mathcal R)$ by Definition~\ref{def:interchange-map}, both $\mathcal P$ and $\mathcal R$ are the identity at $f^{S_j+k}(x)$ for $0\le k<100$.
	Moreover, as $\alpha_j\in\{\pm e_2\}$, Proposition~\ref{prop:sphere-map}(iv) gives $\theta(\xi_{S_j+k})=1$. Thus, by~\eqref{eq:diffeomorphism} and Lemma~\ref{lem:coupling-map},
	$$
	p_{S_j+k+1}=\mathcal L_{\xi_{S_j+k}}(p_{S_j+k})=\mathcal Q(p_{S_j+k})
	\qquad(0\le k<100).
	$$
	Noting that $p_{S_j}\in\Omega$ by Lemma~\ref{lem:eventual-torus-entry} and $\mathcal Q(\Omega)\subset\Omega$ by Lemma~\ref{lem:torus-map}(i), it follows that
	$$
	p_{S_j+100}=\mathcal Q^{100}(p_{S_j})\in\Omega.
	$$
Write $f^{S_j+100}(x)=(u,v,y,z)$ in the local coordinates.
Since $(u,v)=p_{S_j+100}\in\Omega$ and $|z|=|z^{(100)}|<1/4$, the affine formula in Definition~\ref{def:inspection-map} applies. Thus
$$
\begin{aligned}
	\mathcal P(u,v,y,z)
	&=\left(\gamma(|y|)u+(1-\gamma(|y|))d(|y|),v,y,z\right)\\
	&=(u/100,v,y,z).
\end{aligned}
$$
Recalling that (\ref{d and gamma}) holds for all $t$ sufficiently close to $|y|$ (which gives $d'(t)=\gamma'(t)=0$), for $0\le k<n_j$,
$$
D\mathcal P_{f^{S_j+k}(x)}=
\begin{cases}
	\begin{pmatrix}
		1/100&0&0&0\\
		0&1&0&0\\
		0&0&1&0\\
		0&0&0&1
	\end{pmatrix}, & k=100,\\[6pt]
	\mathrm{id}, & k\ne100.
\end{cases}
$$
Hence, for all sufficiently large $j$, $D\mathcal{P}$ preserves $E,Y,Z$
at each $f^{S_j+k}\left(x\right)$, $0\le k<n_j$.
For $\alpha_j\in\left\{\pm e_0,\pm e_1\right\}$,
$\mathcal{P}$ is the identity near these points.

By the minimality of $n_j$ in~\eqref{eq:saddle-visit-times}, for $0\le k<n_j$,
$$
|z^{(k)}|=q^{2k}|z^{(0)}|<q^{-1}.
$$
Hence, by Definition~\ref{def:interchange-map}, $\mathcal R$ is the identity near $f^{S_j+k}(x)$.
By Proposition~\ref{prop:sphere-map}\ref{locallinear}, \ref{theta} and Lemma~\ref{lem:coupling-map}, in a small neighbourhood
of $f^{S_j+k}\left(x\right)$,
$$
f=
\begin{cases}
	\left(A\times g\right)\circ \mathcal{P},
	&\alpha_j\in\left\{\pm e_0\right\},\\
	\left(\mathcal{Q}\times g\right)\circ \mathcal{P},
	&\alpha_j\in\left\{\pm e_1,\pm e_2\right\},
\end{cases}
\qquad
g\left(y,z\right)=\left(q^{-4}y,q^2z\right).
$$
By Lemma~\ref{lem:coupling-map}, for every $\left(p,\xi\right)\in M$,
$$
\left(D_p\mathcal{L}_\xi\left(e_u\right)\right)_v
=\lambda^{-1}\left(e_u\right)_v=0.
$$ which gives $D_p\mathcal{L}_\xi\left(E\right)=E$.
For $0\le k<n_j$, $\theta$ is locally constant at $\xi_{S_j+k}$ by Proposition~\ref{prop:sphere-map}\ref{theta}. Hence Lemma~\ref{lem:coupling-map} gives
$$
D\mathcal L_{(p,\xi_{S_j+k})}(0,\eta)=(0,\eta)
\qquad(p\in\T^2,\ \eta\in T_{\xi_{S_j+k}}S^2).
$$
Thus $D\mathcal L$ preserves all three coordinate directions at these points. Since
$$
Dg(\partial_y)=q^{-4}\partial_y,\qquad Dg(\partial_z)=q^2\partial_z,
$$
and both $D\mathcal P$ and $D\mathcal R$ preserve $E,Y,Z$ as shown above, applying the chain rule to~\eqref{eq:diffeomorphism} yields, for each $G\in\{E,Y,Z\}$,
$$
Df_{f^{S_j+k}(x)}(G)=G
\qquad(0\le k<n_j).
$$
	Consequently,
	$$
	Df^k_{f^{S_j}\left(x\right)}\left(G\right)=G
	\qquad\left(0\le k\le n_j,\ G\in\left\{E,Y,Z\right\}\right),
	$$
	which proves the first assertion.
	
We now prove the second assertion. Recall that $f^{S_j+100}(x)=(u,v,y,z)$ in the local coordinates. Suppose first that $\alpha_j\in\{\pm e_2\}$. As shown above,
$$
p_{S_j+100}=(u,v)=\mathcal Q^{100}(p_{S_j})\in\Omega,
$$
and at this time $\mathcal P$ sends $(u,v)$ to $(u/100,v)$.
Since both $\mathcal P$ and $\mathcal R$ are the identity for $100<k<n_j$ and $|u/100|\le h/100<h/4$, Lemma~\ref{lem:torus-map}\ref{local-formula} gives
$$
p_{S_j+n_j}=\mathcal Q^{n_j-100}(u/100,v)
=\left(u/100,\lambda^{-(n_j-100)}v\right).
$$
Since $p_{S_j}\in\Omega$ and each of the first $100$ applications of $\mathcal Q$ multiplies the $v$-coordinate by $\lambda^{-1}$, we have $|v|\le h\lambda^{-100}$. Hence, writing $p_{S_j+n_j}=(u_j,v_j)$, we obtain
$$
|u_j|\le\frac{h}{100},\qquad |v_j|\le h\lambda^{-n_j}.
$$
Moreover, by~\eqref{eq:saddle-visit-times},

\begin{equation}\label{eq: v y condition}
	|y_j|=q^{-4n_j}|y_{\alpha_j}(\xi_{S_j})|.
\end{equation}

	Thus for all sufficiently large $j$, $$\left|v_j\right|,\left|y_j\right|<\frac{\rho}{2}.$$
	Since $\beta=10\left(q^\delta-1\right)/h$ and
	$\left|z_j\right|\in I_{2\delta^2}\subset I_\delta$ (by Lemma \ref{lem:saddle-residence-times}), we have
	
	\begin{equation}\label{eq: u z condition}
		\begin{aligned}
		\left(\beta u_j\right)^2+\left(\left|z_j\right|-1\right)^2
		&\le \left(\frac{q^\delta-1}{8}\right)^2
		+\left(q^\delta-1\right)^2\\
		&<2\left(q^\delta-1\right)^2.
	\end{aligned}
	\end{equation}
	
Combining these two estimates (\ref{eq: v y condition}) and (\ref{eq: u z condition}), we see that both conditions in Definition~\ref{def:interchange-map} are satisfied. Thus, in a neighbourhood of $f^{S_j+n_j}(x)$,
$$
\mathcal R(u,v,y,z)=
\left(\frac{|z|-1}{\beta},v,y,\operatorname{sgn}(z)(1-\beta u)\right).
$$
	Hence, with respect to the coordinates $\left(u,v,y,z\right)$,
	$$
	D\mathcal{R}_{f^{S_j+n_j}\left(x\right)}=
	\begin{pmatrix}
		0&0&0&\dfrac{\operatorname{sgn}\left(z_j\right)}{\beta}\\
		0&1&0&0\\
		0&0&1&0\\
		-\beta\operatorname{sgn}\left(z_j\right)&0&0&0
	\end{pmatrix}.
	$$
	For $\alpha_j\in\left\{\pm e_0,\pm e_1\right\}$,
	$\mathcal{R}$ is the identity near $f^{S_j+n_j}\left(x\right)$.
	Consequently,
	$$
	D\mathcal{R}_{f^{S_j+n_j}\left(x\right)}\left(E,Y,Z\right)=
	\begin{cases}
		\left(E,Y,Z\right),
		&\alpha_j\in\left\{\pm e_0,\pm e_1\right\},\\
		\left(Z,Y,E\right),
		&\alpha_j\in\left\{\pm e_2\right\}.
	\end{cases}
	$$
	
	Let $w=\mathcal R(f^{S_j+n_j}(x))$ and let $(y_j,\widehat z_j)$ denote its sphere coordinates. The following argument applies to all vertices $\alpha_j$.

If $\alpha_j\in\{\pm e_2\}$, then
$$
\bigl||\widehat z_j|-1\bigr|=\beta|u_j|\le\frac{q^\delta-1}{10}.
$$
Otherwise, $\widehat z_j=z_j$. In either case, $|\widehat z_j|\in\operatorname{int}(I_{2\delta})$. Thus Proposition~\ref{prop:sphere-map}\ref{cbtv} gives
$$
(y',z')=g^T(y_j,\widehat z_j),\qquad
|y'|=|\widehat z_j|^{-\delta},\qquad z'=y_j.
$$
Differentiating gives
$$
Dg^T_{(y_j,\widehat z_j)}
=
\begin{pmatrix}
	0&-\dfrac{\delta y'}{\widehat z_j}\\
	1&0
\end{pmatrix}.
$$
In particular,
$$
Dg^T_{(y_j,\widehat z_j)}(Y)=Z,\qquad
Dg^T_{(y_j,\widehat z_j)}(Z)=Y.
$$
During these $T$ iterates, $\mathcal P$ is always the identity, and $\mathcal R$ is the identity except possibly at the first iterate. Thus, in a neighbourhood of $f^{S_j+n_j}(x)$,
$$
f^T=\left((\mathrm{id}_{\mathbb T^2}\times g)\circ\mathcal L\right)^T\circ\mathcal R.
$$

For $0\le k\le T$, write $\eta_k=g^k(y_j,\widehat z_j)$. Recall that in the proof of the first assertion we have shown that
$$
D_p\mathcal L_\xi(E)=E
\qquad\text{for every }(p,\xi)\in M.
$$
Moreover, by Proposition~\ref{prop:sphere-map}\ref{theta}, $\theta$ is locally constant at each $\eta_k$ for $0\le k<T$. Hence Lemma~\ref{lem:coupling-map} gives
$$
D\mathcal L_{(p,\eta_k)}(0,\xi)=(0,\xi)
\qquad\text{for every }p\in\mathbb T^2\text{ and }\xi\in T_{\eta_k}S^2.
$$
Thus, with respect to the splitting $E\oplus TS^2$, we have
$$
\left.D\mathcal L_{(p,\eta_k)}\right|_{E\oplus TS^2}
=
\begin{pmatrix}
	*&0\\
	0&\mathrm{id}
\end{pmatrix}.
$$
Consequently, by the chain rule,
$$
\left.D\left((\mathrm{id}_{\mathbb T^2}\times g)\circ\mathcal L\right)_{(p,\eta_k)}
\right|_{E\oplus TS^2}
=
\begin{pmatrix}
	*&0\\
	0&Dg_{\eta_k}
\end{pmatrix},
$$
where $*$ denotes a nonzero scalar.
By the chain rule and the preceding formula for $Dg^T$,
$$
\begin{aligned}
	\left.D\left[\left((\mathrm{id}_{\mathbb T^2}\times g)
	\circ\mathcal L\right)^T\right]_w
	\right|_{E\oplus Y\oplus Z}
	&=
	\begin{pmatrix}
		*&0\\
		0&Dg^T_{\eta_0}
	\end{pmatrix}\\[4pt]
	&=
	\begin{pmatrix}
		*&0&0\\
		0&0&-\dfrac{\delta y'}{\widehat z_j}\\
		0&1&0
	\end{pmatrix}.
\end{aligned}
$$
Therefore,
$$
D\left[\left((\mathrm{id}_{\mathbb T^2}\times g)
\circ\mathcal L\right)^T\right]_w(E,Y,Z)=(E,Z,Y).
$$
Since
$$
Df^T_{f^{S_j+n_j}(x)}
=D\left[\left((\mathrm{id}_{\mathbb T^2}\times g)
\circ\mathcal L\right)^T\right]_w\circ D\mathcal R_{f^{S_j+n_j}(x)},
$$
combining this with the preceding formula for $D\mathcal R$ gives
$$
Df^T_{f^{S_j+n_j}(x)}(E,Y,Z)=
\begin{cases}
	(E,Z,Y),&\alpha_j\in\{\pm e_0,\pm e_1\},\\
	(Y,Z,E),&\alpha_j\in\{\pm e_2\},
\end{cases}
$$
which proves the second assertion.
\end{proof}

We next prove expansion along $E^{cu}$. The idea is that $\lambda$ is large enough for the expansion during a stay near $\pm e_0$ to dominate any contraction accumulated during the remaining iterates.

\begin{Proposition}\label{prop:center-unstable-expansion}
	For Lebesgue almost every $x\in M$,
	$$
	\liminf_{n\to+\infty}\frac{1}{n}
	\log\left\|\left(\left.Df^n_x\right|_{E^{cu}}\right)^{-1}\right\|^{-1}
	\ge c:=2^{-10}\log\lambda-\log3>0.
	$$
\end{Proposition}

\begin{proof}
	Fix $x$ satisfying Lemmas~\ref{lem:saddle-residence-times} and~\ref{lem:coordinate-line-permutation}.
	Choose $k$ with $\alpha_k\in\left\{\pm e_0\right\}$ sufficiently large
	so that the conclusions of these lemmas hold for all $j\ge k$.
	
	By Lemma~\ref{lem:coordinate-line-permutation} and the cyclic order of the vertices,
	for every $j=k+3\ell$, $\ell\ge0$, the derivative
	$Df^{S_{j+3}-S_j}_{f^{S_j}\left(x\right)}$ cyclically permutes
	the three coordinate lines
	$$
	E\longmapsto Y,\qquad Y\longmapsto Z,\qquad Z\longmapsto E.
	$$
	
	We first estimate the expansion along $E$ at $f^{S_k}\left(x\right)$.
	For each sufficiently large $n$, choose $i=k+9\ell$ such that
	$$
	S_i+n_i\le n<S_{i+9}+n_{i+9}.
	$$
	Then
	$$
	\alpha_i\in\left\{\pm e_0\right\},\qquad Df^{S_i-S_k}_{f^{S_k}\left(x\right)}\left(E\right)=E.
	$$
	By Lemma~\ref{lem:saddle-residence-times}, $n_{i+9}=2^9n_i$.
	Since $S_j/n_j\to1$ and $i\to\infty$ as $n\to\infty$,
	$$
	\frac{n_i}{n}>
	\frac{n_i}{S_{i+9}+n_{i+9}}
	=\frac{2^{-9}}{S_{i+9}/n_{i+9}+1}
	\longrightarrow 2^{-10}.
	$$
	
	During $\left[S_i,S_i+n_i\right)$, both $\mathcal{P}$ and $\mathcal{R}$ are the identity
	and the torus map is $A$ by Proposition~\ref{prop:sphere-map}\ref{theta} and Lemma~\ref{lem:coupling-map}. Hence
	$$
	Df^{n_i}_{f^{S_i}\left(x\right)}\left(e_u\right)=\lambda^{n_i}e_u.
	$$
	By the chain rule and \eqref{eq:center-unstable-inverse-bound} applied on
	$\left[S_k,S_i\right)$ and $\left[S_i+n_i,n\right)$, we obtain
	$$
	\begin{aligned}
		\left\|\left.Df^{n-S_k}_{f^{S_k}\left(x\right)}\right|_E\right\|
		&\ge C^{-1}3^{-\left(S_i-S_k\right)}\,\lambda^{n_i}\,
		C^{-1}3^{-\left(n-S_i-n_i\right)}\\
		&\ge C^{-2}3^{-n}\lambda^{n_i}.
	\end{aligned}
	$$
	Therefore,
	$$
	\liminf_{n\to+\infty}\frac1n
	\log\left(\left\|\left.Df^{n-S_k}_{f^{S_k}\left(x\right)}\right|_E\right\|\right)
	\ge 2^{-10}\log\lambda-\log3.
	$$
	
	By the cyclic permutation above, the same estimate holds
	for $Y$ and $Z$. Absorbing the first $S_k$ iterates into a constant $C_x>0$,
	we obtain
	$$
	\left\|\left(\left.Df_x^n\right|_{E^{cu}}\right)^{-1}\right\|^{-1}
	\ge C_x\min_{G\in\left\{E,Y,Z\right\}}
	\left\|\left.Df^{n-S_k}_{f^{S_k}\left(x\right)}\right|_G\right\|.
	$$
	Since $\lambda>3^{2^{10}}$, we conclude that
	$$
	\liminf_{n\to+\infty}\frac1n
	\log\left\|\left(\left.Df^n_x\right|_{E^{cu}}\right)^{-1}\right\|^{-1}
	\ge c:=2^{-10}\log\lambda-\log3>0.
	$$
\end{proof}
\subsection{Proof of Theorem \ref{thm:main}}
We now prove Theorem~\ref{thm:main}. The intuition behind the nonexistence of physical and SRB measures is as follows.
\begin{itemize}
	\item Almost every orbit returns near at least three distinct vertices, with each stay accounting for asymptotically half the elapsed time. Hence its empirical measures cannot converge, ruling out physical measures.	
	\item On the tori supporting the invariant measures, sphere expansion makes the sum of positive Lyapunov exponents exceed the entropy, ruling out SRB measures.
\end{itemize}

\begin{proof}[Proof of Theorem \ref{thm:main}]
	Let $f$ be the diffeomorphism defined in \eqref{eq:diffeomorphism}.
	By Lemma \ref{lem:partial-hyperbolicity}, $f$ admits a partially hyperbolic splitting
	$TM=E^s\oplus E^{cu}$ with $E^s$ uniformly contracting and
	$\dim\left(E^{cu}\right)=3$.

	\smallskip\noindent\emph{\ref{itm:main-expansion} \textbf{Expansion on $E^{cu}$}.}
	By Proposition~\ref{prop:center-unstable-expansion}, for Lebesgue almost every $x\in M$,
	$$
	\liminf_{n\to+\infty}\frac{1}{n}
	\log\left\|\left(\left.Df^n_x\right|_{E^{cu}}\right)^{-1}\right\|^{-1}
	>0.
	$$

\smallskip\noindent\emph{\ref{itm:main-no-physical} \textbf{No physical measure.}}
Suppose that $\mu$ is a physical measure.
Since $\Leb\left(B\left(\mu\right)\right)>0$, by Lemma~\ref{lem:saddle-residence-times}
we may choose $x\in B\left(\mu\right)$ such that $S_j/n_j\to1$.
Then
$$
\mu_n:=\frac1n\sum_{k=0}^{n-1}\delta_{f^k\left(x\right)}
\longrightarrow\mu
\qquad\text{in the weak $*$ topology}.
$$

Recall that the $V_\alpha$ are small coordinate neighbourhoods
of the vertices with pairwise disjoint closures.
Whenever $\alpha_j=\alpha$, we have
$$
f^k\left(x\right)\in\T^2\times V_\alpha,
\qquad S_j\le k<S_j+n_j.
$$
Thus, for every vertex $\alpha$ visited infinitely often,
$$
\begin{aligned}
	\mu\left(\T^2\times\overline{V_\alpha}\right)
	&\ge \limsup_{\substack{j\to\infty\\ \alpha_j=\alpha}}
	\mu_{S_j+n_j}\left(\T^2\times\overline{V_\alpha}\right)\\
	&\ge \limsup_{\substack{j\to\infty\\ \alpha_j=\alpha}}
	\frac{n_j}{S_j+n_j}
	=\frac12.
\end{aligned}
$$
Since at least three distinct vertices are visited infinitely
often, we obtain $1=\mu\left(M\right)\ge 3/2$, a contradiction.

\smallskip\noindent\emph{\ref{itm:main-no-srb} \textbf{No SRB measure.}}
Let $\mathcal V$ and $S$ be the sets of vertices and sources, respectively.
Near each saddle and source, $\mathcal{P}=\mathcal{R}=\id$ and $\theta$ is constant by Proposition~\ref{prop:sphere-map}\ref{theta}.
Thus, for every $b\in \mathcal V\cup S$, Lemma~\ref{lem:coupling-map} gives
$$
f\left(p,b\right)=\left(\mathcal{L}_b\left(p\right),b\right),\qquad
Df^n_{\left(p,b\right)}=D\left(\mathcal{L}_b^n\right)_p\oplus\left(Dg_b\right)^n.
$$

Let $\mu$ be an $f$-invariant probability.
By Poincar\'e recurrence and Lemma~\ref{lem:recurrent-tori},
$$
\mu\left(\T^2\times\left(\mathcal V\cup S\right)\right)=1.
$$
For each $b\in \mathcal V\cup S$ with $c_b:=\mu\left(\T^2\times\left\{b\right\}\right)>0$,
define
$$
\nu_b\left(B\right)=\frac{\mu\left(B\times\left\{b\right\}\right)}{c_b}
$$
for every Borel set $B\subset\T^2$. Then
$$
\nu_b\left(\mathcal{L}_b^{-1}\left(B\right)\right)
=\frac{\mu\left(f^{-1}\left(B\times\left\{b\right\}\right)\right)}{c_b}
=\frac{\mu\left(B\times\left\{b\right\}\right)}{c_b}
=\nu_b\left(B\right).
$$
Thus $\nu_b$ is $\mathcal{L}_b$-invariant and
$$
\mu=\sum_{c_b>0}c_b\left(\nu_b\times\delta_b\right),
\qquad \sum_{c_b>0}c_b=1.
$$

By Ruelle's inequality~\cite{R},
$$
h_{\nu_b\times\delta_b}\left(f\right)
=h_{\nu_b}\left(\mathcal{L}_b\right)\le\chi^+\left(\mathcal{L}_b,\nu_b\right).
$$
Since the eigenvalues of $Dg_b$ are $q^{-4},q^2$ at each
saddle and have modulus greater than one at each source,
$$
\chi^+\left(f,\nu_b\times\delta_b\right)-\chi^+\left(\mathcal{L}_b,\nu_b\right)
=
\begin{cases}
	2\log q,& b\in \mathcal V,\\
	\log\left(\left|\det\left(Dg_b\right)\right|\right),& b\in S.
\end{cases}
$$
By affinity of entropy and $\chi^+$,
$$
\chi^+\left(f,\mu\right)-h_\mu\left(f\right)
\ge \min\left\{2\log q,\ \min_{b\in S}\log\left(\left|\det\left(Dg_b\right)\right|\right)\right\}>0.
$$
Hence no invariant probability satisfies Pesin's entropy formula.
\end{proof}
\bigskip
\phantomsection
\section*{Appendix: Proof of Proposition~\ref{prop:sphere-map}}\label{app:sphere-map}
\addcontentsline{toc}{section}{Appendix: Proof of Proposition~\ref{prop:sphere-map}}

\begin{proof}
	\textbf{Step 1. Construction of the saddle cycle.} For $0\le k\le T$, set $I_k=[q^{2k-1},q^{2k+1})$.
	Let $U$ be a fixed spherical triangle. 
	Near each vertex $\alpha=\pm e_i$, define local coordinates by
	$(y,z)=10(x_{i-1},x_{i+1})$.
	Define the local saddle flow on   the
	square  $\left(-q^8,q^8\right)^2$ by
	\[
	\phi^t(y,z)=\left(q^{-4t}y,q^{2t}z\right).
	\]
	
	In a  strip along  the   edge from a vertex $\alpha$ to the next vertex $\alpha'$, 
	we  use   coordinates $$(v,w)\in [q^{-1},q^{2T+1})\times[-10\varepsilon,10\varepsilon]=\bigcup_{0\le k\le T}I_k\times[-10\varepsilon,10\varepsilon]$$  and the flow   $$\psi^t(v,w)=\left(q^{2t}v,w\right).$$
	To match the   flows $\phi^t$ and $\psi^t$ where their charts overlap, we use
	the coordinate changes
	\begin{equation}\label{edge-coordinates}
	\begin{aligned}
	(v,w)&=\left(|z|,|z|^2y\right),
	&\quad v&\in I_0\cup\cdots\cup I_6,\\
	(|y'|,z')&=\left(r^{-2},rw^\prime\right),\qquad r=q^{-2T}v^\prime,
	&\quad v^\prime&\in I_8\cup\cdots\cup I_T .
	\end{aligned}
	\end{equation}
	Then in the strip coordinates \((v,w)\), the section \(v=1\) corresponds to  \(|z|=1\) in the chart near \(\alpha\), while  \(v=q^{2T}\)  corresponds to the section \(|y'|=1\) in the chart near \(\alpha'\) (Figure~\ref{fig:edge-modification}).  This defines the flow near the boundary $\partial U$. 
	
	\begin{figure}[!ht]
		\centering
		\begin{tikzpicture}[x=1cm,y=1cm,font=\small,text=dfink,
		line cap=round,line join=round,
		axis/.style={draw=dfink,line width=.55pt,-{Stealth[length=1.8mm]}},
		orbit/.style={draw=dfteal!85!black,line width=1pt,-{Stealth[length=2.1mm]}},
		saddle/.style={draw=dfgrey!80,fill=dfgrey!6,line width=.6pt},
		chart/.style={draw=dfteal!90!black,line width=.75pt},
		sectionline/.style={draw=dfink,line width=1pt},
		pointer/.style={draw=dfink,line width=.6pt,-{Stealth[length=1.75mm,width=1.3mm]}}]
		\path[saddle] (-.95,-1.52) rectangle (2.775,1.52);
		\path[saddle] (10.425,-1.52) rectangle (14.15,1.52);
		\fill[dfteal!4] (2.3925,-.88) rectangle (10.8075,.88);
		\fill[dfwarm!26] (2.3925,-.88) rectangle (3.1575,.88);
		\fill[dfink!10] (7.7475,-.88) rectangle (8.5125,.88);
		\fill[dfteal!25] (10.0425,-.88) rectangle (10.8075,.88);
		\draw[chart] (2.3925,.88)--(10.8075,.88)
		(2.3925,-.88)--(10.8075,-.88);
		\foreach \k in {0,1,6,7,8,9,10,11}{
			\pgfmathsetmacro{\bound}{2.3925+.765*\k}
			\draw[dfgrey!65,densely dotted,line width=.46pt]
			(\bound,-.88)--(\bound,.88);
		}
		\foreach \k in {0,6,7,8}{
			\pgfmathsetmacro{\midband}{2.775+.765*\k}
			\node[font=\footnotesize] at (\midband,-.62) {$I_{\k}$};
		}
		\node[font=\footnotesize,text=dfteal!80!black] at (10.425,-.62)
		{$I_T$};
		\foreach \x in {4.95,9.66}
		\node[font=\footnotesize,text=dfgrey] at (\x,-.62) {$\cdots$};
		\foreach \x in {2.775,10.425}
		\draw[sectionline] (\x,-.43)--(\x,.96);
		\node at (.91,1.87) {saddle at $\alpha$};
		\node at (12.29,1.87) {saddle at $\alpha'$};
		\node[text=dfteal!80!black] at (6.6,1.87) {connecting strip $(v,w)$};
		\node[anchor=west,inner sep=0pt] at (3.55,1.32) {$z=1,\ v=1$};
		\draw[pointer] (3.43,1.31)--(2.80,.98);
		\node[anchor=east,inner sep=0pt] at (9.65,1.32) {$y'=1,\ v=q^{2T}$};
		\draw[pointer] (9.77,1.31)--(10.40,.98);
		\draw[dfink,line width=.55pt] (-.76,0)--(13.95,0);
		\draw[axis] (0,-1.31)--(0,1.29) node[right] {$y$};
		\draw[axis] (13.2,-1.31)--(13.2,1.29) node[right] {$z'$};
		\draw[axis] (1.15,0)--(1.70,0) node[above=1pt] {$z$};
		\draw[axis] (12.05,0)--(11.50,0) node[above=1pt] {$y'$};
		\foreach \a/\b in {-.21/-.65,.36/.93,3.67/4.25,5.92/6.52,
			7.42/8.02,9.03/9.52,12.27/12.84,13.85/13.41}
		\draw[orbit] (\a,0)--(\b,0);
		\foreach \a/\b in {.96/.38,-.96/-.38}
		\draw[orbit] (0,\a)--(0,\b);
		\foreach \a/\b in {.31/.91,-.31/-.91}
		\draw[orbit] (13.2,\a)--(13.2,\b);
		\foreach \x in {0,13.2} \fill[dfink] (\x,0) circle[radius=1.7pt];
		\node[below right=1pt] at (0,0) {$\alpha$};
		\node[below left=1pt] at (13.2,0) {$\alpha'$};
		\draw[axis] (2.3925,-.76)--(2.3925,1.15) node[left] {$w$};
		\node[above=1pt] at (6.34,0) {$v$};
		\node at (2.775,-1.98) {$x$};
		\node at (10.425,-1.98) {$g_0^T(x)$};
		\draw[axis] (3.18,-1.98)--(9.82,-1.98)
		node[midway,above,inner sep=2pt] {$g_0^T$};
		\end{tikzpicture}
		\caption{The connecting strip along one edge on the branch
			$z>0$, $y'>0$. The sections $z=1$ and $y'=1$ lie in $I_0$
			and $I_T$, respectively. The end charts in \eqref{edge-coordinates}
			cover $I_0,\ldots,I_6$ and $I_8,\ldots,I_T$, and are joined over $I_7$.
			The lower arrow shows $x\mapsto g_0^T(x)$ for $v\in I_0$ and
			$|y|<\varepsilon$.}
		\label{fig:edge-modification}
	\end{figure}
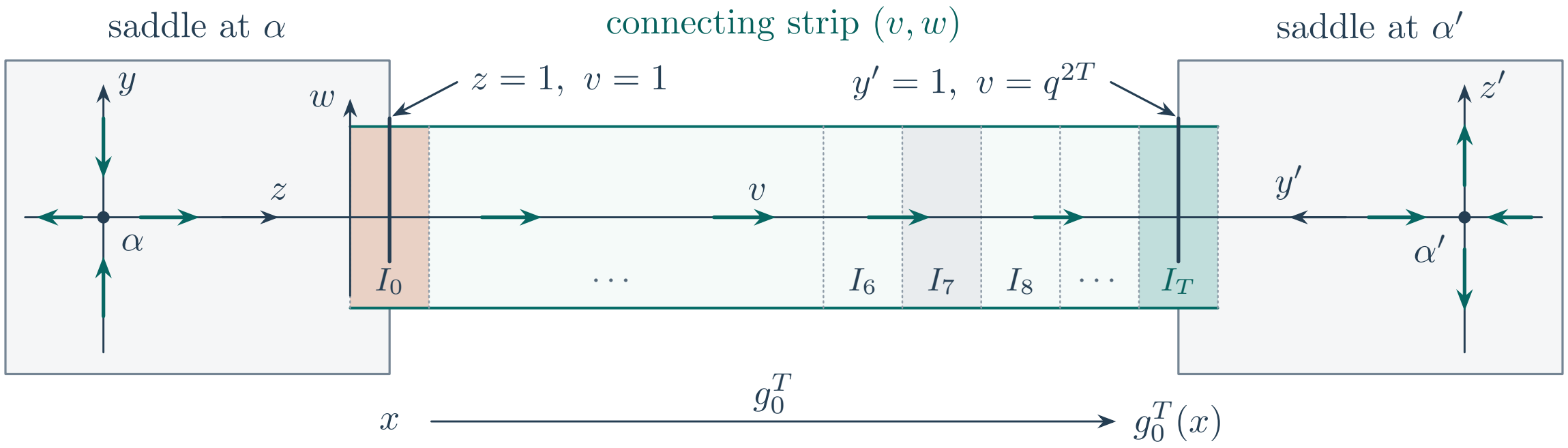

	In the chart at each vertex of $U$,
	take the arc given by
	$$
	|yz|=6\varepsilon,\qquad 6\varepsilon q^2\le |z|\le q^{-1}.
	$$
	In each strip, join the two adjacent arcs smoothly by the graph
	$|w|=H(v)$, where $H$ is smooth and $H^\prime(v)>0$. In the
	$(v,|w|)$ coordinates, the endpoints of the graph are
	$$
	\left(q^{-1},6\varepsilon q^{-1}\right)\qquad\text{and}\qquad
	\left(q^{2T+1},6\varepsilon q\right).
	$$
	These arcs   form a smooth simple closed
	curve $\Gamma$ surrounding $s_U$. The flow is transverse to $\Gamma$
	and points towards $\partial U$. Thus we can extend the flow smoothly
	to the disc bounded by $\Gamma$ so that $s_U$ is a source and every
	other point in the disc reaches $\Gamma$. Let   $g_0$ be  the time-one
	map of this flow. By construction, the two rectangles in \ref{locallinear} lie outside
	the disc bounded by $\Gamma$. 
	Therefore, $g_0$ satisfies \ref{locallinear}.
	
	We now show that every $x\in U\setminus\{s_U\}$ has a $g_0$-iterate
	in $I_0\times(-4\varepsilon,4\varepsilon)$ in some strip.
	Replacing $x$ by an iterate, we may assume that $x$ lies   between $\Gamma$ and $\partial U$. Note that in each strip
	$$
	4\varepsilon<6\varepsilon q^{-1}\le H(v)\le 6\varepsilon q<10\varepsilon.
	$$
	If $x$ does not lie in a strip, then in a saddle chart we have
	$0<|yz|\le 6\varepsilon$ and $0<|z|<q^{-1}$. Choose $m\ge1$ such that
	$q^{2m}|z|\in I_0$. By \eqref{edge-coordinates}, the strip coordinates
	$(v,w)$ of $g_0^m (x)$ satisfy
	$$
	v=q^{2m}|z|\in I_0,\qquad 0<|w|=|y|z^2\le 6\varepsilon|z|\le 6\varepsilon q^{-1} \le H(v).
	$$
	Thus without loss of generality we may assume that $x=(v,w)$ in some strip with $4\varepsilon\le|w|\le H(v)$.
	Since     $g_0(v,w)=\left(q^2v,w\right)$,
	some iterate of $(v,w)$ has strip coordinates $(v^\prime,w^\prime)$ with
	$v^\prime\in I_T$ and $0<|w^\prime|=|w|\le 6\varepsilon q$.
	Let $(y^\prime,z^\prime)$ be the saddle coordinates of   $(v^\prime,w^\prime)$. Then \eqref{edge-coordinates} gives 
	$$|y^\prime \cdot(z^\prime)^2|=(w^\prime)^2.$$  Choose $n\ge1$
	such that $g_0^n(y^\prime,z^\prime)=\left(q^{-4n}y^\prime,q^{2n}z^\prime\right)$ satisfies $|q^{2n}z^\prime|\in I_0$.
	Denote by $(v_1,w_1)$ the coordinates of $g_0^n(y^\prime,z^\prime)$ in the next strip.
	Then \eqref{edge-coordinates} gives
	\begin{equation*} 
	v_1\in I_0,\qquad
	|w_1|=|q^{-4n}y^\prime\cdot\left(q^{2n}z^\prime\right)^2|=|y^\prime \cdot(z^\prime)^2| =(w^\prime)^2\le (6\varepsilon q)^2<4\varepsilon.
	\end{equation*}
	That is, $(v_1,w_1)\in I_0\times(-4\varepsilon,4\varepsilon)$.

	\medskip
	\noindent\textbf{Step 2. Passage between saddles.}
	In strip coordinates, we have $g_0(v,w)=\left(q^2v,w\right)$ for $v\in I_0\cup\cdots\cup I_{T-1}$ and $|w|\le4\varepsilon$.
	Thus $g_0\left(I_k\times\{w\}\right)=I_{k+1}\times\{w\}$ for $0\le k<T$.
	For $x=(v,w)\in I_0\times(-4\varepsilon,4\varepsilon)$, we want to
	change the point   $g_0^T(x)$  so that it satisfies
	\eqref{transition} when 
	$|z|=v\in [q^{-2\delta},q^{2\delta}]$ and $|y|=v^{-2}|w|<\varepsilon$. We move the points
	$x,g_0(x),\ldots,g_0^T(x)$ by a diffeomorphism $\Psi$.
	\[
	\begin{array}{ccccccccc}
	x & \xrightarrow{\ g_0\ } & g_0(x) & \xrightarrow{\ g_0\ } & \cdots
	& \xrightarrow{\ g_0\ } & g_0^{T-1}(x) & \xrightarrow{\ g_0\ } & g_0^T(x) \\[2pt]
	\big\downarrow\rlap{\(\,\Psi\)} &&
	\big\downarrow\rlap{\(\,\Psi\)} &&&&
	\big\downarrow\rlap{\(\,\Psi\)} &&
	\big\downarrow\rlap{\(\,\Psi\)} \\[2pt]
	\Psi(x) & \xrightarrow{\ g\ } & \Psi\left(g_0(x)\right) & \xrightarrow{\ g\ } & \cdots
	& \xrightarrow{\ g\ } & \Psi\left(g_0^{T-1}(x)\right) & \xrightarrow{\ g\ } & \Psi\left(g_0^T(x)\right)
	\end{array}
	\]
	If both $u$ and $g_0 (u)$ are in the strip, we define $g$ by
	$g=\Psi\circ g_0\circ\Psi^{-1}$.  We shall define $\Psi$ by
	\begin{equation}\label{Psi}
	\Psi(v,w)=
	\begin{cases}
	(v,w),
	& \text{if } v\in I_0\cup\cdots\cup I_5
	\text{ or } |w|\geq 4\varepsilon ,\\[6pt]
	\left(p(v),m(v)w\right),
	& \text{if } v\in I_7\cup\cdots\cup I_{T} \text{ and }
	\ |w|<3\varepsilon,\\[6pt]
	\text{smooth extension},
	& \text{otherwise},
	\end{cases}
	\end{equation}
	where $p(v)$ and $m(v)$ are to be determined (Figure~\ref{fig:sphere-modification}). We now explain the reason.
	
	\begin{figure}[!htbp]
		\centering
		\begin{tikzpicture}[x=1cm,y=1cm,font=\small,text=dfink,
		line join=round,line cap=round,
		note/.style={font=\footnotesize,inner sep=2pt},
		seam/.style={draw=dfgrey!58,line width=.45pt},
		limit/.style={draw=dfgrey!75,densely dotted,line width=.5pt},
		changed/.style={draw=dfwarm!90!black,densely dashed,line width=.8pt}]
		\fill[dfgrey!8] (0,-1.60) rectangle (12.8,1.60);
		\fill[dfteal!5] (0,-1.10) rectangle (5.55,1.10);
		\fill[dfwarm!26] (5.55,-1.10) rectangle (8.35,1.10);
		\fill[dfteal!11] (8.35,-1.10) rectangle (12.8,1.10);
		\fill[dfteal!24] (8.35,-.825) rectangle (12.8,.825);
		
		\draw[seam] (0,-1.60) rectangle (12.8,1.60);
		\foreach \x in {3.10,5.55,8.35}
		\draw[seam] (\x,-1.10)--(\x,1.10);
		\foreach \y in {-1.10,1.10}
		\draw[seam] (0,\y)--(12.8,\y);
		\foreach \y in {-.825,.825}
		\draw[limit] (8.35,\y)--(12.8,\y);
		\draw[changed] (3.10,-1.10) rectangle (8.35,1.10);
		
		\foreach \x/\labeltext in {
			1.55/{$I_0,\ldots,I_4$},4.325/{$I_5$},
			6.95/{$I_6$},10.575/{$I_7,\ldots,I_T$}}
		\node at (\x,1.88) {\labeltext};
		\draw[dfaxis] (-.43,-1.60)--(-.43,1.82) node[above] {$w$};
		\foreach \y/\labeltext in {1.10/{$4\varepsilon$},.825/{$3\varepsilon$},0/{$0$},
			-.825/{$-3\varepsilon$},-1.10/{$-4\varepsilon$}}
		\draw[seam] (-.50,\y)--(-.36,\y) node[pos=0,left] {\labeltext};
		\draw[dfaxis] (12.8,0)--(13.43,0) node[right] {$v$};
		
		\node[note] at (6.4,1.35) {$w\ge4\varepsilon$ \quad $\Psi=\id$};
		\node[note] at (6.4,-1.35) {$w\le-4\varepsilon$ \quad $\Psi=\id$};
		\node at (1.55,0) {$\Psi=\id$};
		\node at (4.325,0) {$\Psi=\id$};
		\node[note,text=dfwarm!80!black,align=center] at (6.95,0)
		{smooth\\extension};
		\node[note,text=dfteal!85!black] at (10.575,0)
		{$\Psi(v,w)=\left(p(v),m(v)w\right)$};
		\foreach \y in {-.9625,.9625}
		\node[font=\scriptsize,inner sep=1pt,text=dfteal!85!black]
		at (10.575,\y) {taper to $\id$};
		
		\draw[dfwarm!90!black,line width=.65pt,-{Stealth[length=1.7mm]}]
		(4.30,.62)--(6.82,.62) node[pos=.32,above,note] {$g_0$};
		\node[note,xshift=-5pt,text=dfwarm!85!black] at (4.325,-1.85) {$g(x)=\Psi\left(g_0(x)\right)$};
		\node[note,xshift=5pt,text=dfwarm!85!black] at (6.95,-1.85)
		{$g(x)=\Psi\bigl(g_0\left(\Psi^{-1}(x)\right)\bigr)$};
		\draw[dfwarm!82!black,line width=.55pt]
		(3.10,-2.07)--(3.10,-2.21)--(8.35,-2.21)--(8.35,-2.07);
		\node[note,text=dfwarm!85!black,below] at (5.725,-2.27)
		{$\mathcal R$ \quad possible starting points of modified steps};
		\end{tikzpicture}
		\caption{The construction of $\Psi$ in strip coordinates.
			The prescribed entrance formula holds for $|w|\le3\varepsilon$.
			The dashed rectangle marks $\mathcal R$. For a step starting at $x$
			in $I_5$, $\Psi$ fixes $x$, but its smooth extension over $I_6$
			may move $g_0(x)$.}
		\label{fig:sphere-modification}
	\end{figure}
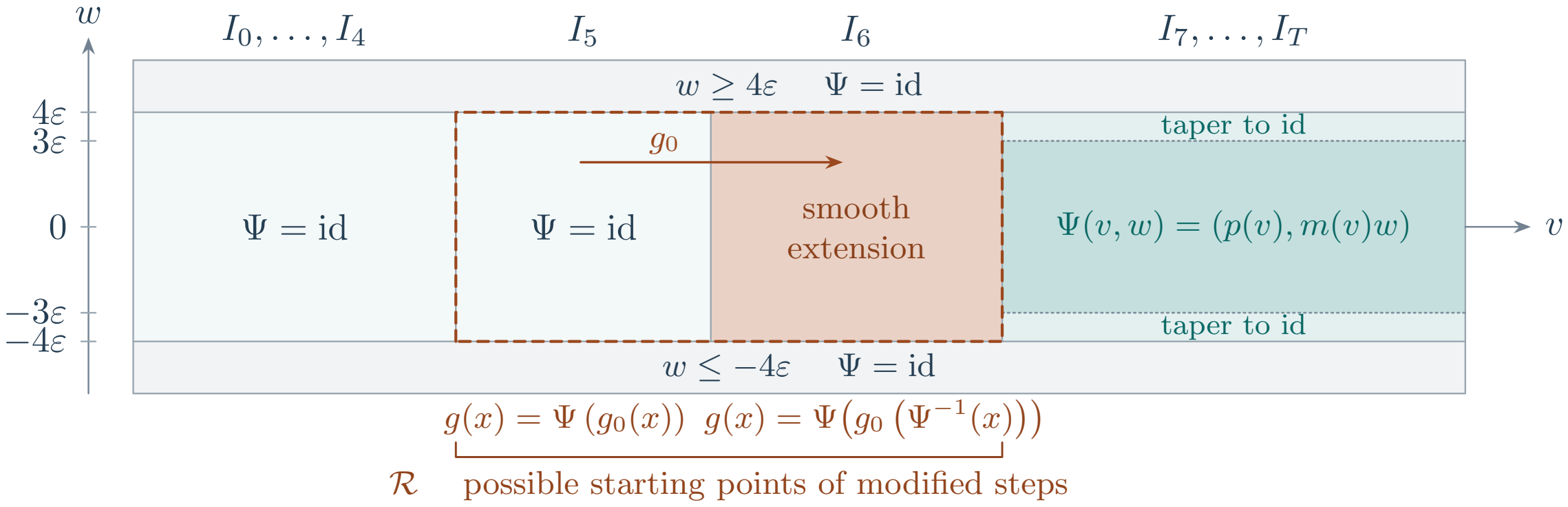
	
	Take $\Psi=\id$ for $|w|\ge4\varepsilon$. To keep the linear map
	near the   saddle  $\alpha$  as in Step~1,  we define  $\Psi=\id$ over $I_0,\ldots,I_5$. Then
	\[g(v,w)=\Psi\circ g_0\circ\Psi^{-1}(v,w)=g_0(v,w)\qquad\text{ if } v\in \bigcup_{k=0}^4I_k.\]
	The commutative diagram above gives $g^T (x)=\Psi\left(g_0^T(x)\right).$
	Similarly, to keep the linear map
	near the   saddle  $\alpha^\prime$  as in Step~1,  that is, to have $g=g_0$, we require $\Psi$ to satisfy 
	\[g\circ\Psi (v,w)=\Psi\circ g_0(v,w)=g_0\circ \Psi (v,w)\qquad\text{ if } v\in \bigcup_{k=7}^9I_k. \]
	
	%
	
	For $x=(y,z)$ in the chart at $\alpha$  with $y\in(-\varepsilon,\varepsilon)$ and $|z|\in [q^{-2\delta}, q^{2\delta}]$,  it follows from \eqref{edge-coordinates} that in strip coordinates  $$x=(v,w)=\left(|z|,v^2y\right)\in [q^{-2\delta}, q^{2\delta}]\times \left(-q^{4\delta}\varepsilon, q^{4\delta}\varepsilon\right) \subset I_0\times(-2\varepsilon,2\varepsilon),$$ and 
	$g_0^T(x)=\left(q^{2T}v,w\right)$. 
	However,
	\eqref{transition} requires the arrival point 
	$g^T (x)=\Psi\left(g_0^T(x)\right)$ to satisfy
	\begin{equation*} 
	|y'|=|z|^{-\delta}=v^{-\delta},\qquad z'=y=v^{-2}w.
	\end{equation*} 
	By \eqref{edge-coordinates},  the strip coordinates of this point are 
	\[(v^\prime,w^\prime)=\left(q^{2T}|y^\prime|^{-1/2}, q^{2T}z^\prime {v^\prime}^{-1} \right)=\left(q^{2T}v^{\delta/2},v^{-2-\delta/2}w \right). \]
	Therefore, 
	\begin{equation}\label{gT}
	g^T (x)=\Psi\left(g_0^T(x)\right)=\Psi\left(q^{2T}v,w\right)=\left(q^{2T}v^{\delta/2},v^{-2-\delta/2}w \right). 
	\end{equation}
	This is why we define $\Psi(v,w)$ to be of the form $\left(p(v),m(v)w\right)$ in \eqref{Psi}.
	%
	
	We now explain how to define $p$ and $m$. For $v\in I_7\cup I_8\cup I_9$
	and $|w|<3\varepsilon$, note that
	\[
	\Psi\circ g_0(v,w)=\left(p(q^2v),m(q^2v)w\right),\qquad
	g_0\circ\Psi(v,w)=\left(q^2p(v),m(v)w\right).
	\]
	We first define smooth positive functions
	$p$ and $m$ on $\overline{I_0}$, with $p^\prime(v)>0$.
	To make $\Psi$ commute with $g_0$ over $I_7,I_8,I_9$, we extend $p$ and $m$ by
	the scaling relations
	\begin{equation}\label{scaling}
	p(q^2v)=q^2p(v),\qquad m(q^2v)=m(v).
	\end{equation}

	For $-1\le b=\log_q v\le1$, we define
	\begin{equation}\label{pm}
	p(q^b)=q^{\ell(b)},\qquad
	m(q^b)=q^{K(b)-2b-\ell(b)},
	\end{equation}
	where $\ell$ and $K$ are defined as follows.
	For $0\le b\le1$, define
	\[
	\ell(b)=
	\begin{cases}
	\dfrac{\delta}{2}b,
	&\text{if }0\le b\le1-\delta,\\[6pt]
	1-\dfrac{\delta}{2}+\dfrac{\delta}{2}b,
	&\text{if }1-\dfrac{\delta}{2}\le b\le1,\\[6pt]
	\text{smooth extension},&\text{otherwise},
	\end{cases}
	\]
	where we choose the smooth extension so that
	\begin{equation}\label{steep}
	2\ell^\prime(b)\ge\delta~~ \forall 0\le b\le 1,\qquad
	\text{and~~}2\ell^\prime(b)>100\quad\text{if }\delta\le\ell(b)\le1-\delta.
	\end{equation}
	Condition \eqref{steep}  will be used in Step 3.
	We extend $\ell$ to $[-1,1]$ by $\ell(-b)=-\ell(b)$ and then
	to $\R$ by $\ell(b+2)=\ell(b)+2$.  
	
	For $-1\le b\le1$, define
	\[
	K(b)=
	\begin{cases}
	0,&\text{if }\ell(b)\le\delta,\\
	6,&\text{if }\ell(b)\ge1-\delta,\\
	\text{smooth extension with values in }[0,6],&\text{otherwise}.
	\end{cases}
	\]
	We then extend $K$  to $\R$ by $K(b+2)=K(b)+6$. 
	Then by \eqref{pm}, $p$ and $m$ are smooth on $(0,+\infty)$ and
	satisfy \eqref{scaling}. Moreover, by the definition of $\ell$,  $p(I_k)=I_k$
	for $0\le k\le T$. 
	We choose the smooth extension in \eqref{Psi} so that
	$\Psi$ is a diffeomorphism preserving each
	$I_k\times(-4\varepsilon,4\varepsilon)$ and the line $w=0$.

	
	Define $g=\Psi\circ g_0\circ\Psi^{-1}$ on $\bigcup_{k=0}^{T-1}I_k\times (-4\varepsilon,4\varepsilon)$ and  $g=g_0$ elsewhere.
	Then $g$ is a $C^\infty$ diffeomorphism of $S^2$. By construction, \(g=g_0\) except possibly over \(I_5\cup I_6\), where \(|z|=v\ge q^9>q^8\). Hence \(g\) agrees with \(g_0\) on the two rectangles in \ref{locallinear} and near every barycentre. Moreover, since \(\Psi\) preserves the line \(w=0\), each edge remains invariant. This proves \ref{locallinear}.

	For $x=(v,w)\in I_0\times(-4\varepsilon,4\varepsilon)$, since
	$\Psi(x)=x$, we have
	\begin{equation}\label{strip-iterates}
	g^k(x)=\Psi\left(q^{2k}v,w\right)\in I_k\times(-4\varepsilon,4\varepsilon),
	\qquad 0\le k\le T.
	\end{equation}
	If $|w|<3\varepsilon$, then by \eqref{Psi} and \eqref{scaling},
	\begin{equation}\label{whole}
	g^T(x)=\Psi\left(q^{2T}v,w\right)=\left(q^{2T}p(v),m(v)w\right).
	\end{equation}
	Now let $x=(y,z)$ be as in \ref{cbtv}. By \eqref{edge-coordinates},
		$v=|z|\in I_0$ and $|w|=v^2|y|<q^2\varepsilon<2\varepsilon$. Let $b=\log_q v$.
		By \eqref{edge-coordinates}, \eqref{whole} and \eqref{pm},
		\begin{equation}\label{yprime}
		{|y^\prime|}=\left(q^{-2T}\cdot q^{2T}p(v)\right)^{-2}=p(v)^{-2}\in [q^{-2},q^2], 
		\end{equation}
		and
		\[
		z^\prime=p(v)m(v)w
		=p(v)m(v)v^2y
		=q^{\ell(b)}q^{K(b)-2b-\ell(b)}q^{2b}y
		=q^{K(b)}y.
		\]
	{Since $0\le K(b)\le6$, we have $|y|\le |z^\prime|\le q^6|y|$.}
	If $q^{-2\delta}\le v\le q^{2\delta}$,  it follows from the definition that
	\begin{equation*} 
	p(v)=v^{\delta/2},\qquad m(v)=v^{-2-\delta/2}.
	\end{equation*}
	Therefore \eqref{gT} and hence \eqref{transition} hold. This proves the first assertion of \ref{cbtv}.
	
	The second assertion of \ref{cbtv} follows immediately from
	\eqref{strip-iterates} and the construction of the strips.
	Indeed, for  $v\in I_T$,
	\eqref{edge-coordinates} gives
	\[
	|y'|=\left(q^{-2T}v\right)^{-2}>q^{-2}>\frac12.
	\]
	This proves \ref{cbtv}.

	\medskip
	\noindent\textbf{Step 3. Successive passages.}
	We prove the first assertion of \ref{interior-to-saddle-exit}. Let $x\in U\setminus\{s_U\}$.
	By Step~1, the $g_0$-orbit of $x$ eventually enters
	$I_0\times(-4\varepsilon,4\varepsilon)$ in some strip.
	Note that $g=g_0$ outside the union of the regions $|w|<4\varepsilon$
	in the strips and  $g\left(I_k\times(-4\varepsilon,4\varepsilon)\right)=I_{k+1}\times(-4\varepsilon,4\varepsilon)$  by \eqref{strip-iterates}.
	Thus some iterate of $x$ has strip coordinates $(v^\prime,w^\prime)\in I_T\times(-4\varepsilon,4\varepsilon)$.
	Let $(y^\prime,z^\prime)$ be the saddle coordinates of  $(v^\prime,w^\prime)$. Then \eqref{edge-coordinates} gives 
	$|y^\prime \cdot(z^\prime)^2|=(w^\prime)^2.$
	As 
	$g^n(y^\prime,z^\prime)= \left(q^{-4n}y^\prime,q^{2n}z^\prime\right)$ near the saddle,
	we can choose $n_0\ge1$
	such that   $|q^{2n_0}z^\prime|\in I_0$.
	Denote by $(v_1,w_1)$ the coordinates of $g^{n_0}(y^\prime,z^\prime)$ in the next strip.
	Then \eqref{edge-coordinates} gives
	\begin{equation}\label{next-exit} 
	{v_1=|q^{2n_0}z^\prime|\in I_0,\qquad
		|w_1|=|q^{-4n_0}y^\prime\cdot\left(q^{2n_0}z^\prime\right)^2|=|y^\prime \cdot(z^\prime)^2| =(w^\prime)^2\le (4\varepsilon )^2< \varepsilon.}
	\end{equation}

	We now define $(v_k,w_k)$ recursively. Suppose that $v_k\in I_0$
	and $0<|w_k|<\varepsilon$ for some $k\ge1$. By \eqref{whole},
	$$
	g^T(v_k,w_k)=\left(q^{2T}p(v_k),m(v_k)w_k\right)\in I_T\times(-4\varepsilon,4\varepsilon).
	$$
	Applying the above argument to this point, we obtain $(v_{k+1},w_{k+1})$
	in the next strip. By \eqref{next-exit} and $m(v_k)\le q^9$, we have
	$v_{k+1}\in I_0$ and
	$$
	0<|w_{k+1}|=m(v_k)^2w_k^2\le q^{18}w_k^2{}<q^{18}\varepsilon |w_k|<\frac{|w_k|}{2}{}<\varepsilon.
	$$
	If $(y_j,z_j)$ are the saddle coordinates of the point with strip coordinates $(v_j,w_j)$, then
	by \eqref{edge-coordinates},
	$$
	0<|y_j|=v_j^{-2}|w_j|\le q^2|w_j|\to0,\qquad
	|z_j|=v_j\in[q^{-1},q).
	$$
	This proves the first assertion of \ref{interior-to-saddle-exit}.

	We now prove the second assertion of \ref{interior-to-saddle-exit}.
	By the preceding construction,
	every $x\in U\setminus\{s_U\}$ has an iterate in some strip
	with $v\in I_0$ and $0<|w|<\varepsilon$.
	Since $g$ is a diffeomorphism,  it suffices to prove the second
	assertion of \ref{interior-to-saddle-exit} for Lebesgue almost every
	$x=(v_1,w_1)\in I_0\times(-\varepsilon,\varepsilon)$
	in the strip coordinates.
	
	Let $(v_1,w_1)\in I_0\times (-\varepsilon,\varepsilon)$ be the strip coordinates of $x$, with $w_1\ne0$. 
	For each $j\ge1$, let $n_j\ge1$ be the integer chosen as in
	\eqref{next-exit} so that $g^{T+n_j}(v_j,w_j)=(v_{j+1},w_{j+1})$.
	Then by \eqref{whole} and \eqref{next-exit},
	\[
	v_{j+1}=q^{2n_j}p(v_j)m(v_j)|w_j|,\qquad
	|w_{j+1}|=m(v_j)^2w_j^2.
	\]
	Let
	$$
	b_j=\log_q v_j,\qquad u_j=\log_q|w_j|.
	$$
	Since $v_j\in I_0$, we have $-1\le b_j<1$. By \eqref{pm},
	$$
	\log_q p(v_j)=\ell(b_j),\qquad
	\log_q m(v_j)=K(b_j)-2b_j-\ell(b_j).
	$$
	Thus
	\begin{equation}\label{log-strip-exit}
	\begin{aligned}
	b_{j+1}&=2n_j+u_j-2b_j+K(b_j),\\
	u_{j+1}&=2u_j-4b_j+2K(b_j)-2\ell(b_j).
	\end{aligned}
	\end{equation}
	Since $n_j$ is an integer, we define $F:(\R/2\Z)^2\to(\R/2\Z)^2$ by
	$$
	F(b,u)=\big(u-2b+K(b),\,2u-4b+2K(b)-2\ell(b)\big)\pmod 2.
	$$
	Note that $\ell(b+2)=\ell(b)+2$ and $K(b+2)=K(b)+6$. Thus $F$
	is well defined and
	\begin{equation}\label{bj}
	(b_{j+1},u_{j+1})=F(b_j,u_j)\pmod 2.
	\end{equation}
	
	We now show that $F$ is two-to-one. For any fixed
	$(b^\prime,u^\prime)\in(\R/2\Z)^2$, by the definition
	of $F$, we have $F(b,u)=(b^\prime,u^\prime)$ if and
	only if
	\[
	\begin{cases}
	2\ell(b)=2b^\prime-u^\prime\pmod 2,\\
	u=b^\prime+2b-K(b)\pmod 2.
	\end{cases}
	\]
	Since $\ell^\prime(b)>0$, $\ell(0)=0$ and
	$\ell(\pm1)=\pm1$, the map $b\mapsto 2\ell(b)$
	maps $[-1,0)$ and $[0,1)$ bijectively onto
	$[-2,0)$ and $[0,2)$, respectively.
	Thus the first equation has exactly one solution
	in each of the two intervals $[-1,0)$ and $[0,1)$.
	For each such $b$, the second equation determines
	$u$ uniquely modulo $2$. Hence $F$ is two-to-one.

	\begin{claim}   For Lebesgue a.e. $(b_1,u_1)\in(\R/2\Z)^2$,
	one has
	$|b_j|\le2\delta$ for all sufficiently large $j$, where $b_j$ is given by \eqref{bj}.
	\end{claim}
	
	\begin{proof}
	Let
	$$
	E=\left\{(b_1,u_1)\in(\R/2\Z)^2:
	|b_j|>2\delta\ \text{for infinitely many }j\right\}.
	$$
	To show that $E$ has
	Lebesgue measure zero, we first prove that
	$J_{F^2}(b_1,u_1)>10$ for any $(b_1,u_1)\in E$.
	In fact, by the definition of $F$,
	\begin{equation}\label{log-strip-b}
	b_{j+2}=u_{j+1}-2b_{j+1}+K(b_{j+1})
	=-2\ell(b_j)+K(b_{j+1})\pmod 2.
	\end{equation}
	If $|b_j|\le2\delta$ and $|b_{j+1}|\le2\delta$, then by the
	definitions of $\ell$ and $K$, we have $\ell(b_j)=\delta b_j/2$
	and $K(b_{j+1})=0$. Thus
	$$
	b_{j+2}=-\delta b_j,\qquad |b_{j+2}|\le2\delta^2<2\delta.
	$$
	Repeating the above argument, we have $|b_i|\le2\delta$ for all
	$i\ge j$, which implies $(b_1,u_1)\notin E$.
	On the other hand, note that
	$$
	DF(b,u)=
	\begin{pmatrix}
	K^\prime(b)-2&1\\
	2K^\prime(b)-4-2\ell^\prime(b)&2
	\end{pmatrix}.
	$$
	By \eqref{steep} and the oddness of $\ell$ on $[-1,1]$,
	$$
	J_F(b,u):=|\det DF(b,u)|=2\ell^\prime(b)\ge\delta.
	$$
	Suppose that $J_F(b_i,u_i)\le100$ for $i=1,2$.
	Then by \eqref{steep},
	$$
	|\ell(b_i)|<\delta\quad\text{or}\quad
	1-\delta<|\ell(b_i)|\le1,\qquad i=1,2.
	$$
	In both cases, $K(b_i)=0$ or $6$ and
	$-2\ell(b_i)\in(-2\delta,2\delta)$ modulo $2$.
	Since $K(b_2)=0$ or $6$, by \eqref{log-strip-b}, we have
	$$
	b_3=-2\ell(b_1)\pmod 2.
	$$
	Thus $|b_3|<2\delta$ and hence $K(b_3)=0$.
	Applying \eqref{log-strip-b} again, we have
	$$
	b_4=-2\ell(b_2)\pmod 2,\qquad |b_4|<2\delta.
	$$
	It follows from the above argument that $(b_1,u_1)\notin E$.
	Therefore, for any $(b_1,u_1)\in E$, at least one of
	$J_F(b_1,u_1)$ and $J_F(b_2,u_2)$ is greater than $100$.
	Thus
	$$
	J_{F^2}(b_1,u_1)=J_F(b_2,u_2)J_F(b_1,u_1)
	>100\delta=10.
	$$
	Denote by $\nu$ the Lebesgue measure on $(\R/2\Z)^2$.
	Since $F^2(E)\subset E$ and $F^2$ is four-to-one,
	the area formula gives
	$$
	10\nu(E)\le\int_E J_{F^2}\,d\nu
	\le4\nu\left(F^2(E)\right)\le4\nu(E).
	$$
	Thus $\nu(E)=0$. This proves the claim.
	\end{proof}
	
	Since the map
	$$
	(v_1,w_1)\mapsto\left(\log_q v_1,\log_q|w_1|\right)\pmod 2
	$$
	is a local diffeomorphism for $w_1\ne0$ and $\nu(E)=0$,
	for Lebesgue almost every
	$x=(v_1,w_1)\in I_0\times(-\varepsilon,\varepsilon)$,
	we have $(b_1,u_1)\notin E$ modulo $2$.
	Thus by the definition of $E$, $|b_j|\le2\delta$
	for all sufficiently large $j$.
	Denote by $(y_j,z_j)$ the saddle coordinates
	of     $(v_j,w_j)$. Then by \eqref{edge-coordinates},
	$$
	y_j=v_j^{-2}w_j,\qquad |z_j|=v_j.
	$$
	Since $v_j\in I_0$ and $0<|w_{j+1}|<|w_j|/2$, we have
	$$
	0<|y_j|\le q^2|w_j|\to0.
	$$
	
	For any $0<a\le\varepsilon$, we can choose $j$
	so large that
	$$
	|b_j|\le2\delta,\qquad |b_{j+1}|\le2\delta,
	\qquad { 0<|y_j|<a.}
	$$
	{Since $|b_j|\le2\delta$, we have $K(b_j)=0$. The first equation in \eqref{log-strip-exit} then gives
	$$
	b_{j+1}=2n_j+u_j-2b_j=2n_j+\log_q|y_j|.
	$$
	It follows that
	\[
	\begin{aligned}
	q^{2n_j}|y_j|&=q^{b_{j+1}}=|z_{j+1}|
	\in[q^{-2\delta},q^{2\delta}],\\
	|z_j|&=q^{b_j}\in[q^{-2\delta},q^{2\delta}].
	\end{aligned}
	\]
	For $n=\sum_{i=1}^{j-1}(T+n_i)$, we have $g^n(x)=(y_j,z_j)$.
	Taking $k=n_j$ gives}
	\eqref{narrow}. This proves \ref{interior-to-saddle-exit}.

	\medskip
	\noindent\textbf{Step 4. Construction of $\theta$.}
	For each vertex $\alpha$, let $R_\alpha$ be the union of the two
	rectangles in \ref{locallinear} at $\alpha$. We enlarge each $R_\alpha$ to a compact
	set $C_\alpha$ as follows. In the strip along each edge
	$\alpha\to\alpha'$, we add to $R_\alpha$ and $R_{\alpha'}$,
	respectively, the closures of the sets
	\[
	\{(v,w): v\le q^{7-2\delta},\ |w|\le4\varepsilon\}
	\quad\text{and}\quad
	\{(v,w): v\ge q^{7+2\delta},\ |w|\le4\varepsilon\}.
	\]
	
	
	Let $K_0$ be the union of $C_{e_0}$, $C_{-e_0}$ and the eight
	barycentres, and let $K_1$ be the union of the other four sets
	$C_\alpha$ and the great circle $\{x_0=0\}$.  Then $K_0$ and $K_1$ are disjoint compact sets.
	Choose a $C^\infty$ function $\theta\colon S^2\to[0,1]$ such that
	$\theta=i$ on a neighbourhood of $K_i$ for $i=0,1$.
	This proves the first two assertions of \ref{theta}.
	
	To prove the last assertion, let $x=(y,z)$ in the chart at $\alpha$
	satisfy $|y|<\varepsilon$ and $q^{-2\delta}\le |z|\le q^{2\delta}$.
	Let $\alpha'$ be the terminal vertex of the edge through $(0,z)$.
	By \eqref{edge-coordinates}, $v=|z|\in I_0$ and
	$|w|=v^2|y|<q^{4\delta}\varepsilon<4\varepsilon$.
	Denote the strip coordinates of $g^k(x)$ by $(v_k,w_k)$. By \eqref{strip-iterates}, we have
	\[
	g^k(x)=(v_k,w_k)=\Psi\left(q^{2k}v,w\right)\in I_k\times(-4\varepsilon,4\varepsilon),
	\qquad 0\le k\le T.
	\]
	By \eqref{Psi}, $\Psi$ is the identity
	over $I_3\cup I_4$, which gives $(v_k,w_k)=g_0^k(x)=\left(q^{2k}v,w\right)$ for $k=3,4$. It follows that
	\[
	v_3=q^6v\le q^{6+2\delta}<q^{7-2\delta}
	<q^{7+2\delta}<q^{8-2\delta}\le q^8v=v_4.
	\]
	Thus $x,\ldots,g^3(x)$ belong to $C_\alpha$ and
	$g^4(x),\ldots,g^T(x)$ belong to $C_{\alpha'}$.
	Hence $\theta$ is locally constant at each of these points.
	This proves \ref{theta} (Figure~\ref{fig:theta-triangle}).
\end{proof}

\medskip
\noindent\textbf{Remark.}
Step~3 gives a stronger conclusion than the second assertion of
Proposition~\ref{prop:sphere-map}\ref{interior-to-saddle-exit}.
For Lebesgue almost every $x\in U$ and every $0<a\le\varepsilon$,
all sufficiently late exits $(y_j,z_j)$ satisfy
$0<|y_j|<a$ and \eqref{narrow} with $k=n_j$.
Indeed, for almost every $x\in U$, we have $b_{j+2}=-\delta b_j$
for all sufficiently large $j$, so $b_j\to0$. Thus
\[
\lim_{j\to\infty}\big(q^{2n_j}|y_j|,|z_j|\big)
=\lim_{j\to\infty}\big(q^{b_{j+1}},q^{b_j}\big)=(1,1).
\]


\section*{Acknowledgements}
\begin{itemize}
	\item Yongluo Cao is partially supported by National Key R\&D Program of China (2022YFA1005802) and NSFC (12371194).
	\item Zeya Mi is partially supported by National Key R\&D Program of China (2022YFA1007800) and NSFC (12271260, 12671223).
	\item Yuntao Zang is partially supported by National Key R\&D Program of China (2022YFA1005802) and NSFC (12201445, 12471186).
	\item Rui Zou is partially supported by National Key R\&D Program of China (2022YFA1007800) and NSFC (12471185, 12271386).
\end{itemize}

\flushleft{\bf Yongluo Cao} \\
\small School of Mathematical Sciences, 
Soochow University, Suzhou, 215006, P.R. China\\
\textit{E-mail:} \texttt{ylcao@suda.edu.cn}\\

\flushleft{\bf Zeya Mi} \\
\small School of Mathematics and Statistics, 
Nanjing University of Information Science and Technology, Nanjing, 210044, P.R. China\\
\textit{E-mail:} \texttt{mizeya@163.com}\\

\flushleft{\bf Yuntao Zang} \\
\small School of Mathematical Sciences, 
Soochow University, Suzhou, 215006, P.R. China\\
\textit{E-mail:} \texttt{ytzang@suda.edu.cn}\\

\flushleft{\bf Rui Zou} \\
\small School of Mathematics and Statistics, 
Nanjing University of Information Science and Technology, Nanjing, 210044, P.R. China\\
\textit{E-mail:} \texttt{zourui@nuist.edu.cn}\\


\begin{thebibliography}{99}

\bibitem{ABV00}
J.~F. Alves, C.~Bonatti, and M.~Viana,
SRB measures for partially hyperbolic systems whose central direction is mostly expanding,
\emph{Invent. Math.} \textbf{140} (2000), 351--398.

\bibitem{ADLP17}
J.~F. Alves, C.~L. Dias, S.~Luzzatto, and V.~Pinheiro,
SRB measures for partially hyperbolic systems whose central direction is weakly expanding,
\emph{J. Eur. Math. Soc. (JEMS)} \textbf{19} (2017), 2911--2946.

\bibitem{BO21}
S.~Ben Ovadia,
Hyperbolic SRB measures and the leaf condition,
\emph{Comm. Math. Phys.} \textbf{387} (2021), 1353--1404.

\bibitem{BOB}
S.~Ben Ovadia and D.~Burguet,
Generalized $u$-Gibbs measures for $C^\infty$ diffeomorphisms,
arXiv:2506.18238v2 (2026).

%
%

\bibitem{BMOS20}
C.~Bonatti, S.~Minkov, A.~Okunev, and I.~Shilin,
Anosov diffeomorphism with a horseshoe that attracts almost any point,
\emph{Discrete Contin. Dyn. Syst.} \textbf{40} (2020), 441--465.




\bibitem{Burguet24}
D.~Burguet,
SRB measures for $C^\infty$ surface diffeomorphisms,
\emph{Invent. Math.} \textbf{235} (2024), 1019--1062.

\bibitem{Burguet25}
D.~Burguet,
SRB measures for partially hyperbolic systems with one-dimensional center subbundles,
\emph{Trans. Amer. Math. Soc.} \textbf{378} (2025), 7137--7162.

\bibitem{BY25}
D.~Burguet and D.~Yang,
SRB measures for mostly expanding partially hyperbolic diffeomorphisms via the variational approach,
\emph{Int. Math. Res. Not. IMRN} (2025), no.~6, rnaf053.

\bibitem{Buzzi14}
J.~Buzzi,
$C^r$ surface diffeomorphisms with no maximal entropy measure,
\emph{Ergodic Theory Dynam. Systems} \textbf{34} (2014), 1770--1793.

\bibitem{BCS}
J.~Buzzi, S.~Crovisier, and O.~Sarig,
On the existence of SRB measures for $C^\infty$ surface diffeomorphisms,
\emph{Int. Math. Res. Not. IMRN} (2023), no.~24, 20812--20826.

\bibitem{CMY22}
Y.~Cao, Z.~Mi, and D.~Yang,
On the abundance of Sinai--Ruelle--Bowen measures,
\emph{Comm. Math. Phys.} \textbf{391} (2022), 1271--1306.

\bibitem{CCE15}
E.~Catsigeras, M.~Cerminara, and H.~Enrich,
The Pesin entropy formula for $C^1$ diffeomorphisms with dominated splitting,
\emph{Ergodic Theory Dynam. Systems} \textbf{35} (2015), 737--761.

\bibitem{CDP16}
V.~Climenhaga, D.~Dolgopyat, and Y.~Pesin,
Non-stationary non-uniform hyperbolicity: SRB measures for dissipative maps,
\emph{Comm. Math. Phys.} \textbf{346} (2016), 553--602.

\bibitem{CLP22}
V.~Climenhaga, S.~Luzzatto, and Y.~Pesin,
SRB measures and Young towers for surface diffeomorphisms,
\emph{Ann. Henri Poincar\'e} \textbf{23} (2022), 973--1059.

\bibitem{CY05}
W.~Cowieson and L.-S.~Young,
SRB measures as zero-noise limits,
\emph{Ergodic Theory Dynam. Systems} \textbf{25} (2005), 1115--1138.

\bibitem{CYZ20}
S.~Crovisier, D.~Yang, and J.~Zhang,
Empirical measures of partially hyperbolic attractors,
\emph{Comm. Math. Phys.} \textbf{375} (2020), 725--764.

\bibitem{HK2003}
B.~Hasselblatt and A.~Katok,
\emph{A First Course in Dynamics: With a Panorama of Recent Developments},
Cambridge University Press, Cambridge, 2003.

\bibitem{LY}
F.~Ledrappier and L.-S.~Young,
The metric entropy of diffeomorphisms. I. Characterization of measures satisfying Pesin's entropy formula,
\emph{Ann. of Math. (2)} \textbf{122} (1985), 509--539.

\bibitem{RHUY2022}
J.~Rodriguez Hertz, R.~Ures, and J.~Yang,
Robust minimality of strong foliations for DA diffeomorphisms: $cu$-volume expansion and new examples,
\emph{Trans. Amer. Math. Soc.} \textbf{375} (2022), 4333--4367.

\bibitem{R}
D.~Ruelle,
An inequality for the entropy of differentiable maps,
\emph{Bol. Soc. Brasil. Mat.} \textbf{9} (1978), 83--87.



\bibitem{Smale1967}
S.~Smale,
Differentiable dynamical systems,
\emph{Bull. Amer. Math. Soc.} \textbf{73} (1967), 747--817.


\bibitem{Viana98}
M.~Viana,
Dynamics: a probabilistic and geometric perspective,
\emph{Proceedings of the International Congress of Mathematicians, Vol.~I (Berlin, 1998)},
Doc. Math., Extra Vol.~I (1998), 557--578.


\bibitem{Yomdin87}
Y.~Yomdin,
Volume growth and entropy,
\emph{Israel J. Math.} \textbf{57} (1987), 285--300.
	
\end{thebibliography}
\end{document}